\documentclass[11pt]{article}
\usepackage{amsmath}
\usepackage{xcolor}
\usepackage{array}
\usepackage{threeparttable}
\newcolumntype{P}[1]{>{\centering\arraybackslash}p{#1}} % centering column text in a table
\usepackage{caption}
\usepackage{float}
\usepackage{mathtools}
\usepackage[margin=0.9in]{geometry} % page size
\usepackage{amssymb}
\usepackage[normalem]{ulem}
\usepackage{cases}
\usepackage{amsthm}
\usepackage{booktabs}
\usepackage{todonotes}
\usepackage{cases}
\usepackage{empheq}
\usepackage{graphicx}
\usepackage{subcaption}
\usepackage{longtable}
\usepackage{booktabs}
\usepackage{algorithm}
\usepackage{algpseudocode}
\usepackage{setspace}
\allowdisplaybreaks
\usepackage{comment}
\usepackage{enumerate}
\usepackage{empheq}

\usepackage{alphalph,etoolbox}
\patchcmd{\subequations}{\alph{equation}}{\alphalph{\value{equation}}}{}{}
\usepackage[giveninits=true, maxbibnames = 20, maxcitenames = 2,
citestyle=numeric-comp]{biblatex}
\DefineBibliographyExtras{english}{%
}
\renewbibmacro{in:}{}
\DeclareFieldFormat[article,inproceedings,incollection]{title}{#1}
\DeclareFieldFormat{pages}{#1}
\AtBeginBibliography{\setstretch{1}}
\usepackage{soul}
\usepackage{titlesec}
\titleclass{\subsubsubsection}{straight}[\subsubsection]
\newcounter{subsubsubsection}[subsubsection]
\renewcommand\thesubsubsubsection{\thesubsubsection.\arabic{subsubsubsection}}
\titleformat{\subsubsubsection}
  {\normalfont\normalsize\bfseries}{\thesubsubsubsection}{1em}{}
\titlespacing*{\subsubsubsection}{0pt}{1.5ex plus .2ex}{1ex plus .2ex}
\titlespacing*{\section}{0pt}{2.2ex plus .5ex minus .2ex}{1.2ex plus .2ex}
\titlespacing*{\subsection}{0pt}{1.8ex plus .5ex minus .2ex}{0.8ex plus .2ex}

\newcommand{\bphi}{\bar{\phi}}

\newcommand{\Fbar}{\bar{\mathbb{F}}}
\newcommand{\Fhat}{\hat{\mathbb{F}}}
\newcommand{\Ftil}{\tilde{\mathbb{F}}}
\newcommand{\Pbar}{\bar{\mathbb{P}}}
\newcommand{\Phat}{\hat{\mathbb{P}}}
\newcommand{\Ptil}{\tilde{\mathbb{P}}}

\theoremstyle{remark}

\theoremstyle{definition}
\newtheorem{definition}{Definition}
\theoremstyle{theorem}
\newtheorem{theorem}{Theorem}
\theoremstyle{theorem}
\newtheorem{lemma}{Lemma}
\theoremstyle{theorem}
\newtheorem{prop}{Proposition}
\theoremstyle{theorem}
\newtheorem{corollary}  {Corollary}
\theoremstyle{theorem}

\newenvironment{derivation}[1][Derivation]{\begin{proof}[#1]}{\end{proof}}

\title{\fontsize{15}{18}\selectfont 
\vspace{-0.9in} Strategic Deployment of Mobile Power Sources for Power System Resilience: Chance-Constrained Optimization with Decision-Dependent Probabilities}
\author{Wenbo Ma\textsuperscript{1}, Miguel A. Lejeune\textsuperscript{1}, Jinshun Su\textsuperscript{2}, Payman Dehghanian\textsuperscript{1}\\[1ex]
\small \textsuperscript{1}George Washington University; \texttt{wenboma@gwu.edu}, \texttt{mlejeune@gwu.edu}, \texttt{payman@gwu.edu}\\
\small \textsuperscript{2}Tennessee Technological University; \texttt{jinshunsu@tntech.edu}}
\date{}

\begin{document}
\maketitle
%\MFil{Existing MPS optimization assumes that uncertainty is exogenous although, in reality, the prepositioning decision changes the post-disaster probability distribution of ENS. Therefore, existing stochastic optimization optimize against the wrong probability distribution. }

\vspace{-0.4in}
\begin{abstract}
Mobile power sources (MPSs) have emerged as an effective means to improve the resilience of power distribution systems following high-impact, low-probability events. 
Existing optimization models, however, generally assume that post-disaster outage probabilities are independent of pre-disaster prepositioning decisions, even though these decisions directly affect restoration times and the resulting distribution of energy not served (ENS). 
Consequently, MPS prepositioning strategies are designed under a probability model that is inconsistent with the one induced by the selected decisions. 
To address this limitation, we develop new chance-constrained optimization models with decision-dependent probabilities, in which MPS prepositioning decisions affect post-disaster deployment times and, consequently, the probability distribution of ENS. The model captures differences in deployment efficiency arising from heterogeneous rural and urban transportation conditions.
To solve the resulting stochastic optimization problems, we extend the Boolean reformulation method to decision-dependent chance constraints, for which the $p$-sufficiency classification underlying standard Boolean reformulations becomes endogenous, and derive exact mixed-integer linear reformulations that can be solved efficiently with optimization solvers.
Computational experiments demonstrate that explicitly modeling decision-dependent probabilities yields more resilient MPS prepositioning strategies than conventional decision-independent approaches. 
The results further show that the value of decision-dependent modeling depends on both the imposed reliability level and the available MPS capacity, and, counterintuitively, reveal that its benefits are greater at relatively low reliability levels. 
Finally, the proposed Boolean reformulations consistently outperform conventional scenario-based formulations, demonstrating excellent computational efficiency and scalability for large-scale, time-sensitive pre-disaster prepositioning problems.
\end{abstract}

\vspace{0.5em}

%------------------------------------------------------------------------------
\section{Introduction}
\subsection{Background and Motivation}

The increasing frequency of high-impact, low-probability (HILP) events, such as hurricanes, wildfires, and winter storms, has become a major threat to the resilience of electric power distribution systems (PDSs), leading to extensive infrastructure damage, prolonged power interruptions, major economic losses, and social disruption.
Data from the National Centers for Environmental Information show that the number of billion-dollar disasters in the United States has risen steadily from 1980 to 2024 (\citeauthor{NCEI2024}, \citeyear{NCEI2024}), with many of these events causing prolonged and widespread power outages.
% Hurricane Maria devastated Puerto Rico in 2017, disrupting 31 major generating units across 20 facilities and plunging the entire island into darkness
For example, Hurricane Sandy in 2012 left about 10\% of electricity customers in New York and New Jersey without power for 10 days, resulting in nearly \$26 billion in economic losses and 50 deaths associated with the prolonged outage (\citeauthor{team2018hurricanes}, \citeyear{team2018hurricanes}).
Similarly, the February 2021 winter storm in Texas disrupted power generation
for more than 4.5 million households and caused an estimated \$130 billion in economic losses (\citeauthor{busby2021cascading}, \citeyear{busby2021cascading}).
More recently, the January 2026 storm Fern caused widespread outages in the U.S., affecting more than 1.1 million customers in the most impacted states (\citeauthor{newsweek2026}, \citeyear{newsweek2026}).

Electric power systems form the backbone of lifeline infrastructure networks and support a wide range of interdependent and mission-critical services, including water supply, communications, transportation, healthcare, military operations, and government functions.
Prolonged power outages may trigger cascading failures across multiple interdependent systems, leading to severe economic losses, disruptions of essential services, and threats to public safety. 
Improving the resilience of power distribution systems to HILP events is therefore a major priority for infrastructure operators and policy makers. 
More broadly, disaster preparedness and critical infrastructure resilience have become important research areas in operations management, reflecting the substantial impact that operational decisions made before and after disruptive events can have on the continuity of essential services (\citeauthor{gupta2016disaster}, \citeyear{gupta2016disaster}) and on improving the resilience of electric power systems (\citeauthor{parker2019electric}, \citeyear{parker2019electric}).

Among the resilience strategies that have been proposed, mobile power sources (MPSs), including mobile emergency generators (MEGs) and mobile energy storage systems (MESSs), have emerged as an effective means to rapidly restore electricity after disasters. Rather than waiting for damaged infrastructure to be repaired by maintenance crews, MPSs can be dispatched to affected areas to temporarily supply electricity to interrupted loads. Their practical importance has been recognized in both policy and practice. For example, Massachusetts' 2018 Act to Advance Clean Energy directed the Department of Energy Resources to evaluate the use of MPSs for emergency response during severe weather events (\citeauthor{MDOER2020}, \citeyear{MDOER2020}). Similarly, China has invested in large-scale MPS infrastructure, including the deployment of a 200 MWh mobile power station at the Zhenjiang port (\citeauthor{sun2022bi},\citeyear{sun2022bi}).

The effectiveness of MPSs, however, depends not only on their available capacity but also on where they are prepositioned before a disaster and on the transportation conditions after the disaster.
Following an HILP event, MPSs must travel from their depots to disrupted areas, and the resulting travel times directly affect restoration times, outage durations, and ultimately the amount of energy not served (ENS).
Importantly, disasters affect transportation networks unevenly. For example, after major snowstorms, road conditions in urban areas often deteriorate more severely than in suburban or rural areas because snow removal in cities is complicated by higher traffic density, limited storage space, and more complex infrastructure. Consequently, identical MPS fleets may experience substantially different deployment times depending on whether they are prepositioned at urban or~rural~depots.

This observation has a critical modeling implication. Since MPS prepositioning decisions impact post-disaster travel and restoration times, they can also affect the probability distribution of post-disaster ENS. In other words, the uncertainty associated with ENS is decision-dependent: the probability distribution governing ENS outcomes depends on the pre-disaster prepositioning decisions. Existing stochastic optimization models for MPS prepositioning generally overlook this dependence and instead assume that the probability distribution of post-disaster ENS is fixed and independent of prepositioning. As a result, MPS prepositioning decisions may be taken under a probability distribution that is inconsistent with the restoration process induced by those same decisions.

To address this limitation, we develop a new chance-constrained optimization framework with decision-dependent probabilities. The framework captures how MPS prepositioning and deployment decisions affect post-disaster travel and restoration times and, consequently, the probabilities associated with ENS outcomes. In particular, it accounts for differences in deployment conditions between rural and urban areas. By explicitly representing the dependence of the ENS distribution on prepositioning decisions, the framework provides a more consistent basis for pre-disaster~MPS~prepositioning.

%%%%%%%%%%%%%%%%%%%%%%%%%%%%%%%%%%%%%%%%%%%%%%%%%%%%%%%%%%%%%
\subsection{Contributions and Structure}

Our contributions are threefold, encompassing modeling, reformulation, and managerial insights.

\noindent
\textbf{Modeling:} We develop, to the best of our knowledge, the first chance-constrained optimization framework with decision-dependent probabilities for MPS prepositioning. The proposed models capture the dependence of post-disaster ENS probabilities on MPS prepositioning and deployment decisions while accounting for differences in transportation conditions between rural and urban areas. To represent this endogenous relationship, we introduce a new coupling function that links MPS deployment decisions to the probabilities associated with different ENS outcomes and allows decision makers to calibrate the intensity of this decision dependence to their specific setting.

\noindent
\textbf{Reformulation:} 
The proposed stochastic programming models involve decision-dependent chance constraints that cannot be handled directly with the current Boolean reformulation method. Existing Boolean reformulations rely on a $p$-sufficiency classification that can be established before optimization. Under decision-dependent probabilities, however, this classification becomes endogenous. We develop exact reformulations that endogenize this classification while preserving MILP representability, thereby extending the Boolean reformulation framework to an important new class of chance-constrained optimization problems. The exact reformulations are for both the individual and joint chance-constrained models, which can be solved using off-the-shelf MILP solvers and significantly improve computational efficiency and scalability compared with conventional scenario-based reformulations.

\noindent
\textbf{Managerial Insights:} 
The proposed decision-dependent modeling framework yields several insights for disaster preparedness planning. Explicitly accounting for decision-dependent probabilities leads to more resilient MPS prepositioning decisions than those given by conventional decision-independent models and reduces ENS at the prescribed reliability level. 
The value of incorporating decision dependence varies with the required reliability level and the available MPS capacity, while changes in the intensity of the decision-dependent effect can materially alter optimal prepositioning and planned deployment decisions. 
%The results further show that this value depends on the reliability criterion adopted, with substantially different benefits under node-level and subnetwork-wide reliability requirements. 
A particularly important finding is that the benefits of decision-dependent modeling are greater at relatively low reliability levels, even though one might expect them to be largest under more stringent reliability requirements. Collectively, these insights provide guidance for the strategic allocation of mobile power resources to strengthen the resilience of critical electricity infrastructure and support the continuity of essential services following major disruptions.

%\vspace{-0.075in}
The remainder of the paper is organized as follows. 
Section \ref{LR} reviews the relevant literature. Section~\ref{formulation}  presents the chance-constrained models with decision-dependent probabilities.
Section~\ref{sec-boolean-frame} develops the Boolean reformulation framework. Section \ref{sec-model-comp} presents computational experiments and managerial insights. Section \ref{sec-conclu} concludes the study.

%-----------------------------------------------------------------------------
\vspace{-0.145in}
\section{Literature Review} \label{LR}
\vspace{-0.075in}
In this section, we review the two main literature streams related to our study. Section \ref{sect-mps} reviews studies related to MPS prepositioning and dispatching  using mathematical optimization models. Section \ref{sect-ccddu} reviews literature on chance-constrained optimization with decision-dependent uncertainty.

%%%%%%%%%%%%%%%%%%%%%%%%%%%%%%%%%%
\subsection{Mobile Power Sources}
\label{sect-mps}
 
Over the past decade, the use of MPSs to improve the resilience of PDSs following natural disasters has received considerable attention.
Most studies focus on the post-disaster routing, scheduling, and dispatch of MPSs to accelerate service restoration and assume that the initial positions of the MPSs are predefined and fixed. For example, \citeauthor{Post1} (\citeyear{Post1}) introduce a dynamic MPS routing and scheduling strategy that accounts for the uncertain condition of roads and power lines following HILP events. \citeauthor{2024Qin} (\citeyear{2024Qin}) study the routing of a limited fleet of mobile generators to base stations experiencing emergency power outages, and \citeauthor{Post12} (\citeyear{Post12}) coordinate the dispatch of MPSs with the schedules of repair crews.

A second line of research recognizes that the effectiveness of MPS deployment also depends on where MPSs are positioned before a disaster occurs and develops proactive prepositioning strategies, such as the pre-hurricane resource allocation model of \citeauthor{Pre2} (\citeyear{Pre2}), and the two-stage framework of \citeauthor{Pre1} (\citeyear{Pre1}), which combines prepositioning and post-disaster deployment decisions. 
A more detailed review of MPS routing, scheduling, and prepositioning studies is provided in Section~\ref{ec-lit-mps} of the E-Companion.
In general, strategic prepositioning has received substantial attention in disaster operations management, with studies considering the advance location of assets, inventories, and response capacity under uncertainty using stochastic and risk-based optimization approaches (see, e.g., \citeauthor{salmeron2010stochastic}, \citeyear{salmeron2010stochastic}; 
%\citeauthor{ni2018location}, \citeyear{ni2018location}; 
\citeauthor{arnette2019risk}, \citeyear{arnette2019risk}; \citeauthor{eftekhar2022prepositioning}, \citeyear{eftekhar2022prepositioning}). \citeauthor{sabbaghtorkan2020prepositioning}, (\citeyear{sabbaghtorkan2020prepositioning}) provide a comprehensive review of the asset and supply prepositioning literature in disaster operations management and identify several research gaps. 
%Related research has also emphasized persistent gaps between analytical models and operational practice in disaster preparedness and response (\citeauthor{ye2020managing}, \citeyear{ye2020managing}).

Despite these advances, existing prepositioning models do not fully address the strategic preparedness setting considered in this paper. First, they generally treat uncertainty as exogenous. Although some models account for uncertain post-disaster transportation and network conditions, the probability distributions governing these uncertainties are assumed to be independent of the MPS prepositioning decisions. Consequently, they do not capture how prepositioning and deployment decisions can affect post-disaster travel and restoration times and, through them, the probability distribution of ENS. Second, existing studies predominantly formulate the problem as a two-stage stochastic problem in which strategic prepositioning decisions are evaluated through adaptive post-disaster recourse. In strategic preparedness planning, however, prepositioning decisions are made well before the disaster season and remain fixed throughout it, so planners need decisions that guarantee reliable restoration performance across a wide range of plausible disaster outcomes rather than decisions that rely on post-disaster adjustments. We therefore develop a chance-constrained framework with decision-dependent probabilities, which provides probabilistic reliability guarantees on the strategic planning decisions and explicitly represents the endogenous interaction between MPS prepositioning, transportation disruptions, and post-disaster power restoration.

\vspace{-0.05in}
\subsection{Chance-Constrained Models with Decision-Dependent Uncertainty} \label{sect-ccddu}
\label{DDU}
\vspace{-0.035in}
The concept of decision-dependent uncertainty was originally proposed by \citeauthor{1998Johnsbraten} (\citeyear{1998Johnsbraten}). \citeauthor{2018HellemoBartonTomasgard} (\citeyear{2018HellemoBartonTomasgard}) distinguish two primary categories of DDU. In type-1 DDU, decisions modify the probability distribution of the random variables, whereas in type-2 DDU, decisions determine the timing at which uncertainty is revealed. 
%We refer the reader to \citeauthor{2025Lejeune} (\citeyear{2025Lejeune}) for a recent review of stochastic programming with DDU.

Our work falls within the class of chance-constrained optimization problems with type-1 DDU, where planning decisions modify the probability distribution of the underlying random variables.
According to \citeauthor{2025Lejeune} (\citeyear{2025Lejeune}), four classes of type-1 DDU can be distinguished based on the aspect of the distribution affected by the decisions: decision-dependent probabilities, decision-dependent support, decision-dependent parameters, and decision-dependent distribution functions. We discuss below the two studies most closely related to ours. We refer the reader to 
%\citeauthor{2025Lejeune} (\citeyear{2025Lejeune}) for a recent review of stochastic programming with DDU}, and to 
\citeauthor{2024Wang} (\citeyear{2024Wang}) and \citeauthor{2024Yin} (\citeyear{2024Yin}) for recent DDU applications in power systems.

\citeauthor{2026Dehghanian} (\citeyear{2026Dehghanian}) introduce a chance-constrained model with decision-dependent support in which the deployment of MPSs changes the support of the ENS random variable, and use the Boolean method (\citeauthor{2026Lejeune}, \citeyear{2026Lejeune}) to derive an exact reformulation. In contrast, we consider a fixed support and allow the probabilities associated with the ENS outcomes to depend on the prepositioning and deployment decisions. Existing Boolean reformulation techniques for decision-dependent support cannot be directly applied to this form of decision dependence, and we therefore develop a new Boolean reformulation framework. In addition, we investigate how heterogeneous post-disaster transportation conditions in rural and urban areas affect MPS deployment times, restoration performance, and the resulting ENS.
\citeauthor{2026Zhang} (\citeyear{2026Zhang}) introduce a chance-constrained model with decision-dependent probabilities to mitigate wildfire risk in power distribution systems, in which a distortion function captures how power flow decisions modify the line-failure probabilities, which are then combined through an Archimedean copula. Their framework cannot be directly applied to the MPS planning problem for two reasons. First, the line-failure probabilities in their model depend on a single decision variable (power flow), whereas the ENS probability distribution in our model is jointly influenced by pre-disaster prepositioning and post-disaster deployment decisions. Second, the line-failure state in their model is binary, whereas the ENS considered here can take multiple values. These differences require a different probability-distortion mechanism and, in turn, a new reformulation approach.

Overall, our work advances the literature on chance-constrained optimization with DDU by developing a framework in which MPS prepositioning and deployment decisions jointly determine the probabilities associated with post-disaster ENS outcomes. This form of decision dependence requires new reformulation techniques because existing Boolean methods rely on fixed scenario probabilities or are designed to accommodate decision-dependent support (not probabilities).

%%%%%%%%%%%%%%%%%%%%%%%%%%%%%%%%%%%%%%%%%%%%%%%%%%%%%%%%%%
\vspace{-0.1in}
\section{MPS Delivery Process and Model}
\label{formulation}

This section presents the problem setting, notation, and mathematical formulations considered in this paper. Section~\ref{sect-nt} introduces the power system terminology and notation used throughout the paper, while Section~\ref{CC-DDP} presents the proposed chance-constrained models with decision-dependent probability.

%-----------------------------------------------
\vspace{-0.05in}
\subsection{Problem Description and Notation}
\label{sect-nt}

We first introduce several power system concepts used throughout the paper. A \emph{candidate node} is a node equipped with the electrical infrastructure required to connect an MPS to the distribution network. An \emph{interrupted node} is a node that experiences a power outage following the failure of power lines. The \emph{energy not served} (ENS) is the amount of electricity that cannot be delivered during the outage and is measured in kilowatt-hours (kWh).

We study the joint prepositioning and post-disaster deployment of MPSs for power restoration following an HILP event (e.g., winter storm and hurricane ).
Prior to the disaster, decision-makers determine the number and locations of the MPSs to be prepositioned at rural and urban depots.
After the disaster occurs, the available MPSs are dispatched to candidate nodes in the damaged distribution network. Once connected, an MPS supplies power to its candidate node as well as to interrupted nodes that remain electrically connected to it through undamaged power lines.
Although the physical dispatch of an MPS occurs after a disruption, the deployment decisions in our model represent advance contingency plans established before the uncertain event is realized. Accordingly, both the prepositioning and planned deployment variables are here-and-now decisions in the model. The latter specify the planned allocation of MPS resources under the strategic preparedness design rather than fully adaptive real-time dispatch decisions conditional on the realized damage state.

The pre-disaster prepositioning decisions directly influence the effectiveness of the post-disaster restoration process. In particular, travel times may differ significantly depending on the depot location. Following severe weather events, urban road networks often experience heavier congestion and slower clearance operations than rural areas because of higher traffic volumes, denser infrastructure, and more complex road conditions. In a post-disaster trip resilience study, \citeauthor{2021Aghababaei} (\citeyear{2021Aghababaei}) state that ``\textit{In rural areas, congestion is not a major drawback, as the probability of congestion on the network is low $\dots$. In urban areas, however, the increased congestion on these routes may result in longer travel times}.'' As a result, an MPS dispatched from a rural depot, where congestion is less likely, may reach an affected candidate node more quickly than one dispatched from an urban depot.

We now introduce the notation used throughout the paper. A complete list of symbols is provided in Table~\ref{T1} in the E-Companion. Vectors and matrices are denoted in boldface. Let $I$ denote the set of nodes in the PDS that may experience a power outage following an HILP event, and let $I^{c}\subseteq I$ denote the set of candidate nodes. For each candidate node $i \in I^{c}$, let $I_{i} \subseteq I$ denote the set of nodes located in the same subnetwork as $i$, that is, the nodes that remain electrically connected to $i$ through undamaged power lines. Let $L$ denote the set of power lines connecting these nodes, and let $\hat{L} \subseteq L$ denote the subset of lines that are vulnerable to the HILP event and may therefore fail.
An MPS can be connected only to a candidate node $i\in I^{c}$, from which it supplies power to node $i$ and to all interrupted nodes that remain connected to $i$ through undamaged power lines.
Let $M$ denote the set of available MPSs. The ENS at each interrupted node is a random variable since it depends on the location and severity of the HILP event as well as on the subsequent restoration process.

In our model, the uncertainty associated with ENS is endogenous because the probabilities of the possible ENS outcomes depend on the MPS planning and deployment decisions. The decision-dependence structure is driven by two related factors. First, deploying MPSs can accelerate power restoration relative to conventional repair operations. Because ENS depends on both the amount of unserved load and the duration of the outage, more effective MPS deployment increases the likelihood of lower-ENS outcomes and decreases the likelihood of higher-ENS outcomes. Second, the effectiveness of MPS deployment depends on where the MPSs are prepositioned. Differences in post-disaster transportation conditions between rural and urban areas can result in different travel and restoration times and, consequently, different probabilities of the possible ENS outcomes. Thus, although the support of possible ENS outcomes is fixed, the probabilities assigned to these outcomes depend on the MPS prepositioning and deployment decisions.

We represent the prepositioning location of each MPS by a binary decision variable that takes value one if a certain MPS is prepositioned at a rural depot and zero if it is prepositioned at an urban depot. To capture the resulting endogenous uncertainty, we develop in Section~\ref{CC-DDP} chance-constrained optimization models with decision-dependent probabilities. % (\citeauthor{2025Lejeune}, \citeyear{2025Lejeune}).

%%%%%%%%%%%%%%%%%%%%%%%%%%%%%%%%%%%%%%%%%%%%%%%%%%%%%%%%%%%%%%%%%%%%%%%%%
\vspace{-0.05in}
\subsection{Chance-Constrained Formulations with Decision-Dependent Probabilities} \label{CC-DDP}

Different types of natural disasters can generate different spatial patterns of power-line failures, motivating different probabilistic representations of node outages.

Disasters, such as winter storms, can have spatially widespread impacts across a broad geographic region (\citeauthor{Sturmer2024}, \citeyear{Sturmer2024}).
For this type of disruption, we consider a setting in which each power line fails independently according to its own failure probability (\citeauthor{2024ZWang}, \citeyear{2024ZWang}). Consequently, the outage probability of each node can be modeled separately based on the failure probabilities of its incident lines, leading to a model with individual chance constraints that impose a reliability requirement at each~node.

By contrast, disasters such as hurricanes and wildfires can exhibit spatially concentrated or path-based impacts, with power-line failures concentrated along or near the disaster trajectory. For this type of disruption, we consider a setting in which the failures of exposed lines can simultaneously affect multiple nodes. 
Due to the radial structure of PDSs, the failure of only a few lines may disconnect entire portions of the network and simultaneously interrupt power to multiple nodes (\citeauthor{2023Zarenia}, \citeyear{2023Zarenia}). The resulting node-outage events are therefore considered jointly, leading to a formulation with joint chance constraints that impose a reliability requirement across the nodes of a subnetwork.

To capture these two types of disruption patterns, we propose two chance-constrained stochastic programming models with decision-dependent probabilities. 
Section~\ref{CC-DD$p$-I} presents a model with multiple individual chance constraints, each imposing a reliability requirement on the ENS of a single node.
Section~\ref{cc-dd$p$-j} presents a joint chance-constrained model in which the power distribution system is partitioned into subnetworks, and a joint decision-dependent chance constraint is imposed on the nodes within each subnetwork, thereby enforcing subnetwork-wide reliability.

%%%%%%%%%%%%%%%%%%%%%%%%%%%%%%%%%%%%%%%%%%%%%%%%%%%%%%%%%
\vspace{-0.1in}
\subsubsection{Individual Chance Constraint Model with Decision-Dependent Probabilities} \label{CC-DD$p$-I}
\vspace{-0.05in}

Throughout the paper, the index $j \in I$ refers to a node of the power distribution system, whereas the index $i \in I^{c} \subseteq I$ is reserved for a candidate node. We retain this distinction even where a single index would suffice, so that the role of each node in the prepositioning and dispatch constraints remains unambiguous. 
Let $\xi_j$ denote the random ENS at node $j\in I$. We assume that $\xi_j$ has a finite support $\Omega_j = \{\omega^k_j: k \in K_j \}$, 
where $K_j$ denotes the index set of $\Omega_j$. 
The notation $\omega_j^k$ refers to the $k^{th}$ realization (scenario) of $\xi_j$: $\omega^{k}_{j} > 0$ if node $j$ is interrupted in the $k$th scenario; $\omega^{k}_{j} = 0$ otherwise.
Let $\mathbb{P}_j$ denote the baseline probability distribution of $\xi_j$, and let $p_j^k=\mathbb{P}_j(\xi_j=\omega_j^k)$ denote the baseline probability of scenario $\omega_j^k$. The baseline distribution represents the ENS uncertainty in the absence of MPS deployment.

We assume that the support $\Omega_j$ remains fixed, while the probabilities assigned to its outcomes depend on the MPS prepositioning and deployment decisions. In particular, effective MPS deployment shifts probability mass from higher-ENS outcomes toward lower-ENS outcomes. Hence, the distribution of $\xi_j$ is decision-dependent even though its support is not. We denote by $\widetilde{\mathbb{P}}_j$ the resulting \emph{distorted probability distribution} and by $\widetilde p_j^k=\widetilde{\mathbb P}_j(\xi_j=\omega_j^k)$ the distorted probability of scenario $\omega_j^k$.

We next introduce the structure used to classify the ENS outcomes according to the direction of their probability distortion and subsequently define the coupling function that maps the baseline probabilities $p_j^k$ into the distorted probabilities $\widetilde p_j^k$.

%%%%%%%%%%%%%%%%%%%%%%%%%%%%%%%%%%%%%%%%%%%
\subsubsubsection{Homogeneously Distorted Set for Node $j$} \label{sect-hd1}

To represent the effect of MPS deployment on the likelihood of different ENS outcomes, we partition the scenario set $\Omega_j$ into three mutually exclusive and collectively exhaustive subsets according to how their probabilities are affected by MPS deployment:
\begin{equation}
\label{hd-sets}
\begin{cases}
\Omega^{0}_{j}:= \{\omega^k_j: \omega^k_j=0,\ k \in K_j\} \\[1mm]
\Omega^{\downarrow}_{j}:= \{\omega^k_j: \omega^k_j > r_j,\ k \in K_j\} \\[1mm]
\Omega^{\uparrow}_{j}:= \{\omega^k_j: 0 < \omega^k_j \leq r_j,\ k \in K_j\}
\end{cases}
\end{equation}
where $r_j$ is a user-defined ENS threshold. 
The threshold $r_j$ separates positive ENS outcomes into two classes: outcomes satisfying $0<\omega_j^k\leq r_j$ are classified as \emph{minor} ENS outcomes, whereas those satisfying $\omega_j^k>r_j$ are classified as \emph{severe} ENS outcomes. Under MPS deployment, probability mass is shifted from the severe ENS outcomes toward the minor ENS outcomes.
The set $\Omega_j^{\uparrow}$ therefore contains scenarios with minor ENS, whereas $\Omega_j^{\downarrow}$ contains scenarios with severe ENS. 
The set $\Omega_j^{0}$ consists of scenarios in which node $j$ is not interrupted.
We refer to $\Omega_j^{0}$, $\Omega_j^{\uparrow}$, and $\Omega_j^{\downarrow}$ as homogeneously distorted (HD) sets, as all scenarios within a given set experience the same direction of probability distortion under MPS deployment: the probability of each scenario $\omega^k_j \in \Omega_j^{\uparrow}$
(resp., $\Omega_j^{\downarrow}$) increases above (resp., decreases below) its baseline value $p^k_j$, while those in $\Omega_j^{0}$ remain unchanged (see Definition~\ref{def1}).

The proposed HD-set construction shares with probability-contamination approaches (\citeauthor{2006dupacova}, \citeyear{2006dupacova}) the idea of generating an alternative probability distribution by redistributing probability mass relative to a baseline distribution. The key difference is that the HD-set construction imposes a structured, decision-driven reallocation: the probabilities of the no-interruption outcomes in $\Omega_j^0$ remain unchanged, while probability mass is transferred only from the severe-ENS outcomes in $\Omega_j^{\downarrow}$ to the minor-ENS outcomes in $\Omega_j^{\uparrow}$.
Specifically, MPS deployment transfers probability mass from the severe ENS outcomes in $\Omega_j^\downarrow$ to the minor ENS outcomes in $\Omega_j^\uparrow$.

%----------------------------------------------
\subsubsubsection{Coupling Function for Decision-Dependent Individual Chance Constraint}

We now explain how the MPS prepositioning and dispatch decisions affect the probabilities associated with the ENS scenarios.
To this end, we introduce auxiliary variables and parameters that characterize the effect of the deployment decisions on the probability distribution of ENS:
\vspace{-0.06in}
\begin{itemize}
\item Let $D_j^a$ denote the active power demand at node $j$, and let $z_{mij}^a$ be the active power supplied by MPS $m$ to node $j$ through candidate node $i$.
The auxiliary variable

\begin{equation}
\gamma_j=
\frac{\sum_{m\in M}\sum_{i\in I^c} z_{mij}^{a}} {D_j^{a}}
\label{AUX1}
\end{equation}
represents the fraction of the active power demand at node $j$ supplied by MPSs.

\item Let $\beta_{mjr}$ (resp., $\beta_{mju}$) be a binary variable indicating whether MPS $m$ supplies power to node $j$ after being prepositioned at a rural (resp., urban) depot.
We define
\vspace{-0.06in}
\begin{equation}
\phi_j= \sum_{m\in M} \left(w_r\beta_{mjr}+w_u\beta_{mju} \right),\qquad w_r>w_u>0 \ , 
\label{AUX2}
\end{equation}
where $w_r$ and $w_u$ are parameters measuring the relative effectiveness of MPS support from rural and urban depots, respectively.
The auxiliary variable $\phi_j$ therefore provides a composite measure of the MPS support available to node $j$ by accounting for both the number of MPSs assigned to the node and their prepositioning locations.
The condition $w_r>w_u$ reflects the assumption that MPSs prepositioned at rural depots can generally be deployed more rapidly than those prepositioned at urban depots.
We take $w_r$ and $w_u$ to be positive integers, so that $\phi_j$ is integer-valued. Since at most $\hat{b}$ of the $|M|$ MPSs can be prepositioned at rural depots (see constraint~\eqref{eq1} in Section~\ref{ec-constr} of the E-Companion), $\phi_j$ is bounded above by $\phi_j^{\max} := w_u|M|+(w_r-w_u)\hat{b}$.

\item The parameter $c_j\geq 0$ controls the intensity of the decision dependence at node $j$.
Specifically, $c_j$ determines the extent to which the deployment decisions $(\gamma_j,\phi_j)$ shift probability mass from scenarios in $\Omega_j^{\downarrow}$ toward scenarios in $\Omega_j^{\uparrow}$.
A larger value of $c_j$ produces a stronger probability shift for given values of $(\gamma_j,\phi_j)$, whereas $c_j=0$ recovers the baseline, decision-independent probability distribution.
The admissible range of $c_j$ is specified below to ensure that the distorted probabilities remain nonnegative.
\end{itemize}
%\vspace{-0.05in}
For notational convenience, we define the baseline probability masses associated with the three homogeneously distorted scenario sets as:
\vspace{-0.06in}
\begin{equation}
P_j^0 = \sum_{\omega_j^k\in\Omega_j^0}p_j^k, \qquad
P_j^\uparrow = \sum_{\omega_j^k\in\Omega_j^\uparrow}p_j^k, \qquad
P_j^\downarrow = \sum_{\omega_j^k\in\Omega_j^\downarrow}p_j^k.
\label{HD-masses}
\end{equation}
Because $\Omega_j^0$, $\Omega_j^\uparrow$, and $\Omega_j^\downarrow$ form a partition of $\Omega_j$,
we have $P_j^0+P_j^\uparrow+P_j^\downarrow=1$.
Without loss of generality, we assume throughout that $P_j^\uparrow>0$ and $P_j^\downarrow>0$, so that probability mass can be shifted from $\Omega_j^\downarrow$ to $\Omega_j^\uparrow$.
To ensure that the coupling function defined below yields a valid probability distribution for every feasible deployment decision, the distortion intensity must be sufficiently small.
Let $\Pi_j$ denote the set of pairs $(\gamma_j,\phi_j)$ induced by feasible MPS planning and deployment decisions, and define $\pi_j^{\max} = \max\{ \gamma_j\phi_j: (\gamma_j,\phi_j)\in\Pi_j \}$.
We assume that
\vspace{-0.085in}
\begin{equation}
0\leq c_j\leq \bar c_j = \frac{P_j^\downarrow} {P_j^\uparrow\pi_j^{\max}}.
\label{cj-admissible}
\end{equation}
If $\pi_j^{\max}=0$, the deployment decisions do not induce any probability distortion and the value of $c_j$ is immaterial. Since $\gamma_j\leq 1$ and $\phi_j\leq\phi_j^{\max}$, we have $\pi_j^{\max}\leq\phi_j^{\max}$. In our experiments, we use this bound in place of $\pi_j^{\max}$ in \eqref{cj-admissible}, which yields a sufficient condition for admissibility.

We now define the coupling function that maps the baseline ENS probabilities into decision-dependent probabilities.
\enlargethispage{1\baselineskip}\begin{definition}[Node-Level Coupling Function]
\label{def1}
For each node $j\in I$ and any feasible $(\gamma_j,\phi_j)\in\Pi_j$, let $c_j$ satisfy \eqref{cj-admissible}.
The coupling function $\widetilde g_j$ assigns to each ENS scenario $\omega_j^k\in\Omega_j$ the distorted probability:
\vspace{-0.1in}
\begin{equation}
\widetilde p_j^k  =  \widetilde g_j(\gamma_j,\phi_j;c_j,\omega_j^k)   = 
\begin{cases}
p_j^k, & \omega_j^k\in\Omega_j^0,\\
p_j^k\left(1+c_j\gamma_j\phi_j\right), & \omega_j^k\in\Omega_j^\uparrow,\\
p_j^k\left(1-\frac{P_j^\uparrow}{P_j^\downarrow} c_j\gamma_j\phi_j \right), & \omega_j^k\in\Omega_j^\downarrow.
\end{cases}
\label{couplefunc}
\end{equation}
The resulting decision-dependent probability distribution is~$\widetilde{\mathbb P}_j$:
$\widetilde{\mathbb P}_j(\xi_j=\omega_j^k) = \widetilde p_j^k, k\in K_j$.
\end{definition}
\vspace{-0.05in}
The distorted probabilities are linked to the MPS prepositioning and deployment decisions through:
\begin{equation}
\widetilde p_j^k =
\widetilde g_j(\gamma_j,\phi_j;c_j,\omega_j^k),
\qquad j\in I,\; k\in K_j.
\label{LINKING}
\end{equation}

Proposition~\ref{REM0} establishes the main properties of the decision-dependent probability distribution.
\vspace{-0.05in}
\begin{prop}[Properties of Node-Level Coupling Function]
\label{REM0}
Suppose that $P_j^\uparrow>0$, $P_j^\downarrow>0$, and that $c_j$ satisfies \eqref{cj-admissible}.
Then, for every feasible $(\gamma_j,\phi_j)\in\Pi_j$, the coupling function $\widetilde g_j$ satisfies the following properties:
\begin{enumerate}[(i)]
\item \textbf{Probability distribution.} $\widetilde p_j^k\geq 0$ for all $k\in K_j$, and $\sum_{k\in K_j}\widetilde p_j^k=1$.
\item \textbf{Invariance.} For every $\omega_j^k\in\Omega_j^0$, we have $\widetilde p_j^k=p_j^k$.
\item \textbf{Probability increase.} For every $\omega_j^k\in\Omega_j^\uparrow$, we have $\widetilde p_j^k\geq p_j^k$. 
\item \textbf{Probability decrease.} For every $\omega_j^k\in\Omega_j^\downarrow$, we have $\widetilde p_j^k\leq p_j^k$.
\item \textbf{First-order stochastic dominance and monotonicity of distorted distribution.} The distorted cumulative distribution function $\widetilde F_{\xi_j\mid\gamma_j,\phi_j}(x) = \sum_{\omega_j^k\leq x}\widetilde p_j^k$ satisfies $\widetilde F_{\xi_j\mid\gamma_j,\phi_j}(x) \geq F_j(x)$ for all $x\in\mathbb R$, and is nondecreasing in the product $\gamma_j\phi_j$ for every fixed $x$.
\end{enumerate}
\end{prop}
The proof of Proposition~\ref{REM0} is given in Section~\ref{pf-REM0} of the E-Companion.
Property (v) establishes a first-order stochastic dominance relationship between the baseline and distorted ENS distributions. As $\gamma_j\phi_j$ increases, the distorted ENS distribution becomes first-order stochastically smaller, reflecting the shift of probability mass toward lower-ENS outcomes.

%%%%%%%%%%%%%%%%%%%%%%%%%%%%%%%%%%%%%%%%%%%%%%%%%%%%%%%%%%
%---------------------------------------------------------

%%%%%%%%%%%%%%%%%%%%%%%%%%%%%%%%%%%%%%%%%%%%%%%%%%%%%%%%%%
%---------------------------------------------------------
\subsubsubsection{Individual Chance Constraint Model with Decision-Dependent Probabilities} 
We now present model \textbf{DD}$p$\textbf{-I}, which combines the coupling function of Definition~\ref{def1} with the deterministic constraints governing MPS prepositioning, dispatch, and power flow:
% The objective and the chance constraints are stated below; the three components of the feasible set $\mathcal{X}:= \mathcal{X}_P \cap \mathcal{X}_B \cap \mathcal{X}_D$ are specified in Sections~\ref{sect-cstr-pd} and~\ref{sect-cstr-dd}.
\begin{subequations} \label{cc_ddp_i}
\begin{flalign}
\quad \textbf{DD$p$-I:} \quad \quad \min & \; \sum_{j \in I} q_j \label{new-obj} \\
\text{s.t.}  
& \; \Ptil_{\xi_j | \gamma_j, \phi_j} (\xi_j  \leq q_j)  \ge \alpha_j, \quad 
     \forall j \in I \label{ICC-1} \\
     & \; \mathbb{P}_{\eta}(- \eta_{l}^{\varrho} \leq f_{l}^{\varrho} \leq \eta_{l}^{\varrho}, \varrho \in \{a,r\}, \forall l \in \hat{L}) \ge \hat{\alpha}^{L} &&
    \label{JCC-2} \\
    &\;  \mathbf{x} \in \mathcal{X} \label{constr-agg}
\end{flalign}
\end{subequations}
The objective function \eqref{new-obj} minimizes the total ENS threshold $\sum_{j\in I} q_j$ guaranteed at the prescribed reliability levels $\alpha_j, j\in I$. The decision-dependent individual chance constraint \eqref{ICC-1} requires that the distorted probability of the event ${\xi_j \leq q_j}$ be at least the prescribed reliability level $\alpha_j$. The notation $\Ptil_{\xi_j \mid \gamma_j, \phi_j}$ highlights the dependence of the distorted probability distribution on the decision variables $\phi_j$ and $\gamma_j$ (see Definition~\ref{def1}).
Let $\hat{L}$ denote the set of vulnerable power lines, and let $\eta_l^{\varrho}$ ($\varrho\in{a,r}$) represent the active and reactive capacities of line $l$ under uncertain disaster impacts, respectively. 
The decision-independent joint chance constraint \eqref{JCC-2} requires that the probability of the active (resp., reactive) power flow remaining within the corresponding line capacity $-\eta_l^a \leq f_l^a \leq \eta_l^a$ (resp., $-\eta_l^r \leq f_l^r \leq \eta_l^r$) be at least the reliability level $\hat{\alpha}^L$. 
The notation $\mathbb{P}_{\eta}$ emphasizes that this probability distribution depends solely on the  occurrence of the extreme event and is therefore independent of the decision variables. Constraint \eqref{constr-agg} reflects that the aggregated decision vector $\mathbf{x}$ must belong to the mixed-integer linear feasible set $\mathcal{X} = \mathcal{X}_B \cap \mathcal{X}_P \cap \mathcal{X}_D$. The set $\mathcal{X}_B$ collects the power flow and balance constraints based on the linearized DistFlow equations (\citeauthor{baran1989network}, \citeyear{baran1989network}), in which the capacity limits of the vulnerable lines are enforced probabilistically through \eqref{JCC-2}. The set $\mathcal{X}_P$ collects the MPS prepositioning and dispatching constraints, whose  here-and-now decisions are made before the uncertainty is realized. Both sets are stated in full in Section~\ref{ec-constr} of the E-Companion. The set $\mathcal{X}_D$ which defines the auxiliary variables of the coupling function is specified next.
 
\noindent 
\textbf{Decision dependency constraints defining $\mathcal{X}_D$:}
%\subsubsubsection{Definition of the Decision-Dependent Auxiliary Variables}
%\label{sect-cstr-dd}
The auxiliary variables entering the coupling function of Definition~\ref{def1} are defined by the following mixed-integer linear feasible set:
\begin{comment}
\begin{subequations}
\begin{empheq}[left={\mathcal{X}_D := \;\empheqlbrace}]{align}
& \sum_{m \in M}(2\beta_{mjr} + \beta_{mju}) = \phi_{j},
    && \forall j \in I \label{def_delta} \\
& \sum_{m \in M}\sum_{i \in I^c} z_{mij}^{a} = \gamma_{j} D_{j}^{a},
    && \forall j \in I \label{eq6} \\
& \phi_j \in \{0, 1, \dots, b+|M|\};\ \gamma_j \in [0,1],
    && \forall j \in I \label{dd-types}
\end{empheq}
\end{subequations}
\end{comment}
\vspace{-0.1in}
\begin{subequations}
\begin{empheq}[left={\mathcal{X}_D := \;\empheqlbrace}]{align}
& \sum_{m \in M} \left(w_r\beta_{mjr}+w_u\beta_{mju}\right) = \phi_j, && \forall j \in I \label{def_delta} \\
& \sum_{m \in M}\sum_{i \in I^c} z_{mij}^{a} = \gamma_j D_j^{a}, && \forall j \in I \label{eq6} \\
& \phi_j \in \left\{0,1,\dots, \phi_j^{\max} \right\};
\quad \gamma_j \in [0,1], && \forall j \in I. 
\label{dd-types}
\end{empheq}
\end{subequations}
Constraint~\eqref{def_delta} defines the auxiliary variable $\phi_j$, which measures the deployment effectiveness at node $j$ by weighting MPSs prepositioned at rural and urban depots by $w_r$ and $w_u$, respectively. Constraint~\eqref{eq6} defines $\gamma_j$ as the fraction of the active power demand at node $j$ supplied by the MPSs; since the total active power supplied to node $j$ cannot exceed its demand $D_j^a$ (constraint~\eqref{z_demand} in the E-Companion), $\gamma_j\in[0,1]$. Constraint~\eqref{dd-types} defines the variable domains.
The variables $\phi_j$ and $\gamma_j$ enter the model through the decision-dependent individual chance constraint~\eqref{ICC-1} and determine, through the coupling function of Definition~\ref{def1}, the distortion of the
baseline ENS probabilities.

The decision-dependent individual chance constraints~\eqref{ICC-1} introduce nonlinearities through the product $\gamma_j\phi_j$ appearing in the coupling function of Definition~\ref{def1}, and the feasible region of \textbf{DD$p$-I} is nonconvex because both chance constraints define nonconvex feasible sets.

%%%%%%%%%%%%%%%%%%%%%%%%%%%%%%%%%%%%%%%%%%%%%%%%%%%%%%%%%%%%%%%%%%%%%%%%%%%%%%%
% \vspace{-0.1in}
\subsubsection{Joint Chance Constraint Model with Decision-Dependent Probabilities} \label{cc-dd$p$-j} \label{sec-subnetworks}
\vspace{-0.05in}
Many natural disasters, such as hurricanes and wildfires, damage several neighboring power lines along a common trajectory. Because power distribution systems are radial, the failure of only a few vulnerable lines may disconnect entire subnetworks, simultaneously interrupting service to multiple downstream nodes. Let $\mathbb{S}$ denote the set of subnetworks induced by the disrupted power lines (Figure~\ref{fig:simple} in the E-Companion illustrates a system partitioned into three subnetworks). The ENSs at nodes in the same subnetwork are jointly affected by the failures that disconnect the subnetwork and by the subsequent restoration process, and may therefore be statistically dependent. We therefore extend \textbf{DD$p$-I} to a model with decision-dependent joint chance constraints, called \textbf{DD$p$-J}, in which the probability distribution is defined over the joint ENS outcomes of the nodes within each subnetwork.

%%%%%%%%%%%%%%%%%%%%%%%%%%%%%%%%%%%%%%%%%%%%%%%%
\subsubsubsection{Homogeneously Distorted Set for Subnetwork}
\label{SUBN}
\vspace{-0.05in}
The uncertainty in subnetwork $S$ is represented by the random vector $\bar{\boldsymbol{\xi}}_{S}=(\xi_j)_{j\in S}$ with finite support $\bar{\Omega}_{S}$, scenario index set $\bar{K}_{S}$, and $k$th realization (scenario) $\bar{\boldsymbol{\omega}}^{k}_{S}$. The severity of a scenario is assessed against the user-defined threshold $\bar{\boldsymbol{r}}=(r_j)_{j\in I}$, whose component $r_j$ is the ENS level beyond which the ENS at node $j$ is deemed severe; we write $\bar{\boldsymbol{r}}_{|S}=(r_j)_{j\in S}$ for its restriction to the nodes of $S$. Analogously to Section~\ref{sect-hd1}, the scenario set is partitioned into three HD sets:
\begin{equation}
\label{hd-sets-vec}
\begin{cases}
\bar{\Omega}^{0}_{S}
 :=
 \left\{
 \bar{\boldsymbol{\omega}}^{k}_{S} :
 \bar{\boldsymbol{\omega}}^{k}_{S}=\boldsymbol{0},
 \; k\in\bar{K}_{S} \right\} \ ,
 & S\in\mathbb{S}
 \\[2mm]
\bar{\Omega}^{\downarrow}_{S}
 :=
 \left\{
 \bar{\boldsymbol{\omega}}^{k}_{S} :
 \bar{\boldsymbol{\omega}}^{k}_{S} \not\leq
 \bar{\boldsymbol{r}}_{|S},  \; k\in\bar{K}_{S}
 \right\} \ ,
 & S\in\mathbb{S}
 \\[2mm]
\bar{\Omega}^{\uparrow}_{S}
 :=
 \left\{
 \bar{\boldsymbol{\omega}}^{k}_{S} :
 \boldsymbol{0} \neq \bar{\boldsymbol{\omega}}^{k}_{S} \leq \bar{\boldsymbol{r}}_{|S}, \; k\in\bar{K}_{S}
 \right\},
 & S\in\mathbb{S}
\end{cases}
\end{equation}
where all vector inequalities are understood componentwise. The set $\bar{\Omega}^{0}_{S}$ contains the scenarios with no interruption anywhere in the subnetwork, whose probabilities remain unchanged because MPS deployment affects the restoration process rather than the occurrence of a natural disaster; $\bar{\Omega}^{\uparrow}_{S}$ contains the minor ENS scenarios, whose probabilities increase under MPS deployment; and $\bar{\Omega}^{\downarrow}_{S}$ contains the severe ENS scenarios, whose probabilities decrease. The classification is deliberately asymmetric: a scenario is minor only if \emph{every} node in the subnetwork stays within its threshold, whereas it is severe as soon as \emph{at least one} node exceeds its threshold. This reflects the joint reliability requirement that all nodes in the subnetwork satisfy their ENS thresholds simultaneously and is consistent with the joint chance constraint~\eqref{constr-c-jcc}. In particular, mixed scenarios, in which some nodes are within their thresholds while at least one node exceeds its threshold, are classified as severe.

%%%%%%%%%%%%%%%%%%%%%%%%%%%%%%%%%%%%%%%%%%%%%%%%%%%%%%%%%%%%%%%%
\subsubsubsection{Coupling Function for Joint Decision-Dependent Chance Constraint}
\label{COUPLING-JOINT}

The coupling function of Section~\ref{CC-DD$p$-I} extends from individual nodes to subnetworks, with the probability distortion now driven by the aggregate deployment decisions over each subnetwork:
\begin{align}
\bar{\gamma}_{S} &=
\frac{\sum_{m\in M} \sum_{i\in I^{c}\cap S} \sum_{j\in I_i} z^{a}_{mij}}
{\sum_{j\in S}D^{a}_{j}}, && \forall S\in\mathbb{S}
\label{AUX_gamma_S}
\\
\bar{\phi}_{S} &= \sum_{j\in S} \sum_{m\in M}
\left(w_r\beta_{mjr}+w_u\beta_{mju} \right), && \forall S\in\mathbb{S}
\label{AUX_phi_S}
\end{align}
The variable $\bar{\gamma}_S$ is the fraction of the active power demand within subnetwork $S$ supplied by the MPSs, and $\bar{\phi}_S$ is the subnetwork counterpart of $\phi_j$, a composite measure of the MPS support available to $S$ that is bounded above by $\bar\phi_S^{\max} := |S| \phi_j^{\max}$  (Lemma~\ref{lem-enum} in the E-Companion). The user-defined parameter $\bar c_S\geq 0$ controls the intensity of the decision-dependent distortion for subnetwork $S$ and may vary across subnetworks to capture heterogeneous restoration conditions.
Let $\hat p_S^k$ denote the baseline probability of scenario $\bar{\boldsymbol{\omega}}_S^k$, and define the aggregate baseline probability masses
\vspace{-0.06in}
\begin{equation}
\bar P_S^0 = \sum_{\bar{\boldsymbol{\omega}}_S^k\in\bar\Omega_S^0} \hat p_S^k, \qquad
\bar P_S^\uparrow =
\sum_{\bar{\boldsymbol{\omega}}_S^k\in\bar\Omega_S^\uparrow} \hat p_S^k,  \qquad
\bar P_S^\downarrow = \sum_{\bar{\boldsymbol{\omega}}_S^k\in\bar\Omega_S^\downarrow} \hat p_S^k, \qquad S\in\mathbb S,
\label{aggregate-prob-S}
\end{equation}
which satisfy $\bar P_S^0+\bar P_S^\uparrow+\bar P_S^\downarrow=1$. We assume throughout that $\bar P_S^\uparrow>0$ and $\bar P_S^\downarrow>0$, $S\in\mathbb S$.
To ensure that the distorted probabilities remain nonnegative for every feasible deployment decision, let $\bar\Pi_S$ denote the set of pairs $(\bar\gamma_S,\bar\phi_S)$ induced by feasible MPS prepositioning and deployment decisions, and let $\bar\pi_S^{\max} = \max\{ \bar\gamma_S\bar\phi_S: (\bar\gamma_S,\bar\phi_S)\in\bar\Pi_S \}$. For $\bar\pi_S^{\max}>0$, we assume that
\vspace{-0.06in}
\begin{equation}
0\leq\bar c_S\leq\bar c_S^{\max} :=
\frac{\bar P_S^\downarrow} {\bar P_S^\uparrow\bar\pi_S^{\max}}, \qquad S\in\mathbb S.
\label{c-S-admissible}
\end{equation}
If $\bar\pi_S^{\max}=0$, the value of $\bar c_S$ is immaterial.

\begin{definition}[Subnetwork Coupling Function]
\label{def2}
For each subnetwork $S\in\mathbb S$ and scenario
$\bar{\boldsymbol{\omega}}_S^k\in\bar\Omega_S$, the distorted probability $\bar p_S^k$ is defined by the coupling function $\bar g_S$ as follows:
\vspace{-0.06in}
\begin{equation}
\bar p_S^k =
\bar g_S \left( \bar\gamma_S,\bar\phi_S; \bar c_S,\bar{\boldsymbol{\omega}}_S^k \right) =
\begin{cases}
\hat p_S^k, & \bar{\boldsymbol{\omega}}_S^k\in\bar\Omega_S^0,
\\[1.5mm]
\hat p_S^k \left(1+\bar c_S\bar\gamma_S\bar\phi_S \right), & \bar{\boldsymbol{\omega}}_S^k\in\bar\Omega_S^\uparrow,
\\[1.5mm]
\hat p_S^k \left( 1- \dfrac{\bar P_S^\uparrow}{\bar P_S^\downarrow} \bar  c_S\bar\gamma_S\bar\phi_S \right),&\bar{\boldsymbol{\omega}}_S^k\in\bar\Omega_S^\downarrow.
\end{cases}
\label{couplefunc-vec}
\end{equation}
\end{definition}

For every feasible $(\bar\gamma_S,\bar\phi_S)\in\bar\Pi_S$ and every $\bar c_S$ satisfying~\eqref{c-S-admissible}, the coupling function $\bar g_S$ satisfies five properties analogous to those of the node-level coupling function in Proposition~\ref{REM0}: (i) \emph{probability distribution}: the distorted probabilities $\bar p_S^k$ are nonnegative and sum to one; (ii) \emph{invariance}: the probabilities of the scenarios in $\bar\Omega_S^0$ are unchanged; (iii) \emph{probability increase}: the probabilities of the scenarios in $\bar\Omega_S^\uparrow$ do not decrease; (iv) \emph{probability decrease}: the probabilities of the scenarios in $\bar\Omega_S^\downarrow$ do not increase; and (v) \emph{monotonicity}: the distorted joint cumulative distribution function dominates the baseline one and is nondecreasing in $\bar\gamma_S\bar\phi_S$. Unlike the node-level case, property (v) is guaranteed only at threshold vectors $\bar{\boldsymbol{x}}\geq\bar{\boldsymbol r}_{|S}$. The formal statement and proof are given in Proposition~\ref{prop2} in the E-Companion.

%%%%%%%%%%%%%%%%%%%%%%%%%%%%%%%%%%%%%%%%%%%%
\vspace{-0.07in}
\subsubsubsection{Joint Chance Constraint Model with Decision-Dependent Probabilities} \label{sec-cc-dd$p$-j}

Using the subnetwork coupling function, we formulate the stochastic programming model \textbf{DD$p$-J} with decision-dependent joint chance constraints. Model \textbf{DD$p$-J} has the same objective function~\eqref{j-new-obj} and decision-independent joint chance constraint~\eqref{JCC-2} as model \textbf{DD$p$-I}. The key difference lies in constraint~\eqref{constr-c-jcc}, which requires that, for every subnetwork $S\in\mathbb S$, the probability of simultaneously satisfying the ENS thresholds at all nodes in $S$ be at least the prescribed reliability level $\bar{\alpha}_S$:
\begin{subequations}
\begin{align}
\text{DD$p$-J:} \qquad
\min \quad
& \sum_{j\in I} q_j
\label{j-new-obj}
\\
\text{s.t.} \quad
&
\bar{\mathbb P}_{\bar{\boldsymbol{\xi}}_S
\mid\bar{\gamma}_S,\bar{\phi}_S}
\left(\xi_j\leq q_j,\ \forall j\in S \right)
\geq \bar{\alpha}_S, && \forall S\in\mathbb S
\label{constr-c-jcc}
\\
&
\sum_{m\in M} \sum_{i\in I^c\cap S} \sum_{j\in I_i} z^a_{mij} = \bar{\gamma}_S \sum_{j\in S}D_j^a, && \forall S\in\mathbb S
\label{constr-c-gamma}
\\
&
\bar{\phi}_S = \sum_{j\in S} \sum_{m\in M}
\left(w_r\beta_{mjr}+w_u\beta_{mju} \right),
&& \forall S\in\mathbb S
\label{constr-c-phi}
\\
&
\eqref{JCC-2};
\qquad
\bar{\gamma}_S\in[0,1];
\qquad
\bar{\phi}_S\in\mathbb Z_+;
\qquad
x\in\mathcal X_P\cap\mathcal X_B.
\notag
\end{align}
\end{subequations}
The notation $\bar{\mathbb P}_{\bar{\boldsymbol{\xi}}_S\mid\bar{\gamma}_S,\bar{\phi}_S}$ emphasizes that this joint distribution depends on the aggregate deployment decisions, and constraints~\eqref{constr-c-gamma} and~\eqref{constr-c-phi} define $\bar{\gamma}_S$ and $\bar{\phi}_S$ as in~\eqref{AUX_gamma_S} and~\eqref{AUX_phi_S}. As for \textbf{DD$p$-I}, the feasible region of \textbf{DD$p$-J} is nonconvex because of the chance constraints.
The next section develops a unified Boolean reformulation framework that yields deterministic equivalent reformulations for both \textbf{DD$p$-I} and \textbf{DD$p$-J}.

%%%%%%%%%%%%%%%%%%%%%%%%%%%%%%%%%%%%%%%%%%%%%%%%%%%%%%%%%%%%%%
%%%%%%%%%%%%%%%%%%%%%%%%%%%%%%%%%%%%%%%%%%%%%%%%%%%%%%%%%%%%%%
\vspace{-0.05in}
\section{\textcolor{black}{Boolean Reformulation Framework}} \label{sec-boolean-frame}

The scenario method is the standard approach to reformulate chance-constrained optimization problems with finite support. This method introduces one binary decision variable for each scenario together with constraints ensuring that the total probability of the ``satisfied'' scenarios is at least equal to the prescribed reliability level. 
Although the scenario-based reformulation yields an equivalent model,
%for both \textbf{DD$p$-I} and \textbf{DD$p$-J}, previous studies 
%(e.g., \citeauthor{2012Lejeune}, \citeyear{2012Lejeune}) 
its size grows with the number of scenarios, which can lead to severe computational difficulties when the support of the random vector is large. These difficulties are further amplified when the stochastic inequalities are nonlinear.
% since each scenario may generate nonlinear constraints and additional auxiliary variables or reformulation requirements, making the scenario-based approach less attractive for large-scale problems.
%previous studies have highlighted its computational limitations when the number of scenarios is large or when the stochastic inequalities are nonlinear, limitations that can be prohibitive in the era of big data.

To address this limitation, \citeauthor{2012Lejeune} (\citeyear{2012Lejeune}) proposed a Boolean reformulation framework (referred to hereafter as the \emph{standard Boolean reformulation}) for decision-independent joint chance-constrained problems. Rather than introducing one binary variable per scenario, the Boolean reformulation exploits the logical structure of the chance constraint to derive a more compact MILP formulation.

The decision-dependent probabilities considered in this paper introduce a fundamentally different challenge.
Indeed, under decision-dependent probabilities, the probability distribution depends on the decision variables. Consequently, whether a realization is $p$-sufficient or $p$-insufficient (see Section~\ref{sect-cp}) depends on the decisions and cannot be determined before solving the optimization problem. The standard Boolean reformulation, which relies on this classification being known a priori, therefore cannot be applied directly. This motivates the development of a new Boolean reformulation framework for chance-constrained models with decision-dependent probabilities.

The reformulation is developed in several stages. Section~\ref{sec-bool-prelim} introduces preliminary concepts and notation underlying the Boolean reformulation. Sections~\ref{sec-br-dd-icc} and~\ref{sec-br-dd-jcc} develop exact Boolean reformulations for the decision-dependent individual \textbf{DD$p$-I} and the joint \textbf{DD$p$-J} models, respectively.

Two preliminary reformulation steps are used throughout this section. First, the Boolean reformulation applies to chance constraints in which a linear function of the decision variables is compared componentwise with a random vector. Since the decision-independent chance constraint~\eqref{JCC-2} imposes two-sided bounds $-\eta^{\varrho}_l\leq f^{\varrho}_l\leq\eta^{\varrho}_l$ on the line flows, we use its equivalent matrix form
\vspace{-0.1in}
\begin{equation}
\mathbb{P}_{\boldsymbol \eta}(\mathbf{T}\mathbf{f} - \boldsymbol{\eta} \geq \mathbf{0}) \geq \hat{\alpha}^L,
\label{jcc-matrix}
\end{equation}
\vspace{-0.35in}

\noindent
derived in Lemma~\ref{matrix} in the E-Companion, where $\mathbf{T}$ is a deterministic technology matrix, $\mathbf{f}$ is the vector of active and reactive flows on the vulnerable lines, and $\boldsymbol{\eta}$ is the $4|\hat L|$-dimensional random vector in which each negative line capacity appears twice. Second, the bilinear terms arising in the reformulations are linearized with the standard inequalities of Definition~\ref{def-mccormick} in the E-Companion: the Fortet set $\mathcal{F}^{z}_{y_1y_2}$ enforces $z=y_1y_2$ for binary variables $y_1$ and $y_2$, and the McCormick set $\mathcal{M}^{z}_{yx}$ enforces $z=yx$ for a binary variable $y$ and a bounded continuous variable $x$. In both sets, the superscript denotes the auxiliary product variable and the subscripts denote the two factors.

%%%---------------------------------------------------------------------
\subsection{Preliminaries on Boolean Reformulation} \label{sec-bool-prelim}

We now introduce the concepts that underlie the Boolean reformulation framework. To facilitate the exposition, we first present these concepts in the context of the decision-independent chance constraint~\eqref{jcc-matrix}.
These same concepts will subsequently serve for the new Boolean reformulation developed for the decision-dependent chance constraints~\eqref{ICC-1} and~\eqref{constr-c-jcc}.

%At a high level, 
The method proceeds in three steps. 
First, it exploits the concept of $p$-sufficiency. 
%: a realization is $p$-sufficient if the joint distribution assigns at least the prescribed reliability level to the event that the random vector does not exceed it. 
Rather than enumerating scenarios, the method identifies, for each component of the random vector, the marginal realizations, called \emph{cutpoints}, that are compatible with the reliability requirement, and assembles them into candidate vectors, called \emph{recombinations}. 
Second, a binarization step maps each recombination to a binary image. The recombinations are then partitioned into $p$-sufficient and $p$-insufficient sets, which define a partially specified Boolean function whose truth table characterizes whether the chance constraint is satisfied. Third, this Boolean function is represented by a system of mixed-integer linear inequalities, yielding a deterministic equivalent that can be solved with off-the-shelf MILP solvers.
%%%%%%%%%%%%%%%%%%%%%%%%%%%%%%%%%%%%%%%%%%%%%%%%%%%%%%%%%%%%%%%%%%%%
\vspace{-0.1in}
\subsubsection{Cutpoint and Recombination} \label{sect-cp}
\vspace{-0.05in}
This subsection formalizes the first step outlined above by defining the cutpoints and recombinations of the random vector $\boldsymbol{\eta}$. Cutpoints record, for each component, the (marginal) scenario values satisfying the reliability level, while recombinations assemble these cutpoints into candidate vectors.

Recall that $\boldsymbol{\eta}$ (see \eqref{jcc-matrix}) is a random vector of dimension $4|\hat{L}|$. Let $\bar{I}=\{1,\dots,4|\hat{L}|\}$ index its components, so
that each $\eta_i$, $i\in\bar{I}$ is a univariate random variable, namely the $i$-th component of $\boldsymbol{\eta}$. Let $\hat{\Omega}_{\eta}$ denote the finite support of
$\boldsymbol{\eta}$, with realizations $\hat{\boldsymbol{\eta}}^{k}$, $k\in\hat{K}$, and
let $\mathbb F$ and $\mathbb F_i$ be the joint and $i$-th marginal cumulative distribution functions of
$\boldsymbol{\eta}$ and $\eta_i$, respectively. Throughout, $p$ denotes the prescribed
reliability level, which equals $\hat{\alpha}^{L}$ for constraint~\eqref{jcc-matrix}; we
retain the generic symbol $p$ because the same concepts are reused in Sections~\ref{sec-br-dd-icc}--\ref{sec-br-dd-jcc} with the levels $\alpha_j$ and $\bar{\alpha}_S$.

\begin{definition}[$p$-sufficiency] \label{def-psuff}
Let $\widehat{\boldsymbol{\eta}}\in\mathbb{R}^{4|\widehat L|}$ be a deterministic vector.
%A realization 
The point $\hat{\boldsymbol{\eta}}$ is \emph{$p$-sufficient} if $\mathbb F(\hat{\boldsymbol{\eta}})=\mathbb{P}(\boldsymbol{\eta}\le\hat{\boldsymbol{\eta}})\ge p$, and \emph{$p$-insufficient} otherwise.
\end{definition}
%The characterization of $p$-sufficiency in Definition~\ref{def-psuff} implies a necessary condition on each component of a $p$-sufficient realization. Specifically, if $\widehat{\boldsymbol{\eta}}^k$ is $p$-sufficient, then $F(\widehat{\boldsymbol{\eta}}^k)\leq F_i(\widehat{\eta}_i^k)$ for every $i\in\bar I$, since the event ${\boldsymbol{\eta}\leq\widehat{\boldsymbol{\eta}}^k}$ is contained in the event ${\eta_i\leq\widehat{\eta}_i^k}$. Therefore, $F(\widehat{\boldsymbol{\eta}}^k)\geq p$ implies that each component of $\widehat{\boldsymbol{\eta}}^k$ must satisfy the univariate quantile condition

We first apply Definition~\ref{def-psuff} to the realizations $\widehat{\boldsymbol{\eta}}^k\in\widehat{\Omega}_{\eta}$ in order to identify the component values that may belong to a $p$-sufficient realization. If $\widehat{\boldsymbol{\eta}}^k$ is $p$-sufficient, then $\mathbb F(\widehat{\boldsymbol{\eta}}^k)\leq \mathbb F_i(\widehat{\eta}_i^k)$ for every $i\in\bar I$, since the event ${\boldsymbol{\eta}\leq\widehat{\boldsymbol{\eta}}^k}$ is contained in the event ${\eta_i\leq\widehat{\eta}_i^k}$. Therefore, $\mathbb F(\widehat{\boldsymbol{\eta}}^k)\geq p$ implies that each component of $\widehat{\boldsymbol{\eta}}^k$ must satisfy the univariate quantile condition:
\vspace{-0.1in}
\begin{equation}
\mathbb F_i(\widehat{\eta}_i^k)\geq p,
\quad i\in\bar I \ .
\label{eq-quantile}
\end{equation}
\vspace{-0.35in}

\noindent
Condition~\eqref{eq-quantile} is necessary but not sufficient, since a vector whose every component satisfies the marginal quantile condition is not necessarily $p$-sufficient. Nevertheless, condition~\eqref{eq-quantile} identifies, for each component $\eta_i$, the possible  values that may belong to a $p$-sufficient realization. These values are collected in the cutpoint sets defined next.

\begin{definition}[Cutpoint] \label{def-cut}
For each component $i\in\bar{I}$, the \emph{cutpoint set} 
\vspace{-0.1in}
\begin{equation}
C_{i}=\bigl\{\hat{\eta}^{k}_i: \mathbb F_i(\hat{\eta}^{k}_i)\ge p,\ k\in\hat{K}\bigr\},
\end{equation}
\vspace{-0.35in}

\noindent
is the set of realized values of $\eta_i$ satisfying the univariate quantile
inequality. Sorted in ascending order and denoted $\hat{c}_{i1}<\hat{c}_{i2}<\ldots<\hat{c}_{in_i}$, its elements are the \emph{cutpoints} of $\eta_i$, and $n_i=|C_i|$ is their number.
\end{definition}
\vspace{-0.15in}

\noindent
The cutpoint sets retain, for each component, only the scenario values satisfying the necessary univariate quantile condition~\eqref{eq-quantile}. Since this condition is not sufficient for $p$-sufficiency, satisfying the marginal conditions componentwise does not establish $p$-sufficiency. We therefore combine one cutpoint from each component to form a recombination, whose joint cumulative probability can subsequently be evaluated to determine its $p$-sufficiency.
\begin{definition}[Recombination] \label{def-recomb}
A \emph{recombination} is a vector
$\hat{\boldsymbol{\eta}}=(\hat{c}_{1g_{1}},\dots,\hat{c}_{|\bar{I}|\,g_{|\bar{I}|}})$
formed by selecting one cutpoint $\hat{c}_{ig_i}\in C_i$ for each $i\in\bar{I}$. The set of all recombinations is the Cartesian product:
\vspace{-0.1in}
\begin{equation}
H=C_{1}\times C_{2}\times\ldots\times C_{|\bar{I}|}.
\label{eq-recomb-set}
\end{equation}
\end{definition}
\vspace{-0.15in}

\noindent
A recombination need not itself be a realization of $\boldsymbol{\eta}$, since its components are selected independently from their respective cutpoint sets. 
Every $p$-sufficient realization belongs to $H$, since each of its components necessarily satisfies \eqref{eq-quantile}. Thus, $H$ contains all realizations that can possibly be $p$-sufficient, together with additional recombinations that may not belong to the support $\widehat{\Omega}_{\eta}$.

We further partition the set $H$ into
\vspace{-0.1in}
\begin{equation}
H^{+}=\{\hat{\boldsymbol{\eta}}\in H : \mathbb F(\hat{\boldsymbol{\eta}})\ge p\}
\quad\text{and}\quad
H^{-}=\{\hat{\boldsymbol{\eta}}\in H : \mathbb F(\hat{\boldsymbol{\eta}})<p\},
\end{equation}
\vspace{-0.315in}

\noindent
the sets of $p$-sufficient and $p$-insufficient recombinations, with $\hat{K}^{-}$ the index set of $H^{-}$. The reformulation uses this partition to encode exactly when the joint chance constraint \eqref{jcc-matrix} holds.

%%%%%%%%%%%%%%%%%%%%%%%%%%%%%%%%%%%%%%%%%%%%%%%%%%%%%%%%%%%%
%%%%%%%%%%%%%%%%%%%%%%%%%%%%%%%%%%%%%%%%%%%%%%%%%%%%%%%%%%%%
\vspace{-0.1in}
\subsubsection{Binarization} \label{sec-bin}
%The recombinations of Section~\ref{sect-cp} are vectors of real-valued cutpoints, whereas the Boolean reformulation operates on binary representations. 
This subsection defines the \emph{binarization} process that maps each recombination to a binary image, recording for each component which cutpoints it meets or exceeds.

Recall from Definition~\ref{def-cut} that component $\eta_i$ has $n_i$ cutpoints
$\hat{c}_{i1}<\ldots<\hat{c}_{in_i}$. The binarization process maps each real-valued component $\hat{\eta}^{k}_i$ of a recombination into a binary vector $\hat{\boldsymbol{\beta}}^{k}_i=(\hat{\beta}^{k}_{i1},\dots,\hat{\beta}^{k}_{in_i})$
whose $g$-th entry indicates whether $\hat{\eta}^{k}_i$ reaches the $g$-th cutpoint:
\vspace{-0.05in}
\begin{equation}
\hat{\beta}^{k}_{ig}=\mathbb{I}\{\hat{\eta}^{k}_i \ge \hat{c}_{ig}\},
\qquad g=1,\dots,n_i,\ i\in\bar{I},
\label{eq-binarize}
\end{equation}
where $\mathbb{I}\{\cdot\}$ denotes the indicator function, equal to 1 if its argument holds and 0 otherwise.

The binary image of a recombination $\hat{\boldsymbol{\eta}}^{k}$ is the concatenation
$\hat{\boldsymbol{\beta}}^{k}=(\hat{\boldsymbol{\beta}}^{k}_1,\dots,\hat{\boldsymbol{\beta}}^{k}_{|\bar{I}|})$
of its component images, a binary vector of dimension $n=\sum_{i\in\bar{I}}n_i$. Because the cutpoints are sorted in ascending order, each image $\hat{\boldsymbol{\beta}}_i^k$ is nonincreasing in $g$: if $\hat{\eta}_i^k\geq\hat{c}_{ig}$, then
$\hat{\eta}_i^k\geq\hat{c}_{ig'}$ for all $g'<g$. 
Moreover, since each component $\hat{\eta}^{k}_{i}$ of a recombination is itself a cutpoint, say $\hat{\eta}^{k}_{i}=\hat{c}_{ig^{*}}$, the image $\hat{\boldsymbol{\beta}}^{k}_{i}$ has $\hat{\beta}^{k}_{ig}=1$ for $g\le g^{*}$ and $\hat{\beta}^{k}_{ig}=0$ for $g>g^{*}$. 
Hence, the number of ones in $\hat{\boldsymbol{\beta}}^{k}_{i}$ equals $g^{*}$ (i.e., the position of the selected cutpoint); hence, the image identifies that cutpoint uniquely. Hence, the mapping~\eqref{eq-binarize} is one-to-one on the recombination set $H$ and preserves the partition of Section~\ref{sect-cp}: the binary images of $H^+$ and $H^-$ remain disjoint. This disjointness allows the $p$-sufficient and $p$-insufficient recombinations to be separated by the mixed-integer inequalities derived in Section~\ref{sec-br-did} in the E-companion.

%%%%%%%%%%%%%%%%%%%%%%%%%%%%%%%%--------------------------------------------
For the decision-independent joint chance constraint~\eqref{JCC-2}, the probability distribution $\mathbb{P}_{\eta}$ does not depend on the decision variables. Hence, the partition of $H$ into $H^{+}$ and $H^{-}$ is known before solving the optimization problem, and the concepts above yield the standard Boolean reformulation of \citeauthor{2012Lejeune} (\citeyear{2012Lejeune}), which replaces~\eqref{JCC-2} with the mixed-integer linear constraints~\eqref{b-did-1}--\eqref{b-did-4} (Lemma~\ref{bool-reform-did} in the E-Companion). 
Since~\eqref{JCC-2} appears unchanged in both \textbf{DD$p$-I} and \textbf{DD$p$-J}, this same reformulation is used in both Boolean models \textbf{B-DDI} and \textbf{B-DDJ}. 

%%%%%%%%%%%%%%%%%%%%%%%%%%%%%%%%%%%%%%%%%%%%%%%%%
\vspace{-0.025in}
\subsection{Boolean Reformulation of Decision-Dependent Individual Chance Constraint} \label{sec-br-dd-icc}

The standard Boolean reformulation (Section~\ref{sec-br-did} in the E-Companion) cannot be applied directly to the decision-dependent individual chance constraint~\eqref{ICC-1}, because the distorted cumulative distribution function of $\xi_j$ depends, through the coupling function of Definition~\ref{def1}, on the deployment decisions $(\gamma_j,\phi_j)$. Consequently, whether a realization $\omega_j^k$ satisfies the required probability level $\alpha_j$ may change with the decisions, and the cutpoints of Section~\ref{sect-cp} cannot be constructed in advance. We therefore construct, before optimization, a decision-independent master set containing every realization that can become $p$-sufficient under at least one feasible deployment.

\vspace{-0.1in}
\begin{definition}[Candidate cutpoint set]
\label{def-cand-cut}
Let $\Pi_{j}=\big\{(\gamma_{j},\phi_{j}):\mathbf{x}\in\mathcal{X}\big\}$
denote the projection of the feasible set $\mathcal{X}$ onto the auxiliary variables $(\gamma_{j},\phi_{j})$ associated with node $j$. For each node $j\in{I}$, let
\vspace{-0.075in}
\begin{equation}\label{eq-cand-cut}
\tilde{C}_{j}=\Big\{\omega^{k}_{j}\in\Omega_{j}:\
\exists\,(\gamma_{j},\phi_{j})\in\Pi_{j}
\ \text{such that}\
\Ftil_{\xi_{j}|\gamma_{j},\phi_{j}}(\omega^{k}_{j})\ge\alpha_{j}\Big\}
\end{equation}
denote the set of realizations whose distorted cumulative probability attains the reliability level $\alpha_{j}$ for at least one feasible solution $(\gamma_{j},\phi_{j})$. Its elements are the candidate cutpoints of node $j$.
\end{definition}
\vspace{-0.1in}
Membership in $\widetilde C_j$ can be determined before solving the optimization model. 
By Proposition~\ref{REM0}(v), for every fixed realization $\omega_j^k$, the distorted cumulative distribution function $\widetilde F_{\xi_j\mid\gamma_j,\phi_j}(\omega_j^k)$ is nondecreasing in the product $\gamma_j\phi_j$. 
Hence, $\omega_j^k$ belongs to $\widetilde C_j$ if and only if it is $p$-sufficient when $\gamma_j\phi_j$ takes its largest feasible value $\pi_j^{\max}$. Since this condition does not depend on the decision variables, $\widetilde C_j$ can be constructed before solving the optimization model.
Let $n_{j}=|\tilde{C}_{j}|$. We construct $\tilde{C}_j$ in three steps:
\vspace{-0.3in}
\begin{enumerate}
\item[(i)] Sort its elements in decreasing order, $\tilde{c}^{1}_j > \tilde{c}^{2}_j
> \ldots > \tilde{c}^{n_j}_j$, where $\tilde{c}^{g}_j$ denotes the $g$-th largest candidate cutpoint.
\vspace{-0.06in}
\item[(ii)] Calculate the gap parameters $\delta^{g}_j=\tilde{c}^{g}_j-\tilde{c}^{g+1}_j$
for $g<n_j$, and $\delta^{n_j}_j=\tilde{c}^{n_j}_j$.
\vspace{-0.06in}
\item[(iii)] Associate a binary variable $\tilde{z}^{g}_j$ with each candidate cutpoint $\tilde{c}^{g}_j$, equal to $1$ if node $j$'s selected ENS threshold is at least
$\tilde{c}^{g}_j$.
\end{enumerate}
Using the above notation, Theorem~\ref{thm-b-did} provides an exact reformulation of the decision-dependent individual chance constraint~\eqref{ICC-1}.
\vspace{-0.05in}
\begin{theorem} \label{thm-b-did}
Let $\Ftil_{\xi_j\mid\gamma_j,\phi_j}$ be the distorted cumulative distribution
%function 
of $\xi_j$. The set of constraints
\begin{subequations} \label{form-b-icc-equ}
\begin{align}
& \tilde{z}^{g-1}_j \ge \tilde{z}^{g}_j,
  && g\in\{2,\dots,n_j\},\ j\in I \label{b-order}\\
& \Ftil_{\xi_j\mid\gamma_j,\phi_j}(\tilde{c}^{g}_j) \ge \alpha_j\tilde{z}^{g}_j,
  && g\in\{1,\dots,n_j\},\ j\in I \label{b-cdf}\\
& q_j \ge \tilde{c}^{1}_j - \sum_{g=1}^{n_j-1}\tilde{z}^{g+1}_j\delta^{g}_j,
  && j\in I \label{b-condition}\\
& \sum_{g=1}^{n_j}\tilde{z}^{g}_j \ge 1,
  && j\in I \label{z-sum}\\
& \tilde{z}^{g}_j \in\{0,1\},
  && g\in\{1,\dots,n_j\},\ j\in I \label{b_all}
\end{align}
\end{subequations}
is equivalent to the decision-dependent individual chance constraint~\eqref{ICC-1}.
\end{theorem}

The proof of Theorem~\ref{thm-b-did} is included in the E-Companion~\ref{pf-thm-b-did}. Constraint~\eqref{b-cdf} is nonconvex, because the distorted cumulative distribution function $\Ftil_{\xi_j\mid\gamma_j,\phi_j}$ sums the distorted probabilities $\tilde{p}^{k}_j$, each of which involves the bilinear term $\gamma_j\phi_j$ through the coupling function (Definition~\ref{def1}). Lemma~\ref{coro1} in  the E-Companion replaces~\eqref{b-cdf} with the equivalent mixed-integer linear constraints~\eqref{b-cum}--\eqref{b-mc-tau}, obtained by a binary expansion of $\phi_j$ and McCormick inequalities for the products of $\gamma_j$ with the resulting binary variables. 

Combining Theorem~\ref{thm-b-did}, the Boolean reformulation of constraint~\eqref{JCC-2} (Lemma~\ref{bool-reform-did}), and Lemma~\ref{coro1} yields the MILP formulation \textbf{B-DDI} equivalent to \textbf{DD$p$-I}.
\begin{corollary} \label{def-b-dd$p$-i}
The MILP problem \textbf{B-DDI} is equivalent to problem \textbf{DD$p$-I}:
    \begin{align}
        \textbf{B-DDI:} \quad  \min & \ \sum_{j \in I}q_j \\
            s.to \;  
            &\ \eqref{b-order}; \ \eqref{b-condition} - \eqref{b_all}; \ \eqref{b-did-1} - \eqref{b-did-4}; \ \eqref{b-cum}-\eqref{b-mc-tau} \notag \\
            &\ \mathbf{x} \in \mathcal{X} \notag
    \end{align}
\end{corollary}
% which minimizes $\sum_{j\in I}q_j$ subject to~\eqref{b-did-1}--\eqref{b-did-4}, \eqref{b-order}, \eqref{b-condition}--\eqref{b_all}, \eqref{b-cum}--\eqref{b-mc-tau}, and $\mathbf{x}\in\mathcal{X}$, and is equivalent to \textbf{DD$p$-I}. The complete formulation of \textbf{B-DDI} is stated in Corollary~\ref{def-b-dd$p$-i} in the E-Companion.
% \MFil{I would try to, put the formulation back in the text. \WMR{WM:Brought back the B-DDI and made some adjustment to flow right.}}

% The result follows immediately by combining Theorem~\ref{thm-b-did} and Lemma~\ref{coro1}.

%%%%--------------------------------------------------------------
\vspace{-0.125in}
\subsection{Boolean Reformulation of Decision-Dependent Joint Chance Constraint} \label{sec-br-dd-jcc}

We now turn to the decision-dependent joint chance constraint~\eqref{constr-c-jcc}. As in the individual case, the distorted probabilities depend on the deployment decisions, now through $(\bar\gamma_S,\bar\phi_S)$, so whether a given recombination is $p$-sufficient cannot be determined before optimization. The approach of Section~\ref{sec-br-dd-icc}, however, does not extend to the joint case. In the individual case, the candidate cutpoints are scalars and hence totally ordered, so the $p$-sufficient cutpoints are exactly those at or above the smallest one, and selecting a single cutpoint suffices. In the joint case, the recombinations are vectors and only partially ordered, so the $p$-sufficient recombinations cannot be characterized by a single threshold. The standard Boolean reformulation (Lemma~\ref{bool-reform-did} in the E-Companion) handles this by imposing one constraint for each $p$-insufficient recombination, which prevents the solution from being supported by that recombination. These constraints can be written only if the set of $p$-insufficient recombinations is known before optimization, which is not the case here, since the status of each recombination depends on the deployment decisions. We resolve this difficulty by exploiting the structure of the subnetwork coupling function.

Section~\ref{bool-prelim} shows that the deployment decisions affect the distorted joint distribution only through the bounded scalar $\pi_S=\bar\gamma_S\bar\phi_S$, and that the distorted joint cumulative probability of every recombination is affine in $\pi_S$. The coefficients of this affine function depend only on the baseline distribution, the HD sets, and $\bar c_S$. Hence, the $p$-sufficiency of each recombination reduces to a single linear inequality in $\pi_S$. Two elements are therefore available before optimization: the set $\mathcal H_S$ of candidate recombinations, which contains every recombination that is $p$-sufficient for some feasible value of $\pi_S$, and the coefficients of the linear inequality (see \eqref{eq-suff-affine}) associated with each of them. What cannot be known in advance is whether each inequality holds, that is, whether each recombination is $p$-sufficient or $p$-insufficient, because this depends on the value of $\pi_S$ chosen by the model. Section~\ref{subsec-reform} therefore embeds these inequalities in an exact reformulation in which the status of each recombination is determined together with the deployment decisions, and then linearizes the product~$\bar\gamma_S\bar\phi_S$.

% Section~\ref{bool-prelim} shows that the deployment decisions affect the distorted joint distribution only through the bounded scalar $\bar\gamma_S\bar\phi_S$, and that the distorted joint cumulative probability of every recombination is affine in this scalar, with coefficients computable a priori. Hence, the $p$-sufficiency of each recombination reduces to a single linear inequality, and the candidate recombinations can be constructed before optimization. Section~\ref{subsec-reform} embeds these inequalities in an exact reformulation in which the classification of each recombination as $p$-sufficient or $p$-insufficient is determined endogenously within the optimization model, and then linearizes the product $\bar\gamma_S\bar\phi_S$.

%%%%%%%%%%%%%%%%%%%%%%%%%%%%%%%%%%%%%%%%%%%%%%%%%%%%%%%%%%%%%%%%
% \vspace{0.16in}
% \subsubsection{Preliminaries} \label{bool-prelim}
% \subsubsection{Preliminaries} \label{bool-prelim}
\vspace{-0.12in}
\subsubsection{Preliminaries} \label{bool-prelim}

By Definition~\ref{def2}, the deployment decisions affect the distorted joint distribution of subnetwork $S\in\mathbb S$ only through the product $\bar\gamma_S\bar\phi_S$, which we denote by:
\vspace{-0.075in}
\begin{equation}
\pi_S=\bar\gamma_S\bar\phi_S \ .
\label{eq-pi-S}
\end{equation}
By Lemma~\ref{lem-enum} in the E-Companion, $\bar\phi_S$ is an integer satisfying $0\leq\bar\phi_S\leq\bar\phi_S^{\max}$. Since $\bar\gamma_S\in[0,1]$, it follows that $0\leq\pi_S\leq\pi_S^{\max}$, where $\pi_S^{\max}:=\bar\phi_S^{\max}$. The upper bound $\pi_S^{\max}$ is used below to identify candidate cutpoints and to set the big-$M$ coefficients, and the integrality of $\bar\phi_S$ allows the product $\bar\gamma_S\bar\phi_S$ to be linearized exactly in Section~\ref{subsec-reform}.

\vspace{-0.15in}
\paragraph{Affine cumulative probabilities.}
For a threshold vector $\bar{\boldsymbol x}=(x_j)_{j\in S}$, let $\bar F_{\pi_S}(\bar{\boldsymbol x})=\bar{\mathbb P}_{\pi_S}(\xi_j\leq x_j,\ \forall j\in S)$ denote the distorted joint cumulative probability at deployment level $\pi_S$. Summing the distorted probabilities of Definition~\ref{def2} over all scenarios $\bar{\boldsymbol\omega}^k_S\leq\bar{\boldsymbol x}$ yields
\vspace{-0.075in}
\begin{equation}
\bar F_{\pi_S}(\bar{\boldsymbol x}) =
\hat F_S(\bar{\boldsymbol x})
+ \pi_S\bar\Delta_S(\bar{\boldsymbol x}) \ ,  \qquad \quad \text{where} 
\label{eq-affine-cdf}
\vspace{-0.06in}
\end{equation}
\begin{equation}
\label{eq-Delta-S}
\bar{\Delta}_S(\bar{\boldsymbol{x}})
= \bar{c}_S \left[
\sum_{\substack{\bar{\boldsymbol{\omega}}^k_S \in \bar{\Omega}^{\uparrow}_S \\
                \bar{\boldsymbol{\omega}}^k_S \leq \bar{\boldsymbol{x}}}}
                \hat{p}^k_S
\;-\;
\frac{\bar{P}^{\uparrow}_S}{\bar{P}^{\downarrow}_S}
\sum_{\substack{\bar{\boldsymbol{\omega}}^k_S \in \bar{\Omega}^{\downarrow}_S \\
                \bar{\boldsymbol{\omega}}^k_S \leq \bar{\boldsymbol{x}}}}
                \hat{p}^k_S
\right]
\end{equation}
is the rate at which the cumulative probability at $\bar{\boldsymbol x}$ changes with $\pi_S$. Both $\hat F_S(\bar{\boldsymbol x})$ and $\bar\Delta_S(\bar{\boldsymbol x})$ depend only on the baseline distribution, the HD sets, and $\bar c_S$, and are thus computable a priori. We know from Proposition~\ref{prop2}(v) that $\bar\Delta_S(\bar{\boldsymbol x})\geq 0$ whenever $\bar{\boldsymbol x}\geq\bar{\boldsymbol r}_{|S}$. For other threshold vectors, $\bar\Delta_S(\bar{\boldsymbol x})$ may be positive, zero, or negative, depending on $\bar{\boldsymbol x}$ and can be obtained from~\eqref{eq-Delta-S} before optimization.

It follows from~\eqref{eq-affine-cdf} that a recombination $\bar{\boldsymbol c}$ is $p$-sufficient at deployment level $\pi_S$ if and only if
\vspace{-0.075in}
\begin{equation}\label{eq-suff-affine}
\pi_S\,\bar{\Delta}_S(\bar{\boldsymbol{c}})
\geq \bar{\alpha}_S-\hat F_S(\bar{\boldsymbol{c}}) \ ,
\end{equation}
which is a linear inequality in $\pi_S$ regardless of the sign of $\bar\Delta_S(\bar{\boldsymbol c})$.
\vspace{-0.1in}
\paragraph{Candidate recombinations.}
Condition~\eqref{eq-suff-affine} determines whether a given recombination is $p$-sufficient. It remains to specify which recombinations must be considered. Because the distorted distribution depends on $\pi_S$, the candidate cutpoints cannot be identified from a single fixed distribution, as in the standard Boolean reformulation. As in the individual case (Definition~\ref{def-cand-cut}), we therefore identify, for each node, all realizations that satisfy the univariate quantile condition for at least one deployment level in $[0,\pi_S^{\max}]$.

\begin{definition}[Candidate cutpoint set for a subnetwork]
\label{def-cand-cut-S}
For each subnetwork $S \in \mathbb{S}$ and each node $j \in S$, let
\begin{equation}\label{eq-cand-cut-S}
\bar{C}_{Sj}
= \Big\{ \omega^k_j \in \Omega_j: \exists \, \pi \in [0,\pi^{\max}_S] \text{ such that } \Fbar_{j \mid \pi}(\omega^k_j) \geq \bar{\alpha}_S \Big\},
\end{equation}
where $\Fbar_{j \mid \pi}$ denotes the $j$-th marginal of the distorted joint cumulative distribution function. The elements of $\bar{C}_{Sj}$, sorted in increasing order and denoted $\bar{c}^{\,j1}_S < \ldots < \bar{c}^{\,jn_{Sj}}_S$, with $n_{Sj}=|\bar{C}_{Sj}|$, are the candidate cutpoints of node $j$ in subnetwork $S$.
\end{definition}

Since each marginal cumulative probability is obtained by summing the distorted probabilities over a subset of scenarios, $\Fbar_{j\mid\pi}(\omega^k_j)$ is also affine in $\pi$. Its maximum over $[0,\pi_S^{\max}]$ is therefore attained at an endpoint, and
\[
\omega_j^k\in\bar{C}_{Sj}
\quad\Leftrightarrow\quad
\max\left\{
\Fbar_{j\mid 0}(\omega_j^k),\,
\Fbar_{j\mid\pi_S^{\max}}(\omega_j^k)
\right\}
\geq\bar{\alpha}_S \ .
\]
As this condition involves no decision variables, each set $\bar C_{Sj}$ can be constructed before optimization. The candidate recombinations of subnetwork $S$ are then:
\vspace{-0.1in}
\begin{equation}\label{eq-recomb-S}
\mathcal{H}_S = \prod_{j\in S}\bar{C}_{Sj} \ .
\end{equation}
\vspace{-0.25in}

\noindent
Every recombination that is $p$-sufficient for some $\pi_S\in[0,\pi_S^{\max}]$ belongs to $\mathcal H_S$, since each of its components must satisfy the marginal condition above. 
It is therefore important to distinguish between the set of candidate recombinations and their $p$-sufficiency status. 
The candidate set $\mathcal H_S$ is determined before optimization and remains {\it fixed}. In contrast, whether a given recombination in $\mathcal H_S$ is $p$-sufficient or $p$-insufficient depends on the selected value of $\pi_S$ through condition~\eqref{eq-suff-affine} and is therefore determined {\it endogenously} within the optimization model. Section~\ref{subsec-reform} combines the fixed candidate set $\mathcal H_S$ with the endogenous $p$-sufficiency condition~\eqref{eq-suff-affine} to derive an exact Boolean reformulation in which the status of each candidate recombination is determined jointly with the deployment decisions.

%%%%%%%%%%%%%%%%%%%%%%%%%%%%%%%%%%%%%%%%%
%%%%%%%%%%%%%%%%%%%%%%%%%%%%%%%%%%%%%%%%
\vspace{-0.1in}
\subsubsection{Boolean Reformulation of Decision-Dependent Joint Chance Constraint}
\label{subsec-reform}
\vspace{-0.05in}
We now use the affine representation of Section~\ref{bool-prelim} to derive an exact reformulation of the decision-dependent joint chance constraint~\eqref{constr-c-jcc}.

\vspace{-0.1in}
\paragraph{Coefficients of the sufficiency condition.}
For each subnetwork $S\in\mathbb{S}$ and each recombination $\bar{\boldsymbol c}^{\,k}\in\mathcal{H}_S$, define:

\vspace{-0.1in}
\begin{equation}\label{eq-affine-data}
a^k_S = \bar{\Delta}_S(\bar{\boldsymbol c}^{\,k}),
\qquad
b^k_S = \bar{\alpha}_S-\Fhat_S(\bar{\boldsymbol c}^{\,k}),
\qquad
M^k_S = |a^k_S|\,\pi^{\max}_S+|b^k_S| \ .
\end{equation}
Condition~\eqref{eq-suff-affine} for recombination $\bar{\boldsymbol c}^{\,k}$ then reads $a^k_S\pi_S\geq b^k_S$. Since $b^k_S-a^k_S\pi_S\leq M^k_S$ for every $\pi_S\in[0,\pi_S^{\max}]$, the constant $M^k_S$ is a valid big-$M$ coefficient for this inequality.

\vspace{-0.1in}
\paragraph{Reformulation.}
The formulation uses two sets of binary variables. The variable $\mu^{jg}_S$ indicates whether the candidate cutpoint $\bar c^{\,jg}_S$ is selected at node $j\in S$. Exactly one candidate cutpoint is selected at each node, so these selections define a recombination in $\mathcal{H}_S$. The variable $s^k_S$ indicates whether recombination $\bar{\boldsymbol c}^{\,k}$ is $p$-sufficient at the value of $\pi_S$ induced by the deployment decisions. In addition, mirroring the binarization~\eqref{eq-binarize} in Section~\ref{sec-bin}, the binary parameter
\begin{equation}\label{eq-binarize-S}
\bar\beta^{jkg}_S=\mathbb{I}\{\bar c^{\,k}_j \geq \bar c^{\,jg}_S\},
\qquad j\in S,\quad
\bar{\boldsymbol c}^{\,k}\in\mathcal{H}_S,\quad
g=1,\ldots,n_{Sj},
\end{equation}
indicates whether the $j$-th component of recombination $\bar{\boldsymbol c}^{\,k}$ reaches the $g$-th candidate cutpoint. Since the candidate cutpoints and the recombinations in $\mathcal H_S$ are constructed before optimization, the parameters~$\bar\beta^{jkg}_S$ are also computed in advance; only $\mu^{jg}_S$ and $s^k_S$ are decision variables.

\begin{theorem}\label{the-ddjcc}
Let $\bar\alpha_S\in(0,1]$ and let $\bar c_S$ satisfy~\eqref{c-S-admissible}. The set of constraints
\begin{subequations}\label{b-j-indicator}
\begin{align}
&\sum_{g=1}^{n_{Sj}}\mu^{jg}_S=1,
&& S\in\mathbb{S},\ j\in S \label{constr_mu_sum}\\[2pt]
&q_j\ \ge\ \sum_{g=1}^{n_{Sj}}\bar c^{\,jg}_S\,\mu^{jg}_S,
&& S\in\mathbb{S},\ j\in S \label{constr_suff}\\[2pt]
&a^k_S\,\pi_S\ \ge\ b^k_S-M^k_S\bigl(1-s^k_S\bigr),
&& S\in\mathbb{S},\ k\in\mathcal{H}_S \label{constr_indicator}\\[2pt]
&\sum_{j\in S}\sum_{g=1}^{n_{Sj}}\bar\beta^{jkg}_S\,\mu^{jg}_S\ \le\ |S|-1+s^k_S,
&& S\in\mathbb{S},\ k\in\mathcal{H}_S \label{constr_insuff}\\[2pt]
&\pi_S=\bar\gamma_S\bphi_S,
&& S\in\mathbb{S} \label{constr_pi_def}\\[2pt]
&\mu^{jg}_S\in\{0,1\},\quad s^k_S\in\{0,1\},
&& S\in\mathbb{S},\ j\in S,\ g\in\{1,\dots,n_{Sj}\},\ k\in\mathcal{H}_S
\label{constr_bin}
\end{align}
\end{subequations}
is equivalent to the decision-dependent joint chance constraint~\eqref{constr-c-jcc}.
\end{theorem}
The proof of Theorem~\ref{the-ddjcc} is given in E-Companion~\ref{pf-the-ddjcc}.

\vspace{-0.1in}
\paragraph{Linearization of $\pi_S$.}
It remains to linearize constraint~\eqref{constr_pi_def}, which contains the product of the bounded continuous variable $\bar\gamma_S$ and the bounded integer variable $\bar\phi_S$. Lemma~\ref{lem-pi-linearization} in the E-Companion replaces~\eqref{constr_pi_def} with the equivalent mixed-integer linear constraints~\eqref{phi_bi_1}--\eqref{eps_bin}, obtained by a binary expansion of $\bar\phi_S$ and McCormick inequalities for the products of $\bar\gamma_S$ with the resulting binary variables. 

Combining Theorem~\ref{the-ddjcc}, the Boolean reformulation of~\eqref{JCC-2} (Lemma~\ref{bool-reform-did}), and Lemma~\ref{lem-pi-linearization} yields the MILP reformulation \textbf{B-DDJ} of \textbf{DD$p$-J}.
\begin{corollary}\label{thm-B-DDp-J}
The MILP formulation \textbf{B-DDJ} is equivalent to the decision-dependent joint chance-constrained problem \textbf{DD$p$-J}:
\begin{align*}
\textbf{B-DDJ}:\quad
\min\quad
& \sum_{j\in I}q_j\\
\text{s.to}\quad
& \eqref{constr-c-gamma}-\eqref{constr-c-phi};\
  \eqref{constr_mu_sum}-
  %;\   \eqref{constr_suff};\  \eqref{constr_indicator};\
  \eqref{constr_insuff};\
  \eqref{constr_bin};\
  \eqref{b-did-1}-\eqref{b-did-4}; \ 
  \eqref{phi_bi_1}-\eqref{eps_bin}\\
& \boldsymbol{x}\in\mathcal{X}_B\cap\mathcal{X}_P.
\end{align*}
\end{corollary}
% Combining Theorem~\ref{the-ddjcc}, these constraints, and the Boolean reformulation of~\eqref{JCC-2} yields the MILP \textbf{B-DDJ}, which minimizes $\sum_{j\in I}q_j$ subject to~\eqref{constr-c-gamma}, \eqref{constr-c-phi}, \eqref{b-did-1}--\eqref{b-did-4}, \eqref{constr_mu_sum}, \eqref{constr_suff}, \eqref{constr_indicator}, \eqref{constr_insuff}, \eqref{constr_bin}, \eqref{phi_bi_1}--\eqref{eps_bin}, and $\boldsymbol{x}\in\mathcal{X}_P\cap\mathcal{X}_B$, and is equivalent to \textbf{DD$p$-J}. The complete formulation of \textbf{B-DDJ} is stated in Corollary~\ref{thm-B-DDp-J} in  the E-Companion.

% \MFil{I would put the formulation back in. \WMR{I will try after we resolve other comments first.}}

%%%%%%%%%%%%%%%%%%%%%%%%%%%%%%%%%%%%%%%%%%%%%%%%%%%

%------------------------------------------------------------------------
\vspace{-0.12in}
\section{Numerical Case Studies and Insights} \label{sec-model-comp}

In this section, we conduct numerical experiments on the IEEE 33-node test system to evaluate the practical value of DDU modeling for pre-disaster prepositioning (Section~\ref{PRACTICE}) and the computational performance of the proposed Boolean reformulations (Section~\ref{sect-com$p$-effi}).

%%%%%%%%%%%%%%%%%%%%%%%%%%%%%%%%%%%%%%%%%%%
\subsection{Test System Characteristics and Scenario Generation Method} \label{num-tsc}

The proposed models are evaluated on the IEEE 33-node distribution system, a standard benchmark widely used to validate optimization methods for power distribution systems. The network consists of one substation, 33 nodes, and 32 distribution lines (see Figure \ref{fig:IEEE_33node} in the E-Companion). 
Detailed information on each node and line in the system is provided in \citeauthor{Post11} (\citeyear{Post11}). 
We consider eight candidate locations for prepositioning MPS units.
% The MPS capacity considered in all tests is 500 kW/500 kVar \cite{Post11}.

% \begin{figure}[!ht]
% \centering
% \includegraphics[height=6.2cm, width=10.5cm]{Info_33_Node.png}
% \vspace{-2mm}
% \caption{IEEE 33-Node Test System}\label{fig:IEEE_33node}
% \end{figure} 

Uncertainty is represented through a finite set of disaster scenarios. In each scenario, every vulnerable power line $l \in \hat{L}$ remains operational or fails according to a Bernoulli distribution with failure probability $p_l$, whereas the non-vulnerable lines $l \in L\setminus\hat{L}$ remain connected; the realized capacity of line $l$ under scenario $k$ is $\hat{\eta}_{lk}=F_l^{\rho}\bar{\eta}_{lk}$, where $\bar{\eta}_{lk}=1$ if the line is operational and $\bar{\eta}_{lk}=0$ otherwise. A node experiences an outage whenever at least one of its upstream power lines fails, and its ENS is computed as the product of its power outage magnitude $D_j$ and outage duration $d_j$. The complete scenario-generation procedure is given in Algorithm~\ref{alg:scenario} in the E-Companion.

%%%%%%%%%%%%%%%%%%%%%%%%%%%%%%%%%%%%%%%%%%%%%%%%%%%%%%%%%%%%%%%%%%%%%%%%
\subsection{Practical Insights from Decision-Dependent Modeling} \label{PRACTICE}

Natural disasters often affect urban and rural regions differently because transportation conditions influence the speed at which MPS units can be deployed after a disruption. This section demonstrates how the proposed DDU framework improves planning decisions compared with models that ignore decision dependency. Section~\ref{sec-ddu-val} quantifies the value of DDU, Sections~\ref{sec-mps-cap} and~\ref{sec-dd-intensity} examine the impact of the MPS capacity and the decision-dependent intensity, and Section~\ref{sec-interplay} shows how the intensity alters the optimal prepositioning and deployment of MPS units.

%%%%%%%%%%%%%%%%%%%%%%%%%%%%%%%%%%%%%%%%%%%%%%%%%%%%%%%%%%%%%%%%%%%%%%%%%%%%
\vspace{-0.075in}
\subsubsection{Value of Decision-Dependent Uncertainty Modeling} 
\label{sec-ddu-val}
\vspace{-0.035in}
We first quantify the value of explicitly accounting for DDU by comparing each proposed model with its decision-independent counterpart. Specifically, \textbf{B-DDI} (resp., \textbf{B-DDJ}), whose complete formulation is given in section 4, is compared with \textbf{B-DII} (resp., \textbf{B-DIJ}), obtained by setting the decision-dependent intensity parameter $c_j=0$ (resp., $\bar c_S=0$). Thus, the paired models differ only in whether the probability distribution of ENS is allowed to depend on the MPS planning decisions.

For the decision-dependent models, we use the maximum admissible intensity considered in this experiment, namely $c_j=0.18$ for all $j\in I$ in \textbf{B-DDI} and the corresponding value of $\bar c_S$ in \textbf{B-DDJ}. Let $Z^D$ denote the optimal ENS obtained with the decision-dependent model and $Z^I$ that obtained with its decision-independent counterpart. We measure the value of DDU by the absolute ENS reduction $Z^I-Z^D$ and its relative counterpart $(Z^I-Z^D)/Z^I$.

We begin with the individual chance-constrained models. Table~\ref{tab-i-ddu-300} reports the results for five reliability levels.
\begin{table}[H]
    \centering
    \begin{tabular}{c|c|c|c|c}
        \toprule
    $\alpha_j$ & $Z^D$ & $Z^I$ & $Z^I - Z^D$ & $\frac{Z^I - Z^D}{Z^I} \times 100\%$ \\
        \midrule
        0.9  & 16945 & 18075 & 1130  & 6.3\%  \\
        0.85 & 15555 & 17130 & 1575  & 9.2\% \\
        0.8  & 13385 & 14513 & 1128  & 7.8\%  \\
        0.75 & 11144 & 14213 & 3069  & 21.6\% \\
        0.7  & 10613 & 14213 & 3600  & 25.3\% \\
        \bottomrule
    \end{tabular}
    \caption{Value of DDU for \textbf{B-DDI} (MPS Capacity 300 kW)}
    \label{tab-i-ddu-300}
    \vspace{-0.15in}
\end{table}
Accounting for DDU reduces the optimal ENS at every tested reliability level, with relative reductions ranging from 6.3\% to 25.3\%. The gains are particularly pronounced at the two lowest reliability levels, where the reductions reach 21.6\% and 25.3\%, respectively. Although the reductions are not monotone in $\alpha_j$, the results reveal a clear tendency for DDU to be more valuable for less stringent reliability requirements. 
A lower reliability level relaxes the chance constraint and therefore enlarges the feasible set of MPS planning decisions. This greater planning flexibility allows the model to choose among a broader set of prepositioning and deployment configurations and to exploit more effectively the decision-dependent probability shifts induced by those decisions, resulting in lower optimal ENS.

Table~\ref{tab-j-ddu-300} presents the analogous results for the joint chance-constrained model, which exhibits the same pattern. Namely, explicitly modeling DDU reduces ENS at every reliability level, with relative improvements between 2.5\% and 4.6\%. The largest improvement occurs at the lowest reliability level, although the relationship is not monotone over the full range of $\bar{\alpha}_S$.

\begin{table}[tbh]
    \centering
    \begin{tabular}{c|c|c|c|c}
        \toprule
    $\bar{\alpha}_S$ & $Z^D$ & $Z^I$ & $Z^I-Z^D$ & $\frac{Z^I - Z^D}{Z^I} \times 100\%$ \\
        \midrule
        0.9  & 17625 & 18075 & 450  & 2.5\% \\
        0.85 & 17140 & 17760 & 620  & 3.5\% \\
        0.8  & 15995 & 16625 & 630  & 3.8\% \\
        0.75 & 15810 & 16355 & 545  & 3.3\% \\
        0.7  & 15420 & 16160 & 740  & 4.6\% \\
        \bottomrule
    \end{tabular}
    \caption{Value of DDU for \textbf{B-DDJ} (MPS Capacity 300 kW)}
    \label{tab-j-ddu-300}
        \vspace{-0.12in}
\end{table}
%A comparison of Tables~\ref{tab-i-ddu-300} and~\ref{tab-j-ddu-300} reveals an additional insight: the value of decision-dependent probability modeling depends strongly on the reliability criterion being imposed. The ENS reductions are substantially larger under the individual chance-constrained formulation than under the joint formulation. Under individual chance constraints, reliability is imposed separately at each node, allowing the decision-dependent probability shifts to improve reliability locally. Under the joint formulation, by contrast, all nodes in a subnetwork must simultaneously satisfy their ENS thresholds. Moreover, under the HD-set construction of Section~\ref{SUBN}, a joint scenario is classified as a minor-ENS outcome only if every node remains within its prescribed threshold; a scenario is classified as severe as soon as at least one node exceeds its threshold. This more stringent subnetwork-wide reliability requirement limits the favorable probability shifts that can be exploited by the optimization model and therefore reduces the relative benefit of DDU.

Taken together, these results show that explicitly representing the dependence of ENS probabilities on MPS planning decisions can materially affect both system performance and the resulting preparedness strategy. They also reveal that the magnitude of this benefit depends not only on the strength of the decision dependence, but also on the reliability level.
By supporting lower ENS and more effective pre-disaster allocation of MPSs, the proposed models can strengthen the resilience of critical electricity infrastructure and help sustain the continuity of essential services following major disruptions. These improvements can, in turn, help mitigate some of the broader societal and economic consequences associated with prolonged power outages. The following subsections further examine how MPS capacity and the intensity of decision dependence influence the value of DDU and the structure of the resulting preparedness decisions.
\begin{comment}
We assess the value of decision-dependent uncertainty using the following three-step analytical procedure, illustrated for the individual chance-constrained models \textbf{B-DDI} and \textbf{B-DII}. The same procedure applies to the joint chance-constrained models \textbf{B-DDJ} and \textbf{B-DIJ}.

\begin{itemize}
    \item \textbf{Step 1:} Solve \textbf{B-DDI} with $c_j=0.18$ for all $j\in I$, corresponding to the maximum admissible decision-dependent intensity (see \eqref{cj-admissible}), and denote the optimal ENS by $Z^D$.
    
    \item \textbf{Step 2:} Solve the corresponding decision-independent model \textbf{B-DII}, obtained by setting $c_j=0$, and denote the optimal ENS by $Z^I$.
    
    \item \textbf{Step 3:} Compute the ENS reduction $Z^I-Z^D$,     which quantifies the value of explicitly modeling DDU.
\end{itemize}
\end{comment}

%%%%%%%%%%%%%%%%%%%%%%%%%%%%%%%%%%%%%%%%%%%%%%%%%%%%%%%%%%%%%%%%%
\vspace{-0.15in}
\subsubsection{Impact of MPS Capacity} \label{sec-mps-cap}
\vspace{-0.05in}
This section investigates how MPS capacity affects the value of decision-dependent modeling and the resulting ENS reductions. In addition to prepositioning and deployment decisions, the capacity of an MPS, defined by the parameters $\Psi^a$ and $\Psi^r$, is an important design factor affecting restoration performance and system resilience.
Specifically, we compare MPS capacities of 100~kW and 300~kW. 
We do not report results for larger capacities (e.g., 500~kW), because preliminary experiments indicate negligible additional benefits once MPS capacity exceeds the demand of most nodes in the test system.

\vspace{-0.1in}
\begin{figure}[H]
    \centering
    \begin{subfigure}{0.48\textwidth}
        \centering
        \includegraphics[width=\linewidth]{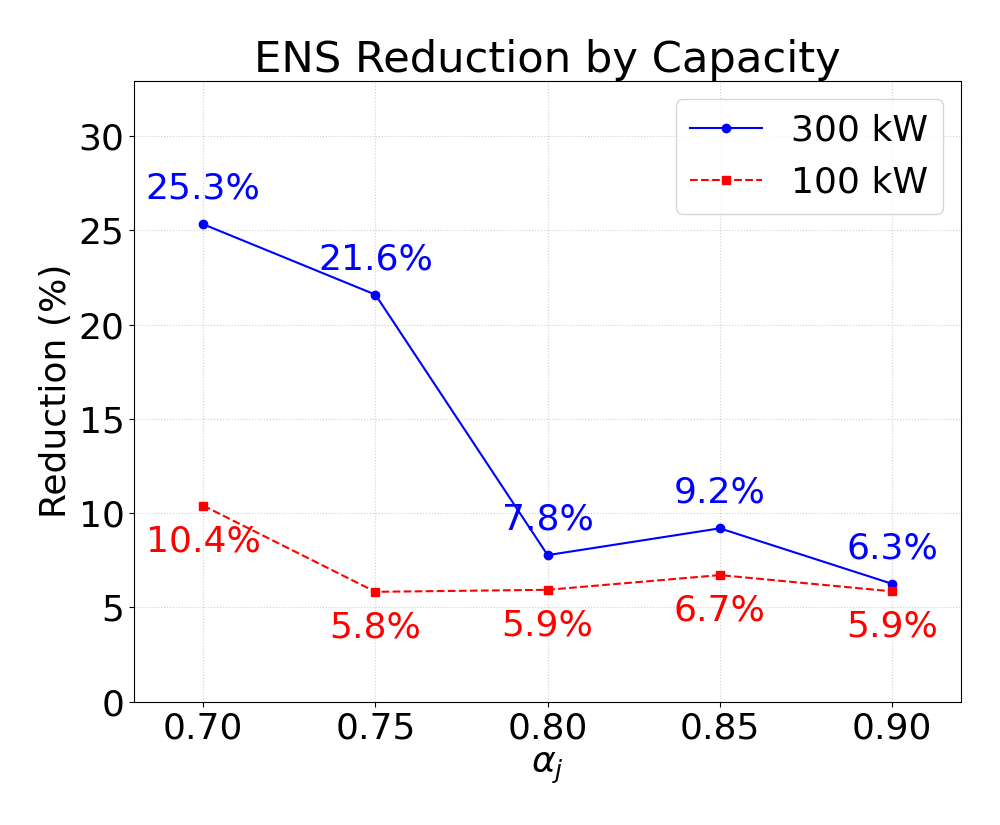}
        \vspace{-0.35in}
        \caption{ENS Reduction for \textbf{B-DDI}}
        \label{fig-ca$p$-ind}
    \end{subfigure}
    \begin{subfigure}{0.48\textwidth}
        \centering
        \includegraphics[width=\linewidth]{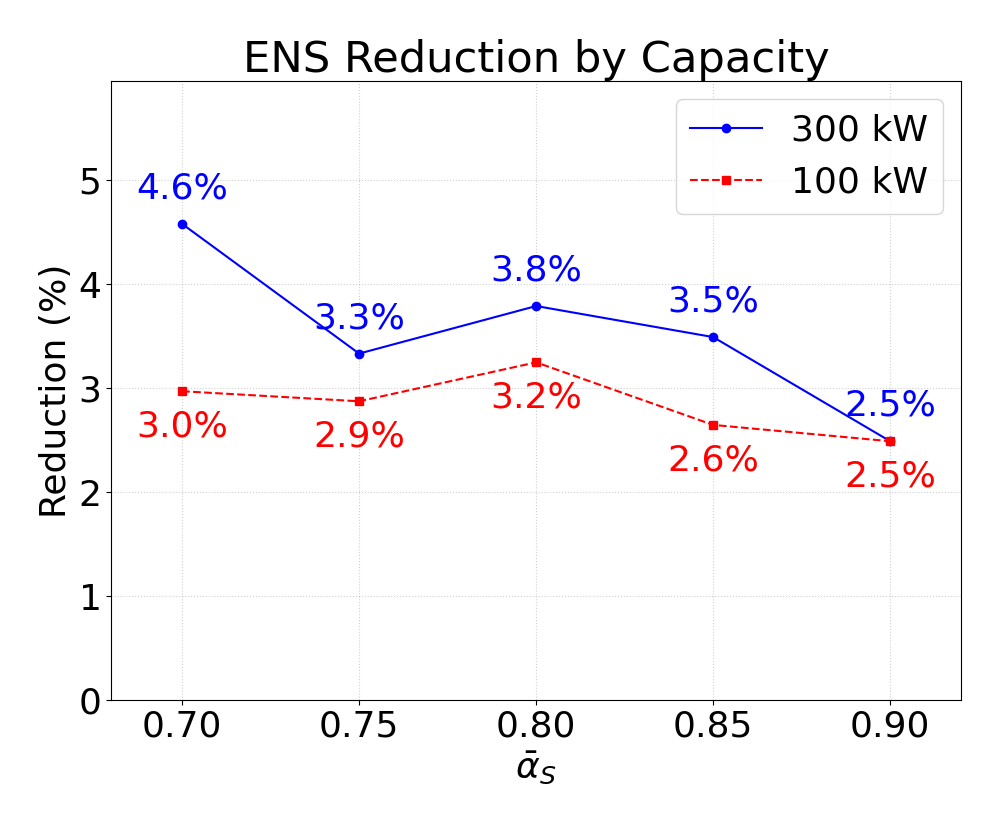}
        \vspace{-0.35in}
        \caption{ENS Reduction for \textbf{B-DDJ}}
        \label{fig-ca$p$-joint}
    \end{subfigure}
    \caption{Impact of MPS Capacity on ENS Reduction}
    \label{fig-ca$p$-all}
    \vspace{-0.135in}
\end{figure}
\vspace{0.09in}
Figure~(\ref{fig-ca$p$-ind}) shows that reducing the MPS capacity from 300~kW to 100~kW decreases the ENS reduction achieved by \textbf{B-DDI} at every tested reliability level. The degradation is particularly pronounced at the lower reliability levels, $\alpha_j=0.70$ and $0.75$. 
 As discussed in Section~\ref{sec-ddu-val}, a lower reliability requirement enlarges the feasible region of the chance-constrained model, so more MPS plans become feasible. Higher-capacity MPSs allow the model to select, among these plans, one that shifts more probability mass toward low-ENS scenarios, yielding larger ENS reductions.

Figure~(\ref{fig-ca$p$-joint}) reveals a similar, although weaker, capacity effect for the joint chance-constrained model \textbf{B-DDJ}. Reducing the MPS capacity lowers the ENS reduction at all reliability levels except $\bar{\alpha}_S=0.90$, for which the two capacities yield the same optimal ENS. The largest difference between the two capacity levels again occurs at the lowest reliability requirement, $\bar{\alpha}_S=0.70$.

These results highlight an important capacity trade-off in the strategic deployment of MPSs. Insufficient MPS capacity limits the amount of load that can be restored and therefore reduces the benefit of decision-dependent planning. Increasing capacity can substantially improve performance, particularly when the reliability level is low enough that alternative MPS plans remain feasible. Beyond a certain level, however, additional capacity provides little benefit because the capacity of an individual MPS already exceeds the demand that can be served at most nodes in the test system.

From a managerial perspective, the results suggest that MPS capacity and reliability requirements should be selected jointly rather than independently. Higher-capacity MPSs are most valuable when the reliability level admits enough feasible MPS plans for the added capacity to change where MPSs are placed and hence the resulting ENS. Under more stringent reliability requirements, feasible preparedness strategies are more constrained, and the marginal benefit of additional MPS capacity is correspondingly smaller. Decision-makers should therefore balance the acquisition and operating costs of higher-capacity units against their reliability-dependent contribution to reducing ENS and strengthening power-system resilience.

%%%%%%%%%%%%%%%%%%%%%%%%%%%%%%%%%%%%%%%%%%%%%%%%%%%%%%%%%%%%%%%%%%%%%%%%%%%%%
\vspace{-0.1in}
\subsubsection{Impact of Decision-Dependent Intensity}
%$c_j$ and $\bar{c}_S$} 
\label{sec-dd-intensity}
\vspace{-0.05in}

The influence of MPS prepositioning and deployment decisions on outage durations can vary across planning settings.
For example, differences in transportation infrastructure, traffic conditions, and the geographical configuration of the power distribution system determine how strongly these decisions affect outage durations and, consequently, the distribution of ENS.
To capture this variability, the proposed models introduce the decision-dependent intensity parameters $c_j$ in \textbf{DD$p$-I} and $\bar{c}_S$ in \textbf{DD$p$-J}, allowing decision makers to calibrate the strength of decision dependence to the characteristics of their planning context.
We investigate how these intensity parameters influence the value of DDU by examining the percentage reduction in ENS:
$\frac{Z^I-Z^D}{Z^I}\times 100\%$. 
% for different values of $c_j$ and $\bar{c}_S$.

\begin{figure}[tbh]
    \centering
    \begin{subfigure}{0.48\textwidth}
        \centering
        \includegraphics[width=\linewidth]{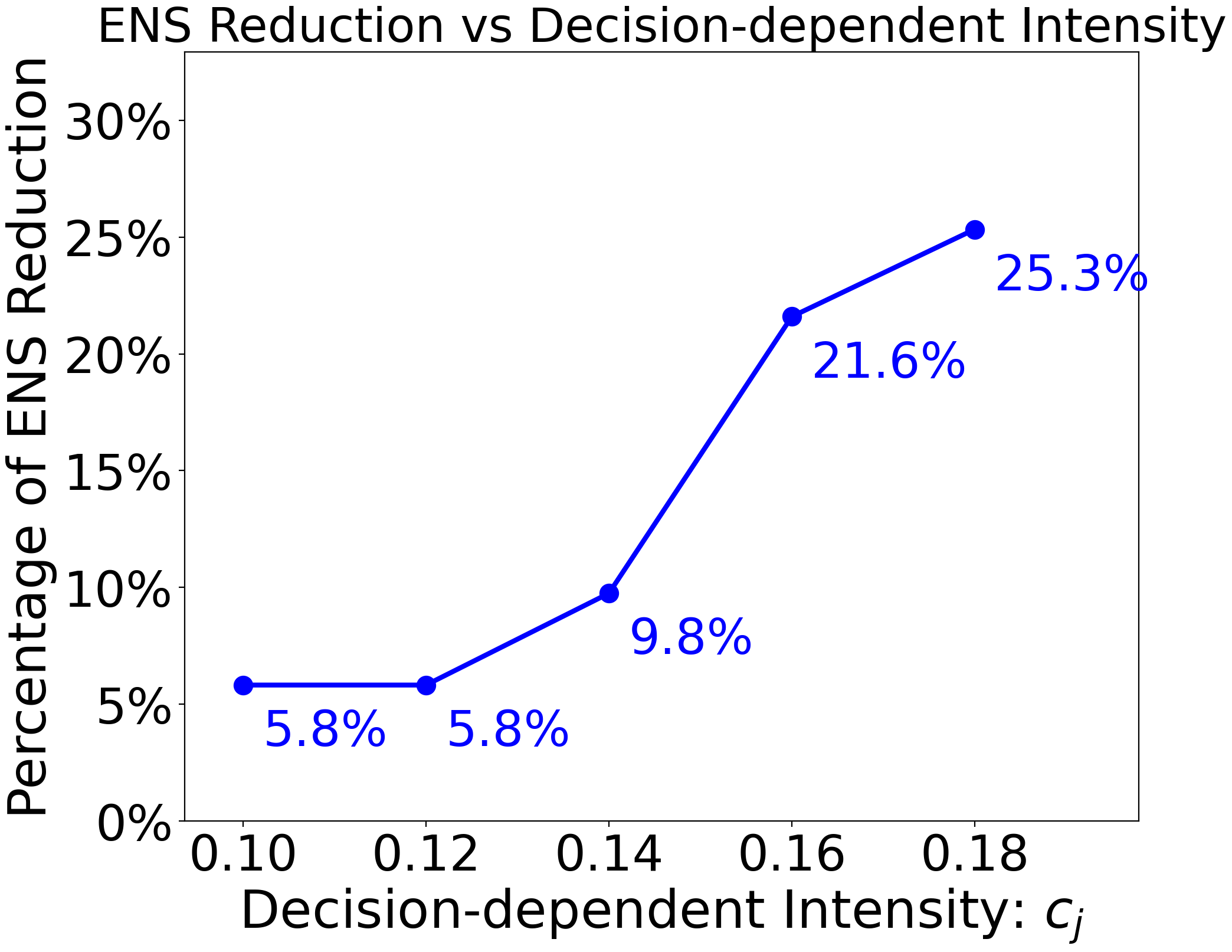}
        \caption{Individual Chance Constraint Model: \textbf{B-DDI}}
        \label{fig-insight-cj}
    \end{subfigure}
    \begin{subfigure}{0.48\textwidth}
        \centering
        \includegraphics[width=\linewidth]{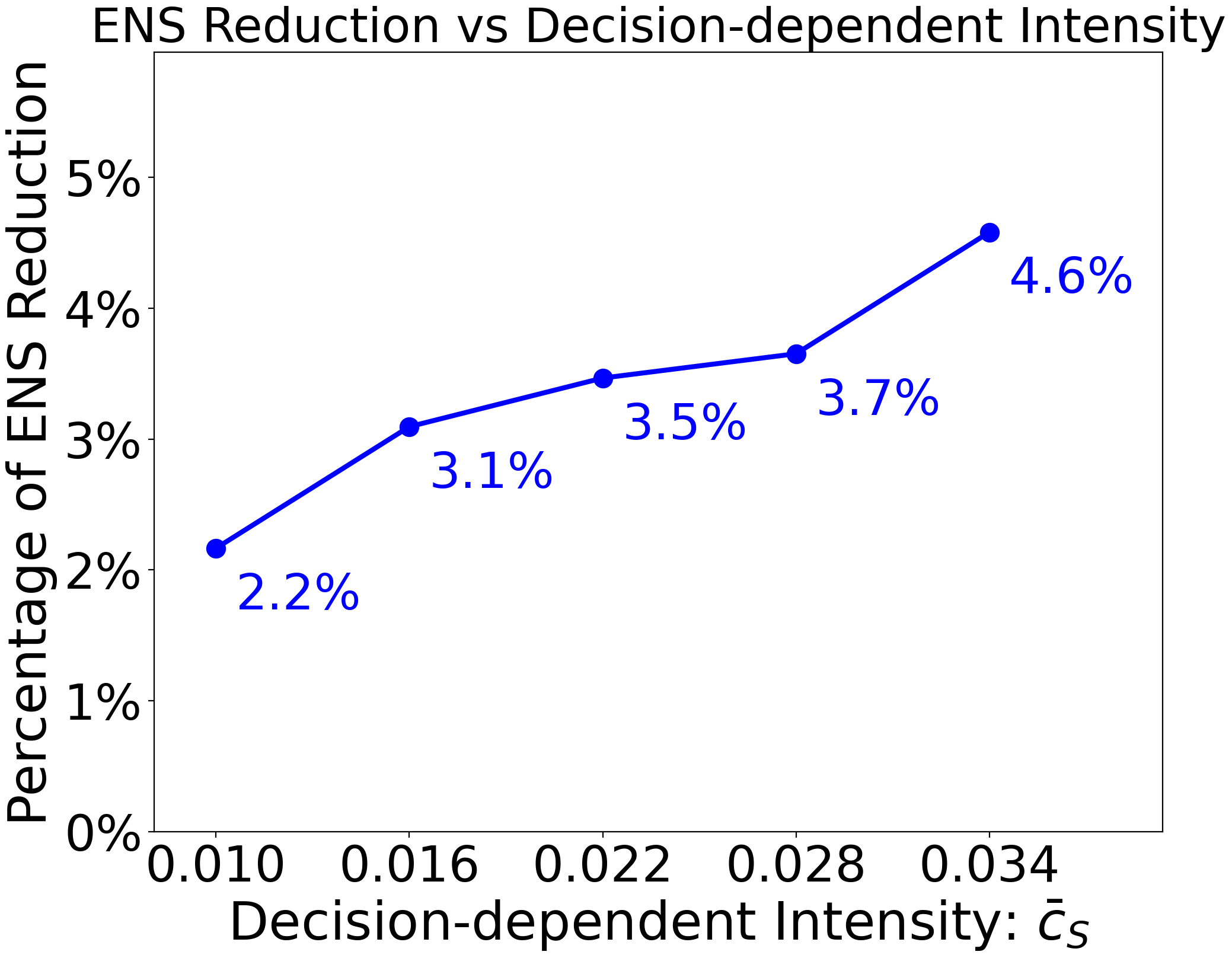}
        \caption{Joint Chance Constraint Model: \textbf{B-DDJ}}
        \label{fig-insight-cs}
    \end{subfigure}
    \caption{Impact of Decision-Dependent Intensity on ENS Reduction}
    \label{fig-com$p$-all}
    \vspace{-0.175in}
\end{figure}

To isolate the effect of decision-dependent intensity, we solve the proposed models for different values of $c_j$ and $\bar{c}_S$ while keeping all other parameters fixed.
Figure~\ref{fig-com$p$-all} reports the resulting percentage reduction in ENS relative to the corresponding decision-independent models and therefore quantifies how the value of DDU changes with the strength of decision dependence.

Figure~(\ref{fig-insight-cj}) shows that the decision-dependent intensity parameter $c_j$ has a marked effect on the ENS reduction achieved by the individual chance-constrained model \textbf{B-DDI}.
The relationship is nonlinear and exhibits a sigmoid-like pattern.
In particular, the ENS reduction is most sensitive to changes in $c_j$ over the range $0.12$--$0.16$, where it increases from $5.8\%$ to $21.6\%$.
Outside this interval, the marginal benefit of increasing $c_j$ is considerably smaller. 
A monotonic relationship is also observed for the joint chance-constrained model \textbf{B-DDJ} in Figure~\eqref{fig-insight-cs} over the admissible range $\bar{c}_S\in[0.010,0.034]$.
The ENS reduction increases from $2.2\%$ to $4.6\%$.
The increase is more pronounced when $\bar{c}_S$ rises from $0.010$ to $0.016$ and from $0.028$ to $0.034$, and more gradual over the intermediate range.

The gains are smaller for \textbf{B-DDJ} than for \textbf{B-DDI}.
Under the joint HD-set construction in~\eqref{hd-sets-vec}, a scenario is classified as a minor-ENS outcome only if every node in the subnetwork remains within its prescribed threshold.
If at least one node exceeds its threshold, the scenario is classified as severe.
This more stringent subnetwork-wide classification limits the probability mass that can be shifted toward favorable outcomes and therefore reduces the extent to which the joint model can benefit from stronger decision-dependent effects.

These results demonstrate that the intensity of decision dependence has a strong influence on the value of DDU.
Accordingly, calibrating the parameters $c_j$ and $\bar{c}_S$ to the characteristics of the relevant planning context is important for obtaining reliable planning recommendations.
More broadly, the results highlight the importance of explicitly accounting for the strength of decision-dependent effects when modeling infrastructure resilience and disaster-preparedness decisions.

%%%%%%%%%%%%%%%%%%%%%%%%%%%%%%%%%%%%%%%%%%%%%%%%%%%%
% \subsubsection{{Interplay between Decision-Dependent Intensity and MPS Deployment Decisions}} \label{sec-interplay} 
\vspace{-0.1in}
\subsubsection{{Interplay between Decision-Dependent Intensity and MPS Deployment Decisions}} \label{sec-interplay}
\vspace{-0.05in}

While Section~\ref{sec-dd-intensity} showed that the decision-dependent intensity affects the magnitude of the ENS reduction, this section examines how it also influences the optimal MPS prepositioning and planned deployment decisions.
Because the intensity parameters determine how strongly MPS planning decisions affect the probability distribution of ENS, their values can alter not only the objective value but also the structure of the optimal preparedness strategy.

\begin{figure}[!t]
    \centering
    \begin{subfigure}{0.48\textwidth}
        \centering
        \includegraphics[width=\linewidth]{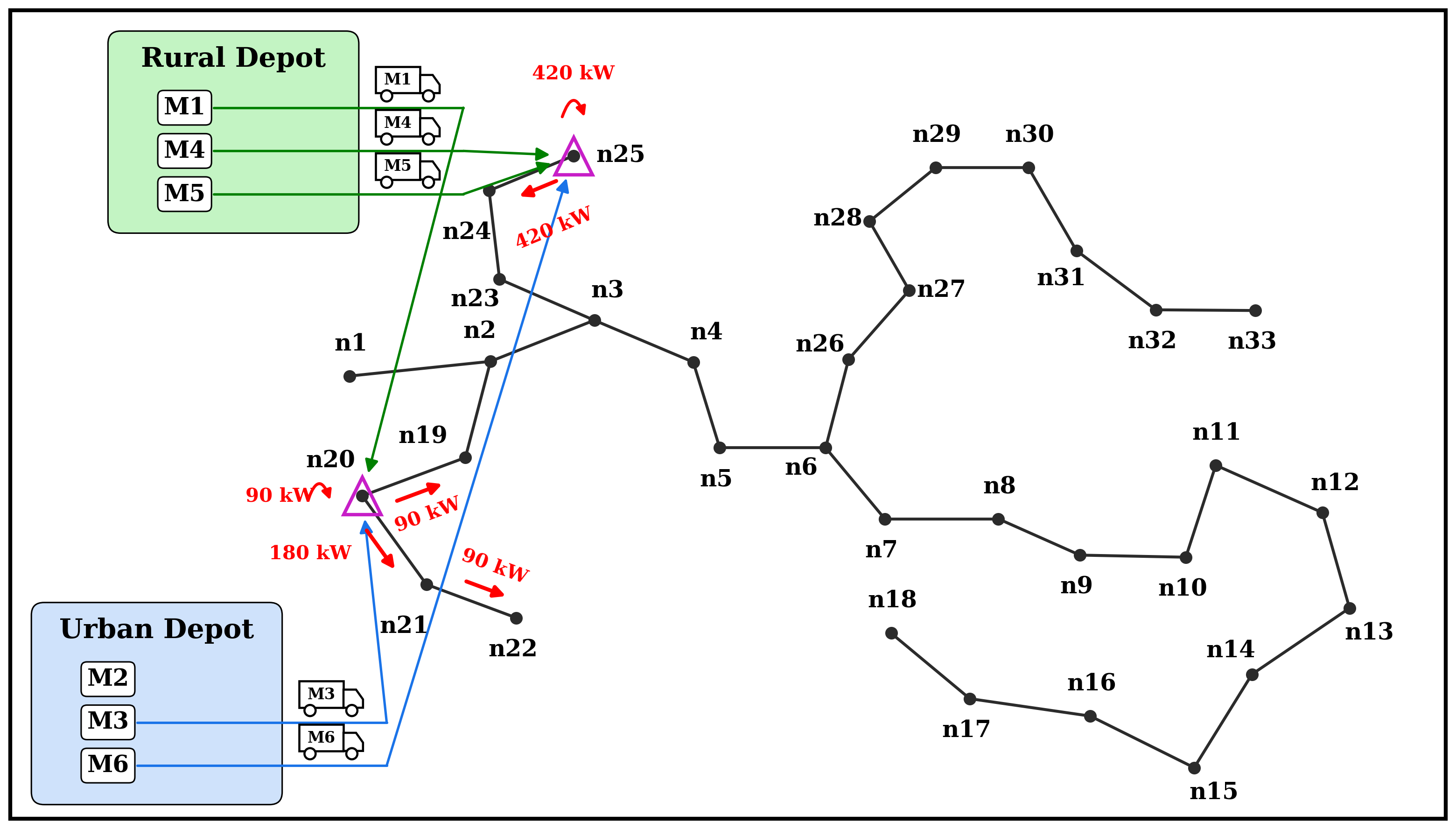}
        \caption{$c_j=0.18$}
        \label{fig-mi-c18}
    \end{subfigure}
    \begin{subfigure}{0.48\textwidth}
        \centering
        \includegraphics[width=\linewidth]{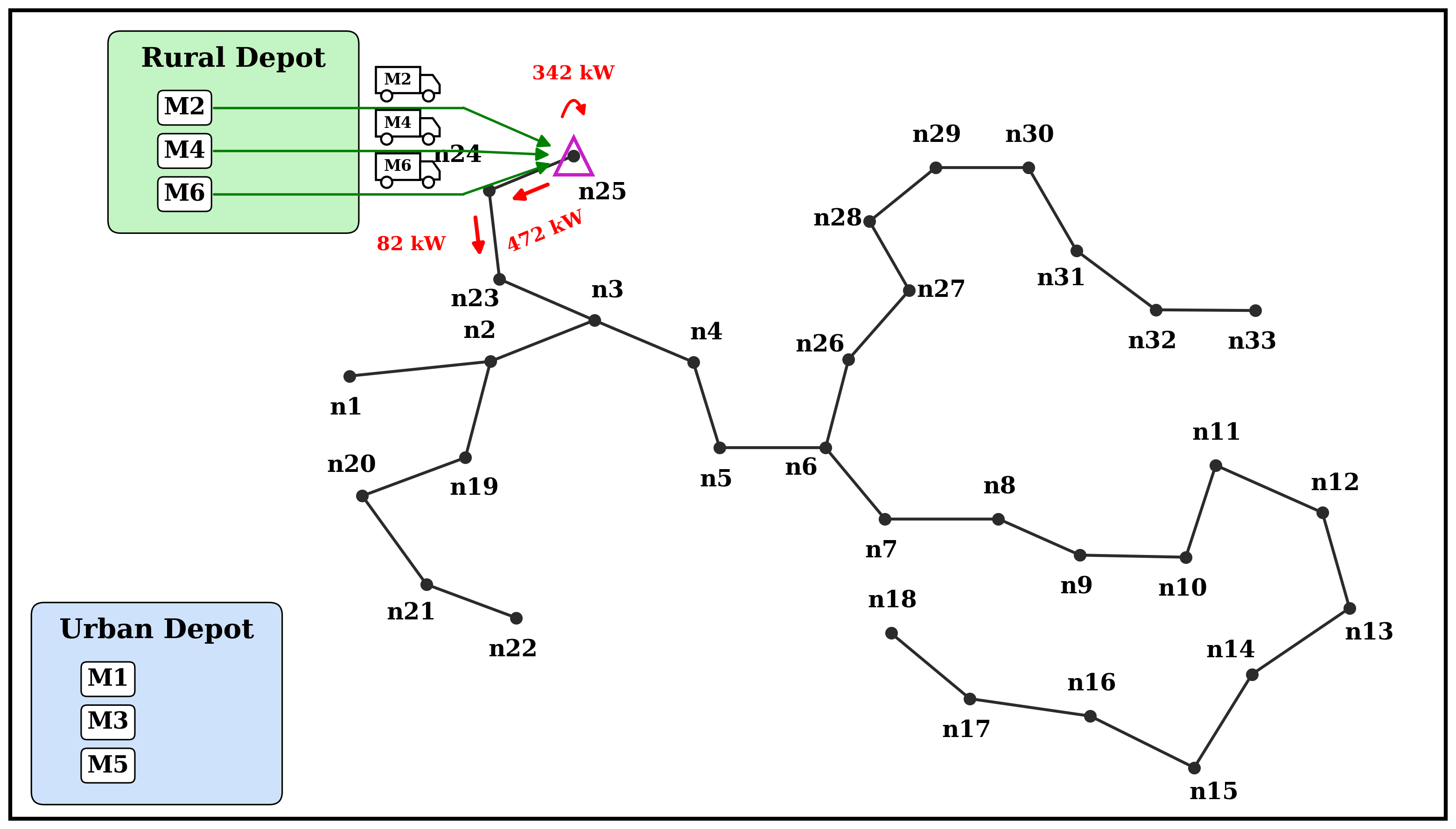}
        \caption{$c_j=0.16$}
        \label{fig-mi-c16}
    \end{subfigure}
        \vspace{-0.08in}
    \caption{MPS Prepositioning and Planned Deployment for \textbf{B-DDI}}
    \label{fig-mi}
\end{figure}

\begin{figure}[!t]
    \centering
    \begin{subfigure}{0.48\textwidth}
        \centering
        \includegraphics[width=\linewidth]{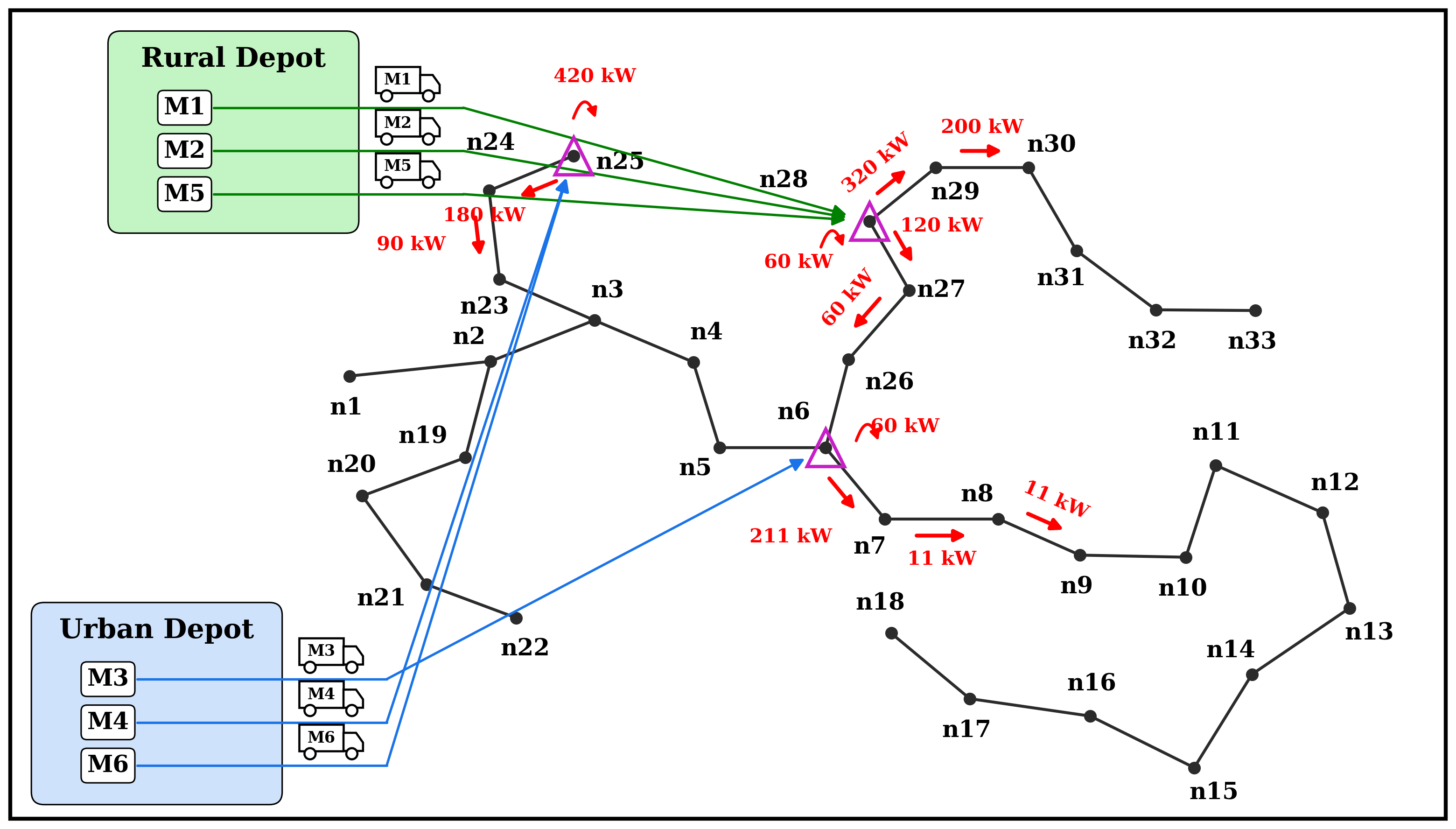}
        \caption{$\bar{c}_S=0.034$}
        \label{fig-jcc-c18}
    \end{subfigure}
    \begin{subfigure}{0.48\textwidth}
        \centering
        \includegraphics[width=\linewidth]{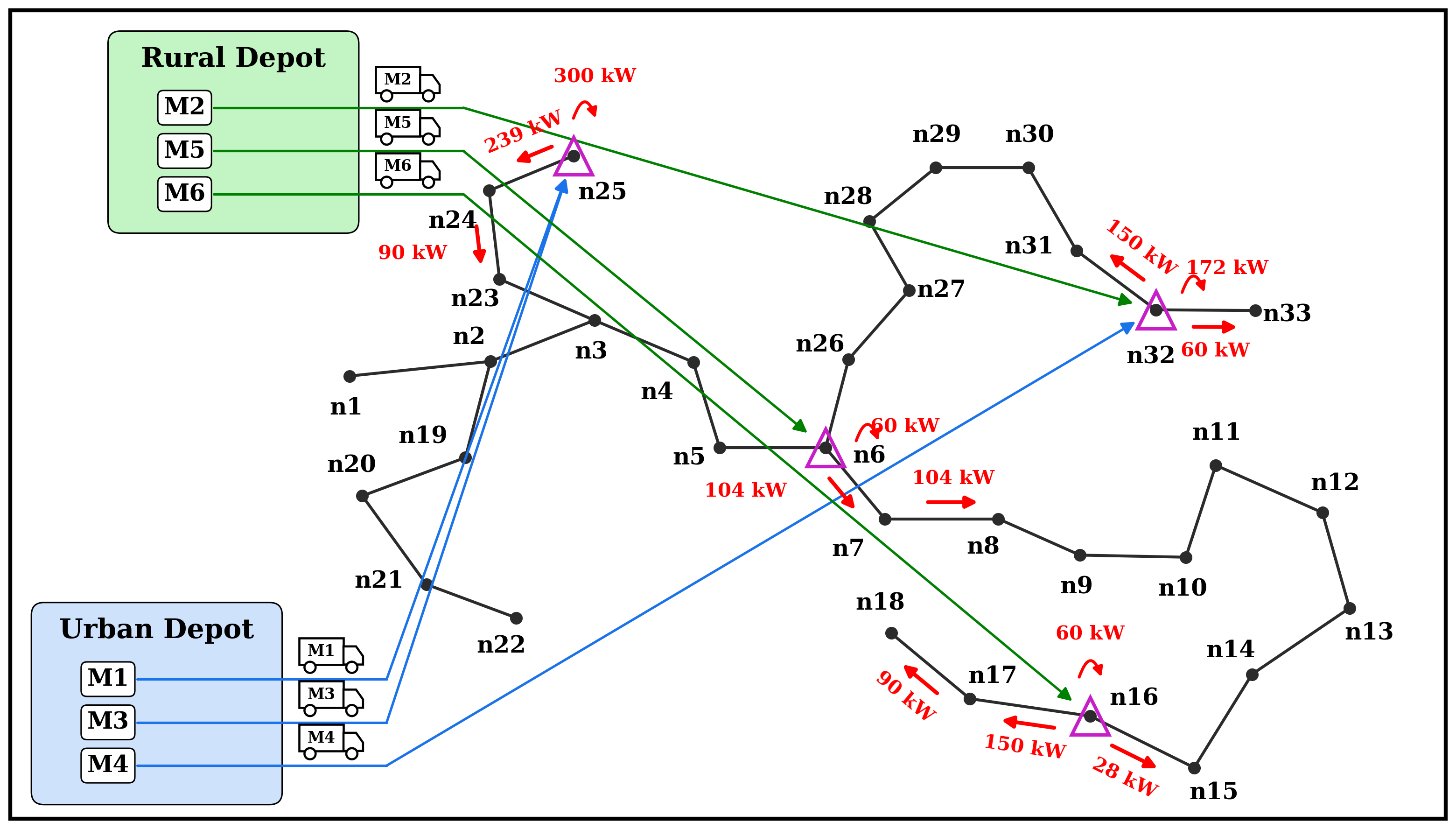}
        \caption{$\bar{c}_S=0.028$}
        \label{fig-jcc-c16}
    \end{subfigure}
    \vspace{-0.08in}
    \caption{MPS Prepositioning and Planned Deployment for \textbf{B-DDJ}}
    \label{fig-mj}
\end{figure}

Figures~\ref{fig-mi} and~\ref{fig-mj} compare the optimal MPS prepositioning and deployment decisions obtained under two values of the decision-dependent intensity for the individual and joint chance-constrained formulations, respectively.
Both of them show that relatively small changes in the decision-dependent intensity can alter the optimal preparedness strategy.
For \textbf{B-DDI}, changing $c_j$ from $0.18$ to $0.16$ leads to a different combination of prepositioning and deployment decisions.
A similar pattern is observed for \textbf{B-DDJ} when $\bar{c}_S$ decreases from $0.034$ to $0.028$.
Thus, the intensity parameters affect not only the magnitude of the value generated by DDU, but also which MPS deployments are selected as optimal.

%\vspace{-0.25in}

%\MFil{Is it possible and valuable to describe in more details how the network configurations differ?}

For the individual chance-constrained model, Figures~(\ref{fig-mi-c18}) and~(\ref{fig-mi-c16}) illustrate how the preferred prepositioning pattern changes with $c_j$.
When $c_j=0.18$, the stronger decision-dependent effect makes it attractive to use MPS units prepositioned at both urban and rural depots.
When the intensity decreases to $c_j=0.16$, the optimal strategy relies only on MPS units prepositioned at the rural depot.
In this setting, the relative deployment advantage associated with the rural location becomes more important when the probability shift induced by MPS support is weaker.
Hence, even a modest change in the assumed intensity of decision dependence can lead to a different deployment.

The joint chance-constrained model exhibits the same qualitative behavior.
As shown in Figure~\ref{fig-mj}, changing $\bar{c}_S$ from $0.034$ to $0.028$ modifies both the prepositioning and planned deployment decisions.
Although the resulting configurations differ from those obtained under the individual model, the comparison confirms that the sensitivity of the optimal strategy to the decision-dependent intensity is not specific to one reliability formulation.

These results have an important managerial implication.
The intensity parameters $c_j$ and $\bar{c}_S$ should not be viewed only as inputs governing the magnitude of the probability distortion; they can also influence which preparedness strategy is selected. 
The parameter $c_j$ (resp., $\bar{c}_S$) measures the sensitivity of the ENS probability distribution to MPS support at node $j$ (resp., subnetwork $S$). 
%The value of $c_j$ (resp., $\bar{c}_S$) represents how responsive outage outcomes are to MPS support in a given strategy: when one MPS from an urban depot fully supplies node $j$, the probability of moderate ENS outcomes increases by $100c_j\%$ at the expense of severe ones.
For fixed deployment decisions, a larger value of $c_j$ amplifies the probability shift from severe-ENS outcomes toward minor-ENS outcomes through the product $c_j\gamma_j\phi_j$. Thus, increasing $c_j$ from $0.05$ to $0.10$ doubles the strength of the probability distortion generated by any given values of $\gamma_j$ and $\phi_j$. Operationally, a larger value of $c_j$ can represent a setting in which MPS support is more effective at reducing outage severity, for example because of better road access, faster deployment, or more favorable restoration conditions. 
%An increase from $c_j=0.05$ to $c_j=0.1$ therefore corresponds to assuming that each MPS is twice as effective at averting severe outages, for example, because of better road access or faster deployment.
Since the model then assigns greater reliability benefits to a given deployment pattern, the optimal prepositioning and planned deployment decisions may change.
Accordingly, decision makers should examine the sensitivity of the recommended MPS configuration to plausible values of these parameters when applying the model in practice.
More broadly, the results show that explicitly representing the strength of decision-dependent effects can be important for the strategic design of resilient power-distribution systems under uncertainty.

%%%%%%%%%%%%%%%%%%%%%%%%%%%%%%%%%%%%%%%%%%%%%%%%%%%%%%%%%%%%%%%%%%%%%%%%
\subsection{Computational Efficiency} \label{sect-com$p$-effi}

Section~\ref{com$p$-1} compares the Boolean reformulations with the benchmark scenario-based reformulations \textbf{S-DDI} and \textbf{S-DDJ} (Section~\ref{sec-sce-frame} in the E-Companion), and Section~\ref{com$p$-2} investigates the scalability of the Boolean reformulations as the number of scenarios increases.

All formulations are coded in Python 3.7 and solved with {\sc Gurobi 13.0} on a Linux machine, with Intel Core i7-6700 CPU 3.40GHz processors and 64 GB installed physical memory.
For each instance, the optimality tolerance is  0.01\%, the maximum solution time is one hour, and we use one thread.

%%%%%%%%%%%%%%%%%%%%%%%%%%%%%%%%%%%%%%%%%%%%%%%%%%%%%%%%%%%%%%%%%%%%%%
\vspace{-0.12in}
\subsubsection{Comparison of Scenario-Based and Boolean Reformulations} \label{com$p$-1}
\vspace{-0.05in}
We generate six instance classes with $|K|\in\{25,50,100,250,500,1000\}$ (see data described in Section~\ref{num-tsc}).
Five random instances are created for each class, resulting in a total of 30 test~instances. Each instance is solved using the four reformulations \textbf{S-DDI}, \textbf{B-DDI}, \textbf{S-DDJ}, and \textbf{B-DDJ}.

\begin{figure}[tbp]
    \centering
    \begin{subfigure}{0.45\textwidth}
\centering\includegraphics[width=\linewidth]{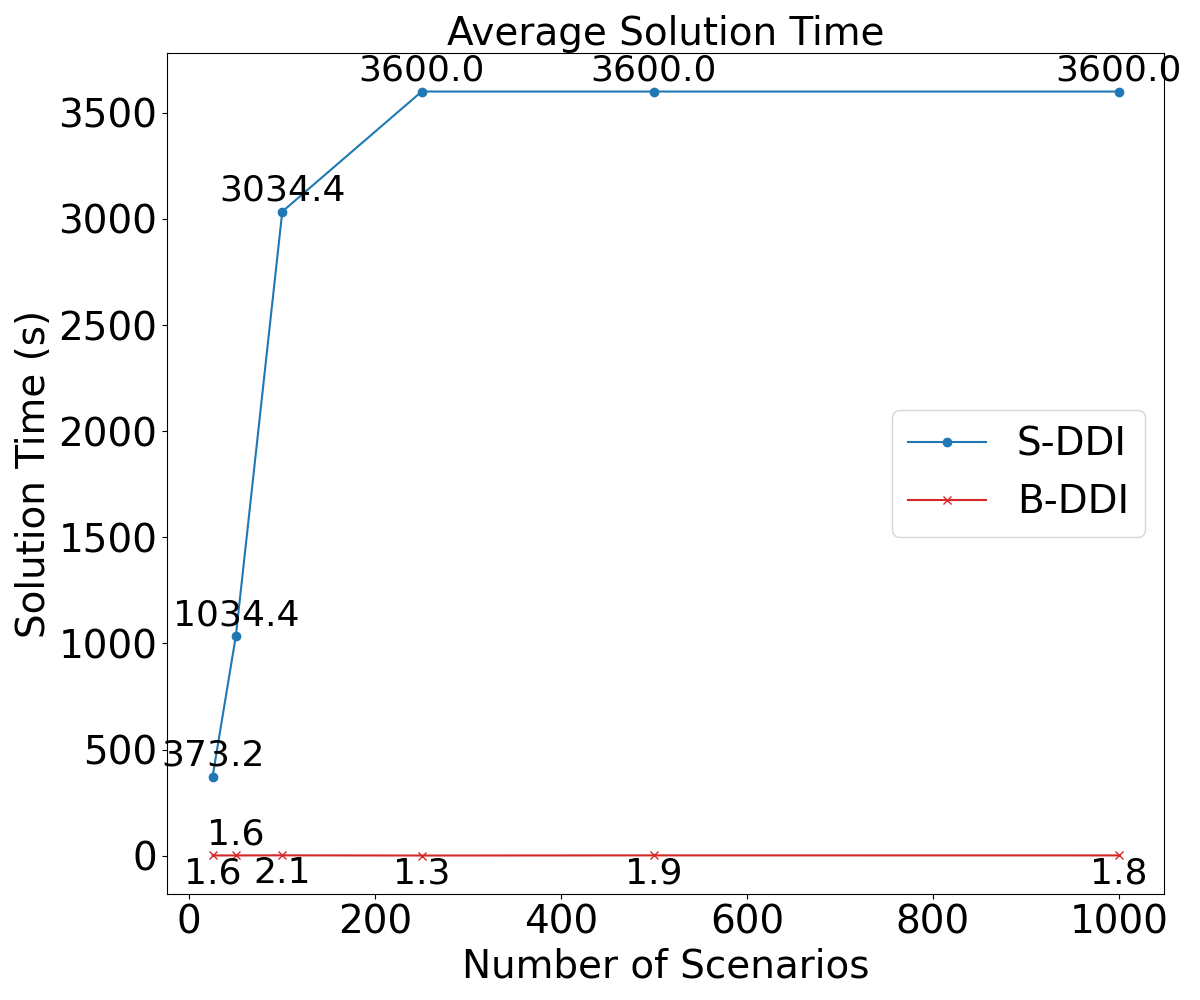}
        \caption{\textbf{S-DDI} vs \textbf{B-DDI}}
        \label{fig-com$p$-i}
    \end{subfigure}
    % \hfill
    \begin{subfigure}{0.45\textwidth}
        \centering
\includegraphics[width=\linewidth]{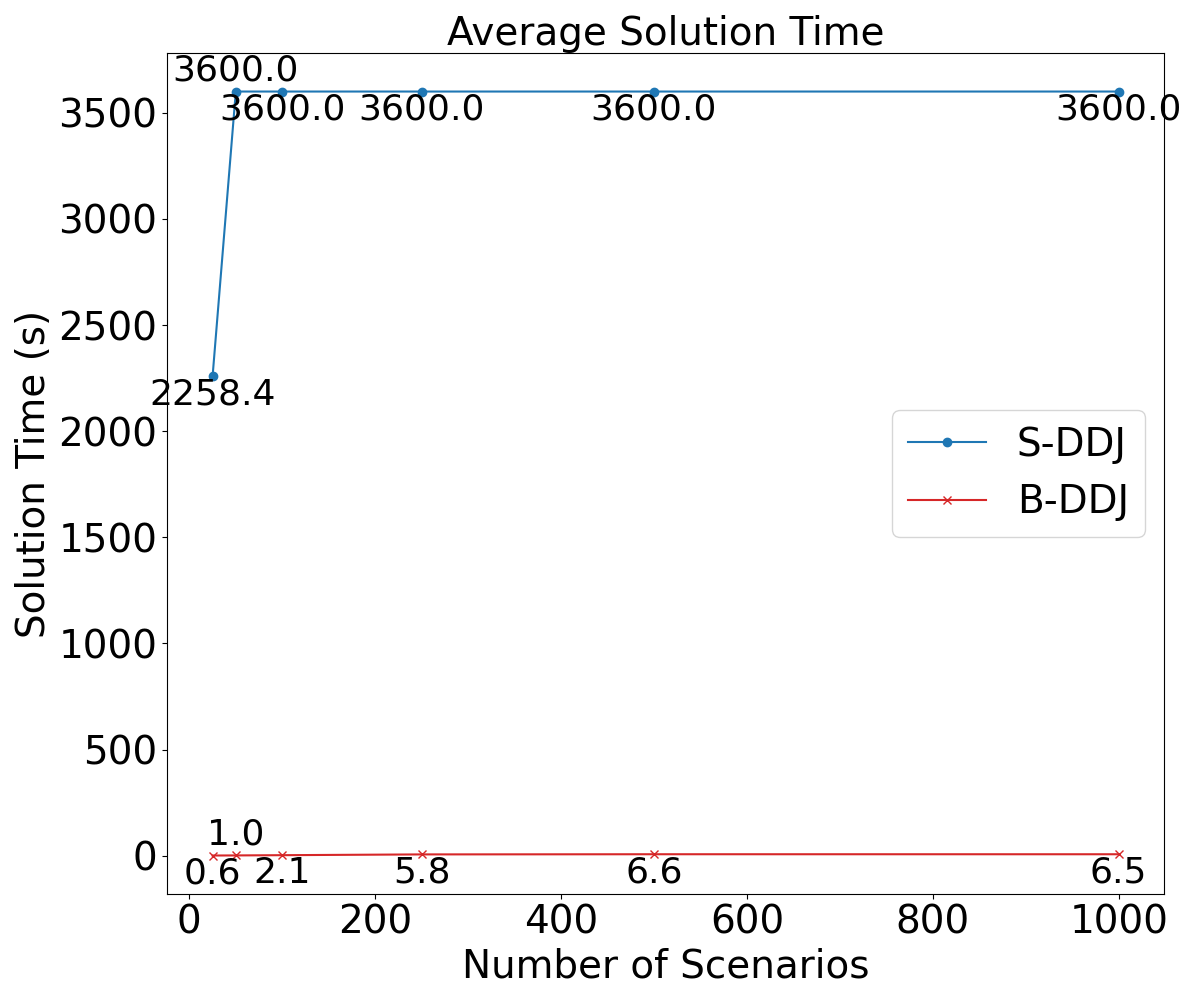}
        \caption{\textbf{S-DDJ} vs \textbf{B-DDJ}}
        \label{fig-com$p$-j}
    \end{subfigure}
    \caption{Solution Times of Scenario-Based and Boolean Reformulations}
    \label{fig-com$p$-sb}
\vspace{-0.15in}
\end{figure}

Figure~\ref{fig-com$p$-sb} compares the solution times of the scenario-based and Boolean reformulations for the individual and joint chance-constrained models.

The computational results clearly demonstrate the superiority of the Boolean reformulations over their scenario-based counterparts. For both the individual and joint chance-constrained models, the Boolean reformulations solve every tested instance within a few seconds, whereas the scenario-based formulations become increasingly difficult as the number of scenarios grows.

For the individual chance-constrained model, Figure~\eqref{fig-com$p$-i} shows that \textbf{B-DDI} solves every instance in less than three seconds. In contrast, \textbf{S-DDI} requires much longer solution times for small instances and fails to solve instances with more than 250 scenarios within the one-hour time limit.
A similar trend is observed for the joint chance-constrained model in Figure~\eqref{fig-com$p$-j}. The Boolean reformulation \textbf{B-DDJ} consistently reaches optimality in less than seven seconds, whereas the scenario-based reformulation fails to solve most instances within the one-hour time limit.

%Specifically, Figure \eqref{fig-com$p$-i} demonstrates that the Boolean reformulated model \textbf{B-DDI} consistently finds the optimal solution in under 2 seconds across all tested instance types (i.e., $|K| = \{25, 50, 100, 250, 500, 1000\}$. In contrast, \textbf{S-DDI} requires significantly more time to reach optimality for small instance types $|K| = \{25, 50, 100\}$, and fails to solve other larger instances ($|K| = \{250, 500, 1000\}$) within one hour.
%Similarly,   Figure \eqref{fig-com$p$-j} compares \textbf{S-DDJ} and \textbf{B-DDJ}, showing that \textbf{B-DDJ} attains the optimality in less than 7 seconds across all tested instances (i.e., $|K| = \{25, 50, 100, 250, 500, 1000\}$. In contrast, \textbf{S-DDI} struggles even with the smallest instance $|K| = \{25\}$, and fails to solve other instances with $|K| = \{50, 50, 100, 250, 500, 1000\}$ within one hour.

%%%%%%%%%%%%%%%%%%%%%%%%%%%%%%%%%%%%%%%%%%%%%%%%%%%%%%%%%%%%%%%%%%%%%%%
\vspace{-0.1in}
\subsubsection{Scalability of Boolean Reformulation} \label{com$p$-2}
\vspace{-0.1in}
To further evaluate scalability, we generate four additional instance classes with larger numbers of scenarios $|K|\in\{1000,1500,5000,10000\}$,
again using five randomly generated instances per class.

\begin{figure}[H]
    \centering
\includegraphics[width=0.6\linewidth]{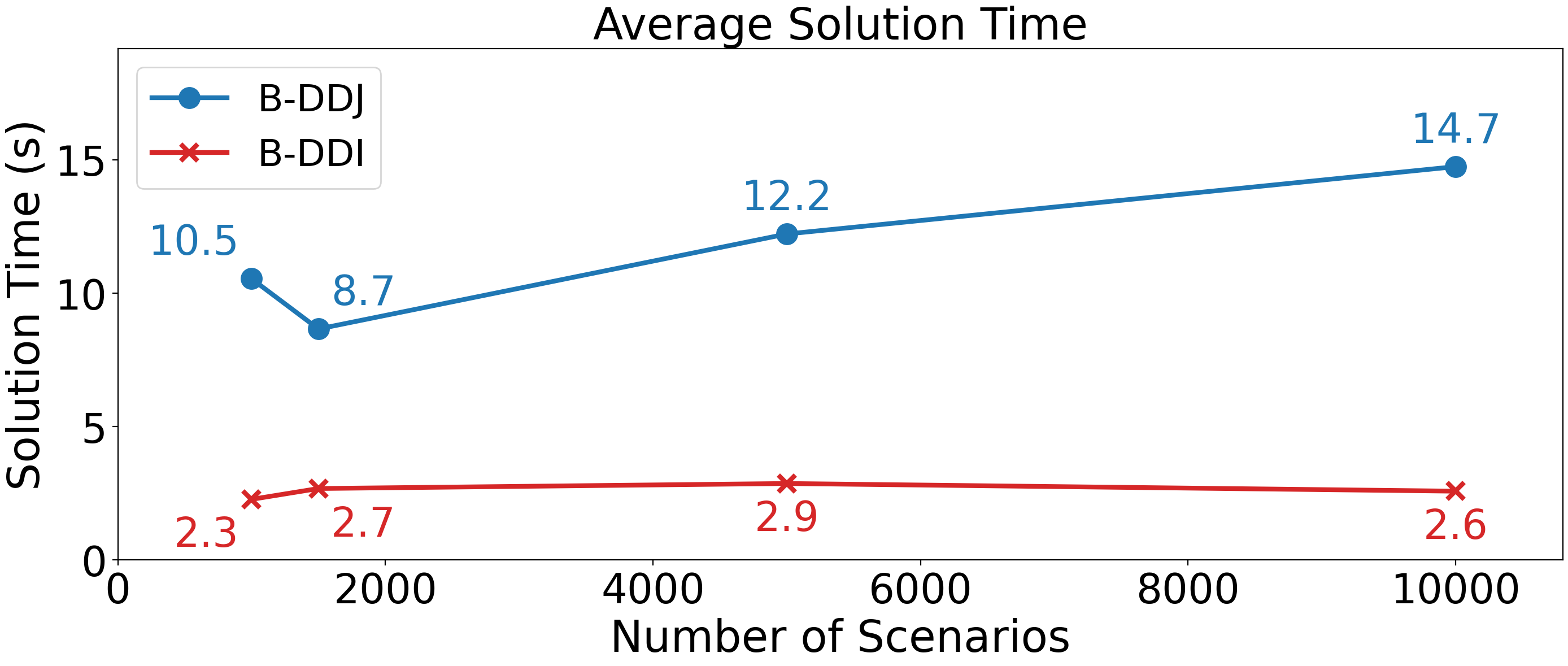}
    \caption{Computational Efficiency Test Result}
    \label{fig-com-p-scale}
    \vspace{-0.1in}
\end{figure}

Figure~\ref{fig-com-p-scale} shows that both Boolean reformulations scale remarkably well. Even for the largest instances with 10,000 scenarios, both formulations reach optimality in less than 20 seconds. Moreover, the solution time increases only moderately with the number of scenarios, indicating that the computational performance of the Boolean reformulations is largely insensitive to the size of the scenario~set.

Overall, the computational tests demonstrate that the Boolean reformulations substantially outperform the corresponding scenario-based formulations in both computational efficiency and scalability. These results confirm that the Boolean reformulations provide a practical solution approach for large-scale decision-dependent chance-constrained MPS deployment problem.

%%%%%%%%%%%%%%%%%%%%%%%%%%%%%%%%%%%%%%%%%%%%%%%%%%%%%%%%%%%%
\vspace{-0.05in}
\section{Conclusion} \label{sec-conclu}

This paper develops a decision-dependent chance-constrained optimization framework for the strategic pre-disaster planning of mobile power sources in power distribution systems. Because post-disaster transportation conditions differ between rural and urban areas, MPS prepositioning decisions can affect deployment and restoration times and, consequently, the probability distribution of ENS. The framework captures this endogenous relationship through MPS prepositioning and planned deployment decisions, using homogeneously distorted sets and coupling functions at both the node and subnetwork levels. This leads to individual and joint chance-constrained models with decision-dependent probabilities, while the decision-dependent intensity parameters allow the strength of this effect to reflect the characteristics of the planning context.

From a methodological perspective, the decision-dependent probabilities create a key difficulty for standard Boolean reformulations because the classification of candidate realizations as $p$-sufficient or $p$-insufficient can no longer be determined before optimization. 
We develop exact Boolean reformulations that endogenize this classification while preserving mixed-integer linear representability. For the joint chance-constrained model, the distorted cumulative probability of each candidate recombination is affine in the aggregate deployment measure, which enables the $p$-sufficiency classification to be determined within the optimization model. The resulting formulations can be solved directly with off-the-shelf MILP solvers and extend Boolean reformulation techniques to a broader class of chance-constrained problems with endogenous probabilities.

The computational study demonstrates that explicitly modeling decision-dependent probabilities can materially improve strategic MPS planning. Across all tested reliability levels, the decision-dependent models yield lower ENS than their decision-independent counterparts, with reductions of up to $25.3\%$ for the individual model and $4.6\%$ for the joint model. 
The results further show that the value of DDU depends on the prescribed reliability level and the available MPS capacity.
%\MLR{with substantially different benefits under node-level and subnetwork-wide reliability requirements.}
In addition, even relatively small changes in the decision-dependent intensity can alter the optimal prepositioning and planned deployment configuration, indicating that the strength of decision dependence can affect not only system performance but also the structure of the recommended preparedness strategy.

These findings have broader implications for disaster preparedness and infrastructure resilience. By supporting lower ENS and more effective strategic allocation of MPSs, the proposed framework can help strengthen the resilience of critical electricity infrastructure and support the continuity of essential services following major disruptions. Because prolonged power outages can propagate across interdependent infrastructure systems, improvements in power-system preparedness may also help mitigate broader societal and economic consequences.

The proposed Boolean reformulations provide significant computational advantages. They consistently outperform the %corresponding 
scenario-based formulations and solve instances with up to 10,000 scenarios in less than 20 seconds, demonstrating strong scalability with respect to the number of scenarios.

Several extensions are worth pursuing. In the present study, the decision-dependent intensity parameters are specified by the model user; estimating them from historical restoration data or operational observations would provide an important empirical calibration of the proposed probability-distortion mechanism. Future research could also extend the framework to multistage disaster-response settings with adaptive recourse, incorporate richer traffic and infrastructure dynamics, and investigate larger and more heterogeneous power-distribution networks. More broadly, the modeling and reformulation framework could be applied to other infrastructure systems in which strategic decisions influence the probability distribution of future operational outcomes.

%\MLR{Because urban and rural transportation conditions affect how quickly MPS units can be deployed after a disaster, the probability distribution of the ENS is modeled as a function of the MPS prepositioning and deployment decisions.}

% Testing plan:
% The purpose of this test is to show the decision-dependent modeling and the joint chance constraint modeling framework are beneficial to the network performance.

% \textbf{To show the advantage of decision-dependent modeling}

% First, we run a decision-independent model (that is we assume constraint \eqref{ICC-1} is decision independent). We obtain the optimal solution.

% Second, we plug in this optimal solution into the decision-dependent version. Hopefully, the result will show that either this optimal solution is sub-optimal in the decision-dependent model or this optimal solution violates the decision-dependent constraint. The goal is to show the necessity to use decision-dependent modeling framework.

% First, we select one subnetwork (including multiple nodes which are dependent) and obtain the optimal solution by running the individual chance constraint model.

% Second, we plug in the optimal solution into the joint chance constraint to show that (hopefully) this solution cannot satisfy the joint chance constraint, which demonstrating the necessity to model the subnetwork with joint chance constraint modeling framework.

\printbibliography
\newpage
 \setcounter{page}{1}
\appendix
\renewcommand{\thesection}{EC.\arabic{section}}
\renewcommand{\theequation}{EC.\arabic{equation}}
\renewcommand{\thefigure}{EC.\arabic{figure}}
\renewcommand{\thetable}{EC.\arabic{table}}
\renewcommand{\thealgorithm}{EC.\arabic{algorithm}}
\renewcommand{\thelemma}{EC.\arabic{lemma}}
\renewcommand{\theprop}{EC.\arabic{prop}}
\renewcommand{\thecorollary}{EC.\arabic{corollary}}
\renewcommand{\thedefinition}{EC.\arabic{definition}}
\renewcommand{\thetheorem}{EC.\arabic{theorem}}
\setcounter{equation}{0}\setcounter{figure}{0}\setcounter{table}{0}\setcounter{algorithm}{0}
\setcounter{lemma}{0}\setcounter{prop}{0}\setcounter{corollary}{0}\setcounter{definition}{0}\setcounter{theorem}{0}
\begin{center}
{\Large\bfseries E-Companion}
\end{center}

\begin{refsection}

\section{Notation}

\begin{longtable}{ll}
    \caption{List of Key Notations} \label{T1} \\
    \toprule
    \textbf{Sets} & \\ \midrule
    $I$ & Set of nodes within the power distribution system \\
    $M$ & Set of MPSs \\
    $L$ & Set of power lines within the power distribution system \\
    $I^{c} \subseteq I$ & Set of candidate nodes \\
    $I_i \subseteq I$ & Set of nodes in the same subnetwork as candidate node $i$ \\
    $\hat{L} \subseteq L$ & Set of vulnerable power lines \\
    $\Gamma(l), \Lambda(l)$ & Source and terminal nodes of power line $l$ \\
    $\Omega_{j}$ & Sample space of random variable $\xi_j$ \\
    $\bar{\Omega}_{S}$ & Sample space of random vector $\bar{\boldsymbol \xi}_S$ \\
    $\hat{\Omega}_{\boldsymbol \eta}$ & Sample space of random vector $\boldsymbol \eta$ \\
    $K_{j}$ & Index set of $\Omega_j$ \\
    $\bar{K}_{S}$ & Index set of $\bar{\Omega}_S$ \\
    $\hat{K}$ & Index set of $\hat{\Omega}_{\boldsymbol \eta}$ \\
    $\Omega^{\uparrow}_{j}, \Omega^{\downarrow}_{j}, \Omega^{0}_{j}$ & Homogeneously distorted (HD) sets for random variable $\xi_j$ \\
    $\bar{\Omega}^{\uparrow}_{S}, \bar{\Omega}^{\downarrow}_{S}, \bar{\Omega}^{0}_{S}$ & Homogeneously distorted (HD) sets for random vector $\bar{\boldsymbol \xi}_S$ \\
    $\mathbb{S}$ & Set of subnetworks \\
    $S$ & Set of nodes in the subnetwork $S \in \mathbb{S}$ \\
    $\bar{I}$ & Index set of random vector $\boldsymbol \eta$ \\
    $C_i$ & Set of cutpoints for random variable $\eta_i$ \\
    $\tilde{C}_j$ & Set of candidate cutpoints for random variable $\xi_j$ \\
    $\bar{C}_{Sj}$ & Set of candidate cutpoints for node $j$ in subnetwork $S$ \\
    $H$, $H^{+}$, $H^{-}$ & Set of recombinations of $\boldsymbol \eta$, and its $p$-sufficient \\
    & and $p$-insufficient subsets \\
    $\mathcal{H}_S$ & Set of recombinations of subnetwork $S$ \\
    $\mathcal{X}_B, \mathcal{X}_P, \mathcal{X}_D$ & Feasible sets of power flow and balance, prepositioning and dispatching, and \\ & the decision-dependency constraints \\
    $\mathbb N$ & Set of natural numbers including 0 \\
    $\mathbb R_+$ & Set of non-negative real numbers \\
    \midrule
    \textbf{Parameters} & \\ \midrule
    $D_{j}^{a}, D_{j}^{r}$ & Amount of required active and reactive power at node $j$ \\
    $\Psi_{m}^{a}, \Psi_{m}^{r}$ & Active and reactive power capacities of MPS $m$ \\
    $\hat{M}$ & Big-M constant in scenario-based reformulation \\
    $M^k_S$ & Big-M constant for recombination $k$ of subnetwork $S$ \\
    $R_l, X_l$ & Resistance and reactance of power line $l$ \\
    $F_{l}^{a}, F_{l}^{r}$ & Active and reactive power flow limitations of power line $l$ \\
    $\underline{V}_j, \overline{V}_j$ & Minimum and maximum squared voltage magnitudes at node $j$ \\
    $\underline{\theta}_j, \overline{\theta}_j$ & Minimum and maximum power factor angles at node $j$ \\
    $c_j$ & Intensity of decision-dependent uncertainty for node $j$ \\
    $\bar{c}_S$ & Intensity of decision-dependent uncertainty for subnetwork $S$ \\
    $\hat{b}$ & Maximum number of MPSs that can be prepositioned at rural locations \\
    $\hat{h}$ & Maximum number of MPSs that can be connected to one candidate node \\
    $\omega_j^k$ & ENS amount for node $j$ in the $k$-th scenario \\
    $\bar{\boldsymbol \omega}_S^k$ & Vector of ENS amounts for nodes $j$ within subnetwork $S$ in the $k$-th scenario \\
    $\hat{\boldsymbol \eta}^k$ & $k$-th scenario of random vector $\boldsymbol{\eta}$ \\
    $p_j^k, \tilde{p}_j^k$ & Baseline and distorted probability of scenario $\omega^k_j$ \\
    $\hat{p}_S^k, \bar{p}_S^k$ & Baseline and distorted probability of scenario $\bar{\boldsymbol \omega}^k_S$ \\
    $p_{\boldsymbol \eta}$ & Probability of scenario $\hat{\boldsymbol \eta}^k$ \\
    $P^{\uparrow}_j, P^{\downarrow}_j$ & Baseline probability masses for $\Omega^{\uparrow}_j$ and $\Omega^{\downarrow}_j$ \\
    $\hat{P}^{\uparrow}_S, \hat{P}^{\downarrow}_S$ & Baseline probability masses for $\bar{\Omega}^{\uparrow}_S$ and $\bar{\Omega}^{\downarrow}_S$ \\
    $r_j$ & Threshold value defining the HD sets $\Omega^{\uparrow}_{j}$ and $\Omega^{\downarrow}_{j}$ \\
    $\bar{\boldsymbol r}$, $\bar{\boldsymbol r}_{|S}$ & Threshold vector and its restriction to the nodes of subnetwork $S$ \\
    $\phi^{\max}_j, \bar{\phi}^{\max}_S$ & Upper bound of $\phi_j$ and $\bar{\phi}_S$ \\
$\gamma^{\max}_j$ & Upper bound of $\gamma_j$ \\
    $\pi^{\max}_S$ & Upper bound of $\pi_S$ \\
    $\alpha_j$ & Reliability level for node $j$ \\
    $\bar{\alpha}_S$ & Reliability level for subnetwork $S$ \\
    $\hat{\alpha}^L$ & Reliability level for the set of vulnerable lines $\hat{L}$ \\
    $\mathbf T$ & Technology matrix for decision-independent joint chance constraint \eqref{idept-m} \\
    $\bar{\mathbf{T}}_S$ & Identity matrix of size $|S|$ \\
    $\hat{c}_{ig}$ & $g$-th cutpoint of random variable $\eta_i$ \\
    $\tilde{c}^{\,g}_j$ & $g$-th largest candidate cutpoint of $\xi_j$ \\
    $\delta^{g}_j$ & Gap between consecutive candidate cutpoints of $\xi_j$ \\
    $\bar{c}^{\,jg}_S$ & $g$-th candidate cutpoint of $\xi_j$, $j \in S$ \\
    $n_i, n_j, n_{Sj}$ & Number of: cutpoints for $\eta_i$,  candidate cutpoints for $\xi_j$, \\
    & and candidate cutpoints for node $j$ in subnetwork $S$ \\
    $\hat{\beta}^k_{ig}$ & Binary image of scenario $\hat\eta^k_i$ with respect to cutpoint $\hat{c}_{ig}$ \\
    $\bar{\beta}^{jkg}_{S}$ & Binary image at node $j$ of the $k$-th recombination of $S$ \\
    & with regard to cutpoint $\bar{c}^{\,jg}_S$ \\
    $a^k_S, b^k_S$ & Slope and shortfall of affine $p$-sufficiency condition \eqref{eq-suff-affine} \\
    & for recombination $k$ of subnetwork $S$ \\
    \midrule
    \textbf{Decision Variables} & \\ \midrule
    $q_j$ & Probabilistic amount of ENS at node $j$ \\
    $\bar{\mathbf q}_S$ & Vector of ENS thresholds for nodes of subnetwork $S$ \\
    $f_{l}^{a}, f_{l}^{r}$ & Active and reactive power flow in power line $l$ \\
    $\mathbf f$ & Vector of decision variables $\mathbf f = (f^a_1, \ldots, f^a_l, f^r_1, \ldots, f^r_l)$ \\
    $\beta_{mjr}, \beta_{mju}$ & Binary decision variable indicating whether MPS $m$ is prepositioned at a rural \\
    & or an urban depot and whether it provides power to node $j$ \\
    $x_{m}$ & Binary variable deciding if MPS $m$ is prepositioned at a rural location \\
    $y_{mi}$ & Binary variable deciding if MPS $m$ is connected to candidate node $i$ \\
    $v_{j}$ & Squared voltage magnitude at node $j$ \\
    $z_{mij}^{a}, z_{mij}^{r}$ & Continuous variable deciding how much active ($a$) and reactive ($r$) power \\
    & is supplied from MPS $m$ to node $j$ through candidate node $i$ \\
    $\psi^a_{mi}, \psi^r_{mi}$ & Total active and reactive power supply from MPS $m$ to candidate node $i$ \\
    $\gamma_{j}$ & Ratio of total power supply from MPS to the power demand at node $j$ \\
    $\phi_{j}$ & Auxiliary variable quantifying how many MPSs supply power to node $j$ \\
    & and whether they are prepositioned at a rural or an urban depot \\
    $\bar{\gamma}_{S}$ & Ratio of total power supply from MPS to the power demand at subnetwork $S$ \\
    $\bar{\phi}_{S}$ & Auxiliary variable quantifying how many MPSs supply power to subnetwork $S$ \\
    & and whether they are prepositioned at a rural or an urban depot \\
    $\pi_S$ & Aggregate deployment measure $\pi_S = \bar{\gamma}_S \bar{\phi}_S$ \\
    $\hat{z}^k_j, \tilde{z}^k_j, \bar{z}^k_S$ & Binary variables associated with each scenario in the scenario-based reformulation \\
    $\bar{v}_S$ & Auxiliary variable $\bar{v}_S \mathbf{1} = \bar{\mathbf T}_S \bar{\mathbf q}_S$ \\
    $\hat{u}_{ig}$ & Binary variable associated with cutpoint $\hat{c}_{ig}$ \\
    $\tilde{z}^{\,g}_j$ & Binary variable associated with candidate cutpoint $\tilde{c}^{\,g}_j$ \\
    $\mu^{jg}_S$ & Binary variable selecting candidate cutpoint $\bar{c}^{\,jg}_S$ at node $j \in S$ \\
    $s^k_S$ & Binary variable indicating whether recombination $k$ of $S$ is $p$-sufficient \\
    $h^k_j, \pi^{kn}_j, \bar{h}^k_S, \bar{\pi}^{kn}_S$ & Auxiliary variables used in McCormick linearizations \\
    $\tau^n_j, \lambda^n_S$ & Auxiliary variables used in McCormick linearizations \\
    $\epsilon^n_j, \bar{\epsilon}^n_S$ & Binary variables used in binarization of $\phi_j$ and $\bar{\phi}_S$ \\
    \midrule
    \textbf{Random Variables} & \\ \midrule
    $\xi_j$ & Random ENS at node $j$ \\
    $\bar{\boldsymbol \xi}_S$ & Random ENS vector for subnetwork $S$ \\
    $\eta_l^{a}, \eta_l^{r}$ & Random maximal acceptable power flow in line $l$ \\
    $\boldsymbol{\eta}$ & Vector of random variables $(-\eta^a_1, -\eta^a_1, \ldots, -\eta^a_l, -\eta^a_l, -\eta^r_1, -\eta^r_1, \ldots, -\eta^r_l, -\eta^r_l)$ \\
    \midrule
    \textbf{Functions} & \\ \midrule
    $\mathbb{P}_j, \Ptil_j$ & Baseline and distorted probability function of random variable $\xi_j$ \\
    $\Phat_S, \Pbar_S$ & Baseline and distorted probability function of random vector $\bar{\boldsymbol \xi}_S$ \\
    $\mathbb{P}_{\boldsymbol\eta}$ & Probability function for random vector $\boldsymbol \eta$ \\
    $\mathbb{F}, \mathbb{F}_i$ & Joint and $i$-th marginal CDF of $\boldsymbol \eta$ \\
    $\mathbb{F}_j, \Ftil_{\xi_j|\gamma_j,\phi_j}$ & Baseline and distorted CDF of $\xi_j$ \\
    $\Fhat_S, \Fbar_{\pi_S}$ & Baseline and distorted joint CDF of $\bar{\boldsymbol \xi}_S$ \\
    $\Fbar_{j|\pi}$ & $j$-th marginal of the distorted joint CDF of $\bar{\boldsymbol \xi}_S$ \\
    $\tilde{g}_j$ & Coupling function for random variable $\xi_j$ \\
    $\bar{g}_S$ & Coupling function for random vector $\bar{\boldsymbol \xi}_S$ \\
    $\bar{\Delta}_S$ & Slope of the affine representation \eqref{eq-affine-cdf} \\
    $\mathcal{F}^{z}_{y_1y_2}, \mathcal{M}^{z}_{yx}$ & Fortet and McCormick linearization sets (Definition~\ref{def-mccormick}) \\
    \bottomrule
\end{longtable}

%%%%%%%%%%%%%%%%%%%%%%%%%%%%%%%%%%%%%%%%%%%%%%%%%%%%%%%
\section{Extended Review of MPS Literature} \label{ec-lit-mps}

This section complements Section~\ref{sect-mps} with a more detailed review of optimization models for MPS planning and dispatching.

Over the past decade, the utilization of MPSs to improve the resilience of PDSs following natural disasters has received considerable attention. 
Most studies in the literature focus on the post-disaster routing, scheduling, and dispatch of MPSs to accelerate service restoration and assume that the initial positions of the MPSs are predefined and fixed. 
For example, \citeauthor{Post1} (\citeyear{Post1}) introduce a dynamic MPS routing and scheduling strategy that accounts for the unpredictable condition of roads and electrical power lines following HILP events. \citeauthor{2024Qin} (\citeyear{2024Qin}) study the generator distribution problem for base stations experiencing emergency power outages. They formulate the problem as a mixed-integer problem in which a limited fleet of mobile generators must be routed from a depot to a set of spatially dispersed base stations, with the objective of minimizing unserved demand or restoration delay. \citeauthor{Post2} (\citeyear{Post2}) develop two-stage optimization models for routing and scheduling MPSs under disaster uncertainty, while \citeauthor{Post8} (\citeyear{Post8}) and \citeauthor{Post9} (\citeyear{Post9}) propose restoration planning models for microgrids and hybrid AC/DC distribution systems. Other studies investigate the coordination of MPSs with repair crews (\citeauthor{Post12}, \citeyear{Post12}), hydrogen-powered MPS deployment (\citeauthor{Post19},  \citeyear{Post19}), and the use of MPSs to mitigate outages induced by public safety power shutoffs (\citeauthor{Prevent}, \citeyear{Prevent}). Collectively, these studies demonstrate the important role of MPS routing and scheduling in enhancing post-disaster service restoration.

A second line of research recognizes that the effectiveness of MPS deployment also depends on where MPSs are positioned before a disaster occurs. Accordingly, several studies develop proactive MPS prepositioning strategies. 
\citeauthor{Pre2} (\citeyear{Pre2}) propose a pre-hurricane resource allocation strategy for distribution systems, while \citeauthor{Pre1} (\citeyear{Pre1}) develop a two-stage framework combining prepositioning and post-disaster deployment decisions. Other studies focus on the optimal sizing and placement of MPSs in interconnected microgrids (\citeauthor{Pre4}, \citeyear{Pre4}) and sequential restoration models integrating preventive and emergency control actions (\citeauthor{Post21}, \citeyear{Post21}). These studies clearly demonstrate the importance of pre-disaster planning for improving post-disaster restoration efficiency.

\section{MPS Prepositioning, Dispatching, and Power Flow Constraints} \label{ec-constr}

This section states the constraint sets $\mathcal{X}_B$ and $\mathcal{X}_P$ of the feasible set $\mathcal{X} = \mathcal{X}_B \cap \mathcal{X}_P \cap \mathcal{X}_D$ in Section~\ref{CC-DD$p$-I}.

\subsection{Power Flow and Balance Constraints}
The power flow and balance constraints define the following mixed-integer linear feasible set:
\begingroup\small % smaller font: the braced block is shorter and its tags fit
\begin{subequations}
\begin{empheq}[left={\mathcal{X}_B := \;\empheqlbrace}]{align}
& \; 0 \leq z_{mij}^{\varrho} \leq \min \left(\Psi_{m}^{\varrho}, D_{j}^{\varrho} \right) y_{mi},  
    && \hspace{-1.3cm}\forall m \in M, i \in  I^{c}, j \in I_{i}, \varrho \in \{a,r\} \label{z_bound} \\
& \; 0 \leq \sum_{i \in I^{c}} \sum_{j \in I_{i}} z_{mij}^{\varrho} \leq  \Psi_{m}^{\varrho}, 
    && \forall m \in M ,\, \varrho \in \{a,r\} \label{z_bound_2} \\
& \; \sum_{m \in M} \sum_{i \in I^{c}} z_{mij}^{a} \leq D_{j}^{a},
    && \forall j \in I \label{z_demand} \\    
& \; z_{mij}^{\varrho} = 0, 
    & & \hspace{-1.76cm} \forall m \in M, i \in I^{c}, j \in I \setminus I_{i}, \varrho \in \{a,r\} \label{eq5} \\
& \; \sum_{l \in L ; \Lambda(l)=j} f_{l}^{\varrho} + \sum_{m \in M} \psi_{mj}^{\varrho} = \sum_{l \in L ; \Gamma(l)=j} f_{l}^{\varrho} + \sum_{m \in M}\sum_{i \in I^c} z_{mij}^{\varrho}, 
    && \forall j \in I^c, \varrho \in \{a,r \} \label{eq8_1} \\
& \; \sum_{l \in L ; \Lambda(l)=j} f_{l}^{\varrho} = \sum_{l \in L ; \Gamma(l)=j} f_{l}^{\varrho} + \sum_{m \in M}\sum_{i \in I^c} z_{mij}^{\varrho}, 
    && \forall j \in I \setminus I^c, \varrho \in \{a,r \} \label{eq8_2} \\
% & \; 0 \leq \psi_{mi}^{\varrho} \leq \Psi_{m}^{\varrho}y_{mi}, 
%     &&  \forall i \in I^c, m \in M, \varrho \in \{a,r \} \label{eq8_3} \\ 
& \; \psi_{mi}^{\varrho} = \sum_{j \in I_i} z_{mij}^{\varrho}, 
    && \hspace{-0.1cm} \forall i \in I^c, m \in M, \varrho \in \{a,r \} \label{psi_z} \\ 
% \displaybreak
& \; \sum_{i \in I^c} z_{mij}^{a} \tan \underline{\theta}_{j} \leq \sum_{i \in I^c} z_{mij}^{r} \leq \sum_{i \in I^c} z_{mij}^{a} \tan \overline{\theta}_{j}, 
    && \forall j \in I, m \in M \label{psi_r} \\
& \; v_{\Gamma(l)} - v_{\Lambda(l)} = \frac{2(f_{l}^{a}R_l + f_{l}^{r}X_l)}{1000}, 
    && \forall l \in L \label{eq9}\\
& \; \underline{V}_j \leq v_{j} \leq \overline{V}_j, 
    && \forall j \in I \label{eq10} \\
& \; - F_{l}^{\varrho} \leq f_{l}^{\varrho} \leq F_{l}^{\varrho}, 
    && \forall l \in L \setminus \hat{L}, \varrho \in \{a,r\} \label{eq11} \\
& f^{\varrho}_l \in \mathbb{R}; \ v_j,\, z^{\varrho}_{mij},\, \psi^{\varrho}_{mi} \in \mathbb{R}_+, 
    && \forall m \in M,\, i \in I^c,\, j \in I, \notag \\
& && \forall l \in L,\, \varrho \in \{a,r\} \label{con-variable}
\end{empheq}
\end{subequations}
\endgroup
Constraint \eqref{z_bound} ensures that the active (resp., reactive) power supplied by MPS $m$ to node $j$ through candidate node $i$ does not exceed either the MPS capacity $\Psi_m^{a}$ (resp., $\Psi_m^{r}$) or the power demand $D_j^{a}$ (resp., $D_j^{r}$) at node $j$.
Constraint \eqref{z_bound_2} ensures that the total active and reactive power output of each MPS does not exceed its corresponding generation capacity. Constraint \eqref{z_demand} ensures that the total active power supplied by the MPSs to node $j$ does not exceed its active power demand $D_j^a$; power delivered to other nodes through a candidate node is carried by the injection $\psi_{mi}^{a}$ and the line flows, and is not counted in $z_{mij}^{a}$. Constraint \eqref{eq5} prohibits power from being supplied through candidate node $i$ to node $j$ when $j$ does not belong to the subnetwork $I_i$.
Constraints \eqref{eq8_1} and \eqref{eq8_2} impose the active and reactive power balance equations at candidate and non-candidate nodes, respectively. 
% Constraint \eqref{eq8_3} limits the power injected by each MPS to its capacity and links this injection to the dispatch decision $y_{mi}$. 
Constraint \eqref{psi_z} ensures consistency between the power delivered to nodes in subnetwork $I_i$ and the power injected by each MPS through the corresponding candidate node. Constraint \eqref{psi_r} enforces the prescribed power-factor bounds by linking the active and reactive power supplied by the MPS units. Constraint \eqref{eq9} represents the linearized DistFlow power flow equations (\citeauthor{baran1989network}, \citeyear{baran1989network}) for radial power distribution systems. Constraint \eqref{eq10} bounds the squared voltage magnitudes at each node.
Constraint \eqref{eq11} limits the active (resp., reactive) power flow on each non-vulnerable line by its corresponding capacity. The capacity limits of the vulnerable lines $l\in\hat L$ are instead enforced probabilistically through the joint chance constraint~\eqref{JCC-2}. Constraint \eqref{con-variable} defines the variable types.

\subsection{MPS Prepositioning and Dispatching Constraints}

The MPS prepositioning and dispatching decisions are here-and-now decisions made before the uncertainty is realized. Although the physical deployment of the MPSs occurs after the disaster, the dispatch decisions represent pre-disaster deployment plans and are therefore determined before the realization of the uncertain event. Let $\hat{b}$ denote the maximum number of MPSs that can be prepositioned at rural depots, and let $\hat{h}$ denote the maximum number of MPSs that can be connected to a single candidate node. The MPSs' prepositioning and dispatching constraints define the following binary linear feasible set:

\begin{subequations}
\begin{empheq}[left={\mathcal{X}_P := \;\empheqlbrace}]{align}
& \sum_{m \in M} x_m \leq \hat{b} && \label{eq1} \\
& \beta_{mjr} \leq x_{m},   && \forall m \in M, j \in I \label{beta_rx} \\
& \beta_{mju} \leq 1 - x_{m}, && \forall m \in M, j \in I \label{beta_ux} \\
& \beta_{mju} + \beta_{mjr} \leq \sum_{i \in I_c: j \in I_{i}} y_{mi},  && \forall m \in M, j \in I \label{beta_uy}\\
& \sum_{m \in M} y_{mi} \leq \hat{h},  && \forall i \in I^{c} \label{eq2} \\
& \sum_{i \in I^{c}} y_{mi} \leq 1, && \forall m \in M \label{eq3-1}\\
& x_m,\, \beta_{mjr},\, \beta_{mju},\, y_{mi} \in \{0,1\};\  && \forall m \in M,\, i \in I^c,\, j \in I \label{fp-types}
\end{empheq}
\end{subequations}
Constraint \eqref{eq1} limits the total number of MPS units that can be prepositioned at rural depots to~$\hat{b}$.
Constraints \eqref{beta_rx} and \eqref{beta_ux} ensure that MPS $m$ can supply power to node $j$ from a rural (resp., urban) depot only if it has been prepositioned at a rural (resp., urban) depot.
Constraint \eqref{beta_uy} further requires that MPS $m$ can supply power to node $j$ only if it is dispatched to a candidate node $i$ located in the same subnetwork as node $j$.
Constraint \eqref{eq2} stipulates that each candidate node~$i$ can connect to at most $\hat{h}$ MPS units.
Constraint \eqref{eq3-1} ensures that each MPS is dispatched to at most one candidate node. 
Constraint \eqref{fp-types} defines the binary variables.
% \WMBox{Placeholder to remind myself (before submission) to remove the blank space before next section.}

%%%%%%%%%%%%%%%%%%%%%%%%%%%%%%%%%%%%%%%%%%%%%%%%%%%%%%%%%%%%%%%%%%%%%%%%
\section{Standard Boolean Reformulation Tools} \label{ec-bool}

This section presents the matrix form of the decision-independent chance constraint~\eqref{JCC-2}, and the standard Boolean reformulation of the decision-independent joint chance constraint, which relies on the cutpoints, recombinations, and binarization introduced in Section~\ref{sec-bool-prelim}.

\subsection{Decision-Independent Chance Constraint in Matrix Form} \label{sect-matrix}
In this section, we derive an equivalent matrix representation of the decision-independent chance constraint~\eqref{JCC-2}.
Besides providing a more compact notation, this representation serves as the foundation for the Boolean reformulation developed in the remainder of the section.

\begin{lemma} \label{matrix}
In matrix notation, the joint chance constraint \eqref{JCC-2} is equivalent to
    \begin{subequations}
        \begin{align} \label{idept-m}
            \mathbb{P}_{\boldsymbol \eta}(\mathbf{T}\mathbf{f} - \boldsymbol{\eta} \geq \mathbf{0}) \geq  \hat{\alpha}^L \ ,
        \end{align}
    \end{subequations}
where $\mathbf{T}\in\mathbb{R}^{4|\hat L|\times 2|\hat L|}$ is a deterministic technology matrix. Each column of $\mathbf{T}$ corresponds to one flow variable $f^{\varrho}_l$, $l\in\hat L$, $\varrho\in\{a,r\}$, and contains exactly two nonzero entries: $+1$ in one row and $-1$ in the next. These two rows encode the inequalities $f^{\varrho}_l\ge-\eta^{\varrho}_l$ and $-f^{\varrho}_l\ge-\eta^{\varrho}_l$, which together are equivalent to $-\eta^{\varrho}_l\le f^{\varrho}_l\le\eta^{\varrho}_l$. Accordingly, $\mathbf{f}=(f^a_1,\ldots,f^a_{|\hat L|},f^r_1,\ldots,f^r_{|\hat L|})$ is the $2|\hat L|$-dimensional vector of flow variables, and
$\boldsymbol{\eta}=(-\eta^a_1,-\eta^a_1,\ldots,-\eta^a_{|\hat L|},-\eta^a_{|\hat L|},-\eta^r_1,-\eta^r_1,\ldots,-\eta^r_{|\hat L|},-\eta^r_{|\hat L|})$
is the $4|\hat L|$-dimensional random right-hand side, in which each negative line capacity appears twice, once for each row associated with the corresponding flow variable.
\end{lemma}

\begin{proof}
For every $l\in\widehat L$ and $\varrho\in{a,r}$, the two-sided inequality
$$
-\eta_l^\varrho \leq f_l^\varrho \leq \eta_l^\varrho
$$
is equivalent to the pair of inequalities
\begin{equation}
\label{STACK}
f_l^\varrho \geq -\eta_l^\varrho, \qquad
-f_l^\varrho \geq -\eta_l^\varrho \ .
\end{equation}
By definition, the technology matrix $\mathbf{T}$ has the form:
\[
\mathbf{T} =
\begin{bmatrix}
    1 & 0 & 0 & \ldots & 0 \\
    -1 & 0 & 0 & \ldots & 0 \\
    \ldots & \ldots & \ldots & \ldots & \ldots \\
    0 & 0 & 0 & \ldots & 1 \\
    0 & 0 & 0 & \ldots & -1
\end{bmatrix}_{4|\hat{L}| \times 2|\hat{L}|}
\]
Together with the transformed random right-hand-side vector $\boldsymbol{\eta}$ defined in Lemma~\ref{matrix}, stacking the inequalities in~\eqref{STACK} over all $l\in\widehat{L}$ and $\varrho\in\{a,r\}$ yields
$$
T\boldsymbol{f}-\boldsymbol{\eta} \geq \boldsymbol{0} \ .
$$
Hence, the two representations define the same event, and, therefore, we have:
$$
\begin{aligned}
&\mathbb{P}_{\boldsymbol{\eta}}
\left(-\eta_l^\varrho \leq f_l^\varrho \leq \eta_l^\varrho,
\quad \varrho\in\{a,r\}, \quad \forall l\in\widehat L \right)
\quad = \quad \mathbb{P}_{\boldsymbol{\eta}}
\left(T\boldsymbol{f}-\boldsymbol{\eta} \geq \boldsymbol{0}
\right) \ .
\end{aligned}
$$
\end{proof}

%%%%%%%%%%%%%%%%%%%%%%%%%%%%%%%%%%%%%%%%%%%%%%%%%%%%%%%%%%%%%%%%%%%%%%%%
\subsection{\textcolor{black}{Boolean Reformulation of Decision-Independent Joint Chance Constraint}} \label{sec-br-did}

This section presents the standard Boolean reformulation for the decision-independent joint chance constraint~\eqref{idept-m}. This reformulation serves two purposes. First, it illustrates how the Boolean framework converts the chance constraint into an equivalent MILP problem. Second, it provides the conceptual foundation needed to understand why the same construction cannot be applied directly when the probabilities of the scenarios  depend on the decision variables.

The following lemma summarizes the standard Boolean reformulation for the decision-independent joint chance constraint.
\begin{lemma} \label{bool-reform-did}
Let $T_i$ be the $i$-th row of the technology matrix $T$ (Lemma~\ref{matrix}), let $\hat{u}_{ig}$ be a binary decision variable associated with cutpoint $\hat{c}_{ig}$, and let $\hat{K}^{-}$ index the $p$-insufficient recombinations $H^{-}$. The system of mixed-integer linear constraints
\begin{subequations} \label{b-did}
\begin{align}
& T_i \boldsymbol{f} \ge \sum_{g=1}^{n_i}\hat{c}_{ig}\hat{u}_{ig}
  && i\in\bar{I} \label{b-did-1}\\
& \sum_{i\in\bar{I}}\sum_{g=1}^{n_i}\hat{\beta}^{k}_{ig}\hat{u}_{ig} \le |\bar{I}|-1
  && k\in\hat{K}^{-} \label{b-did-2}\\
& \sum_{g=1}^{n_i}\hat{u}_{ig} = 1
  && i\in\bar{I} \label{b-did-3}\\
& \hat{u}_{ig} \in\{0,1\}
  && i\in\bar{I},\ g=1,\dots,n_i \label{b-did-4}
\end{align}
\end{subequations}
is equivalent to the chance constraint~\eqref{idept-m}.
Equivalently, the projection of  \eqref{b-did-1}--\eqref{b-did-4} onto the $\boldsymbol{f}$-space coincides  with the feasible set defined by~\eqref{idept-m}.
\end{lemma}

\begin{proof}
Let $p=\hat{\alpha}^{L}\in(0,1]$ and let $\mathbb{F}$ be the joint CDF of $\boldsymbol{\eta}$, which is nondecreasing in the componentwise order. Since $\mathbb{P}_{\boldsymbol{\eta}}(\mathbf{T}\mathbf{f}-\boldsymbol{\eta}\ge\mathbf{0})=\mathbb{F}(\mathbf{T}\mathbf{f})$, constraint~\eqref{idept-m} reads $\mathbb{F}(\mathbf{T}\mathbf{f})\ge p$. Steps~1 and~2 translate constraints~\eqref{b-did-1}--\eqref{b-did-4} into conditions on a recombination selected by $\hat{\mathbf{u}}$, and Step~3 shows that these conditions are equivalent to~\eqref{idept-m}.

\medskip
\noindent\textit{Step 1: $\hat{\mathbf{u}}$ selects a recombination.}
Constraints~\eqref{b-did-3}--\eqref{b-did-4} hold if and only if, for each $i\in\bar{I}$, exactly one index $g_i$ has $\hat{u}_{ig_i}=1$. Hence they define a one-to-one correspondence between $\hat{\mathbf{u}}$ and the recombinations $\hat{\boldsymbol{\eta}}(\hat{\mathbf{u}}):=(\hat{c}_{1g_1},\dots,\hat{c}_{|\bar{I}|g_{|\bar{I}|}})\in H$. Since $\sum_{g}\hat{c}_{ig}\hat{u}_{ig}=\hat{c}_{ig_i}$, constraint~\eqref{b-did-1} states that $\hat{\boldsymbol{\eta}}(\hat{\mathbf{u}})\le\mathbf{T}\mathbf{f}$.

\medskip
\noindent\textit{Step 2: \eqref{b-did-2} holds if and only if $\hat{\boldsymbol{\eta}}(\hat{\mathbf{u}})\in H^{+}$.}
For $k\in\hat{K}^{-}$, we have from \eqref{eq-binarize} that:
\[
\sum_{i\in\bar{I}}\sum_{g=1}^{n_i}\hat{\beta}^{k}_{ig}\hat{u}_{ig}
=\sum_{i\in\bar{I}}\hat{\beta}^{k}_{ig_i}
=\big|\{i\in\bar{I}:\hat{c}_{ig_i}\le\hat{\eta}^{k}_{i}\}\big| \ . 
\]
So~\eqref{b-did-2} states that $\hat{\boldsymbol{\eta}}(\hat{\mathbf{u}})\not\le\hat{\boldsymbol{\eta}}^{k}$ for every $\hat{\boldsymbol{\eta}}^{k}\in H^{-}$. If $\hat{\boldsymbol{\eta}}(\hat{\mathbf{u}})\in H^{-}$, this fails for $\hat{\boldsymbol{\eta}}^{k}=\hat{\boldsymbol{\eta}}(\hat{\mathbf{u}})$. If $\hat{\boldsymbol{\eta}}(\hat{\mathbf{u}})\in H^{+}$, it holds, since $\hat{\boldsymbol{\eta}}(\hat{\mathbf{u}})\le\hat{\boldsymbol{\eta}}^{k}$ would give $\mathbb{F}(\hat{\boldsymbol{\eta}}^{k})\ge\mathbb{F}(\hat{\boldsymbol{\eta}}(\hat{\mathbf{u}}))\ge p$, contradicting $\hat{\boldsymbol{\eta}}^{k}\in H^{-}$.

\medskip
\noindent\textit{Step 3: Equivalence with~\eqref{idept-m}.}
From Steps~1 and~2, constraints~\eqref{b-did-1}--\eqref{b-did-4} are 
feasible for some $\hat{\mathbf{u}}$ if and only if there exists a 
$p$-sufficient recombination $\hat{\boldsymbol{\eta}}\in H^{+}$, such that
$\hat{\boldsymbol{\eta}}\le \mathbf{T}\boldsymbol{f}$.
It therefore remains to show that such a recombination exists if and only if
$ \mathbb{F}(\mathbf{T}\boldsymbol{f})\ge p$.

\smallskip
\noindent
(i) \emph{\eqref{b-did-1}--\eqref{b-did-4} imply~\eqref{idept-m}.}
Suppose that there exists $\hat{\boldsymbol{\eta}}\in H^{+}$ satisfying
$\hat{\boldsymbol{\eta}}\le\mathbf{T}\boldsymbol{f}$. Since $\mathbb{F}$ is 
nondecreasing in the componentwise order, we have $\mathbb{F}(\mathbf{T}\boldsymbol{f})
\ge \mathbb{F}(\hat{\boldsymbol{\eta}}) \ge p$. 
Hence~\eqref{idept-m} holds.

\smallskip
\noindent
(ii) \emph{\eqref{idept-m} implies~\eqref{b-did-1}--\eqref{b-did-4}.}
Let $\mathbf{y}:=\mathbf{T}\boldsymbol{f}$ satisfy $\mathbb{F}(\mathbf{y})\ge p$. 
We construct a recombination by rounding each component $y_i$ down to the largest realized value of $\eta_i$ not exceeding $y_i$. This operation does not change the probability of the event $\{\boldsymbol{\eta}\le\mathbf{y}\}$.
\\
Indeed, for every $i\in\bar I$, we have 
\[
\mathbb{F}_i(y_i)\ge \mathbb{F}(\mathbf{y})\ge p>0 \ .
\]
So there exists at least one realized value $\hat{\eta}_i^k\le y_i$. Define:
$
\hat{\eta}^{\ast}_i := \max\left\{\hat{\eta}^{k}_i: \hat{\eta}^{k}_i\le y_i,\ k\in\hat{K}
\right\}\ $. 
\\
By construction, there is no realized value of $\eta_i$ in the interval
$(\hat{\eta}^{\ast}_i,y_i]$. Therefore,
\[
\mathbb{F}_i(\hat{\eta}^{\ast}_i) = \mathbb{F}_i(y_i) \ge p,
\]
which implies that $\hat{\eta}^{\ast}_i\in C_i$. Hence, we have:
\[
\hat{\boldsymbol{\eta}}^{\ast} := (\hat{\eta}^{\ast}_i)_{i\in\bar I} \in H.
\]
Moreover, $\hat{\boldsymbol{\eta}}^{\ast}\le\mathbf{y}$ by construction.
For every realization $\hat{\boldsymbol{\eta}}^k$, we have
\[
\hat{\boldsymbol{\eta}}^k\le\mathbf{y} \quad\Longrightarrow\quad 
\hat{\boldsymbol{\eta}}^k\le\hat{\boldsymbol{\eta}}^{\ast},
\]
because $\hat{\eta}^{\ast}_i$ is the largest realized value of component $i$ not exceeding $y_i$. Conversely, we have
\[
\hat{\boldsymbol{\eta}}^k\le\hat{\boldsymbol{\eta}}^{\ast} \quad\Longrightarrow\quad
\hat{\boldsymbol{\eta}}^k\le\mathbf{y},
\]
since $\hat{\boldsymbol{\eta}}^{\ast}\le\mathbf{y}$. It follows that 
\[
\{\boldsymbol{\eta}\le\hat{\boldsymbol{\eta}}^{\ast}\} =
\{\boldsymbol{\eta}\le\mathbf{y}\},
\]
and consequently
\[
\mathbb{F}(\hat{\boldsymbol{\eta}}^{\ast}) = \mathbb{F}(\mathbf{y}) \ge p.
\]
Therefore $\hat{\boldsymbol{\eta}}^{\ast}\in H^{+}$.
\\
Finally, Steps~1 and~2 imply that the binary vector $\hat{\mathbf{u}}$ selecting $\hat{\boldsymbol{\eta}}^{\ast}$ satisfies
\eqref{b-did-1}--\eqref{b-did-4}.
\end{proof}

The reformulation above relies on the fact that the sets of $p$-insufficient recombinations are known before solving the optimization problem. As shown in Sections~\ref{sec-br-dd-icc} and~\ref{sec-br-dd-jcc}, this property no longer holds when the probabilities of the scenarios are decision-dependent.

%%%%%%%%%%%%%%%%%%%%%%%%%%%%%%%%%%%%%
%%%%%%%%%%%%%%%%%%%%%%%%%%%%%%%%%%%%%%%%%%%%%%%%%%%
\section{Standard Linearization Methods} \label{ec-mccormick}

This section recalls two standard linearization techniques that will be repeatedly used to reformulate the bilinear terms arising through the reformulation process described in this study. 

\begin{definition}[Linearization Methods] \label{def-mccormick}
\mbox{  }
\begin{itemize}
\item Product of binary variables: \\
The polynomial set 
$\{({y}_1,{y}_2,{z}) \in \{0,1\}^2 \times \{0,1\}: {z} = {y}_1 {y}_2 \}$ 
is equivalent to the MILP set (\citeauthor{FORTET}, \citeyear{FORTET}): 
\vspace{-0.05in}
\begin{equation}
\label{FOR}
\mathcal{F}_{{y}_{1} {y}_{2}}^{{z}}=\Big\{ ({y}_1,{y}_2,{z}): 
{z} \geq 0, \;
{z} \geq {y}_1+{y}_2 - 1, \; 
{z} \leq  {y}_i, \;  i=1,2   \Big\} \ .
\vspace{-0.1205in}
\end{equation}

\item
Product of a bounded continuous variable by a binary one: \\
Let $0 \leq \underline{{x}} \leq \overline{{x}}$.
The polynomial set 
$\{({y},{x},{z}) \in \{0,1\} \times [\underline{{x}},\overline{{x}}] \times [0,\overline{{x}}]: {z} ={y} {x} \}$ 
can be equivalently represented with the MILP set (\citeauthor{mccormick1976computability}, \citeyear{mccormick1976computability}): 
\vspace{-0.075in}
\begin{equation}
\label{R-FOR}
\mathcal{M}_{{y} {x}}^{{z}}=\Big\{ ({y},{x},{z}): 
{z} \geq \underline{{x}} {y}, \;
{z} \geq \overline{{x}}({y}-1)+{x}, \; 
{z} \leq  \overline{{x}} {y}, \: {z} \leq \underline{{x}}({y}-1)+{x} \Big\} \ .
\end{equation}
\end{itemize}
\end{definition}
Throughout the paper we index these two sets by the variables they involve: the superscript denotes the auxiliary product variable and the subscript the two factors. 
Thus, the set  $\mathcal{M}^{\tau}_{\gamma\epsilon}$ enforces $\tau=\gamma\epsilon$, and 
$\mathcal{F}^{\zeta}_{y_1y_2}$ enforces $\zeta=y_1y_2$; the specific indices vary with the context in which each set is invoked.
%%%%%%%%%%%%%%%%%%%%%%%%%%%%%%%%%%%%%%%%%%%%%%%%%%%%%%%%%%%%%%%%%%%%%%%%%%%%%

\section{Proofs}
%%%%%%%%%%%%%%%%%%%%%%%%%%%%%%%%%%%%%%%%%%%%%%%%%%%%%%%%%%%%%%%%%%%%%%%%%%%%%

\subsection{Proof of Proposition \ref{REM0}} \label{pf-REM0}

\begin{proof}
Recall that
$$
P_j^0 = \sum_{\omega_j^k\in\Omega_j^0}p_j^k, \qquad P_j^\uparrow = \sum_{\omega_j^k\in\Omega_j^\uparrow}p_j^k, \qquad
P_j^\downarrow = \sum_{\omega_j^k\in\Omega_j^\downarrow}p_j^k \ .
$$
Since $\Omega_j^0$, $\Omega_j^\uparrow$, and $\Omega_j^\downarrow$ form a partition of $\Omega_j$, we have:
\begin{equation}
P_j^0+P_j^\uparrow+P_j^\downarrow=1 \ .
\label{eq:hd-sum-node}
\end{equation}
For notational convenience, let
$\theta_j=c_j\gamma_j\phi_j$.
Since $c_j,\gamma_j,\phi_j\geq 0$, we have $\theta_j\geq 0$.

\medskip
\noindent
\medskip
\noindent
\textit{Property (i).}
We first establish the nonnegativity of the distorted probabilities. For every
$\omega_j^k\in\Omega_j^0\cup\Omega_j^\uparrow$, Definition \ref{def1} immediately gives
$\widetilde p_j^k\geq 0$. For every $\omega_j^k\in\Omega_j^\downarrow$, Definition \ref{def1} gives
\begin{equation}
\widetilde p_j^k = p_j^k \left( 1-\frac{P_j^\uparrow}{P_j^\downarrow}\theta_j \right) \ ,
\label{eq:downward-prob}
\end{equation}
where $\theta_j=c_j\gamma_j\phi_j\geq 0$.
\\
Because $(\gamma_j,\phi_j)\in\Pi_j$, the definition of $\pi_j^{\max}$ implies $\gamma_j\phi_j\leq\pi_j^{\max}$.
Moreover, using \eqref{cj-admissible}, we have:
\[
c_j \leq \frac{P_j^\downarrow}   {P_j^\uparrow\pi_j^{\max}} \ .
\]
It follows that: 
\[
\theta_j = c_j\gamma_j\phi_j \leq c_j\pi_j^{\max} 
\leq \frac{P_j^\downarrow}{P_j^\uparrow}.
\]
Therefore, $1-\frac{P_j^\uparrow}{P_j^\downarrow}\theta_j
\geq 0$,
and hence, by \eqref{eq:downward-prob}, we have  
$\widetilde p_j^k\geq 0, \ \omega_j^k\in\Omega_j^\downarrow$.
\\
Along with the nonnegativity of the distorted probabilities on
$\Omega_j^0\cup\Omega_j^\uparrow$, this establishes $\widetilde p_j^k~\geq~0,~k\in K_j$.
\\
We next establish that the distorted probabilities sum to one. Using
Definition \ref{def1} and the identity
$P_j^0+P_j^\uparrow+P_j^\downarrow=1$, we obtain:
\begin{align*}
\sum_{k\in K_j}\widetilde p_j^k
&= \sum_{\omega_j^k\in\Omega_j^0}p_j^k +
\sum_{\omega_j^k\in\Omega_j^\uparrow} p_j^k(1+\theta_j)
+ \sum_{\omega_j^k\in\Omega_j^\downarrow} p_j^k
\left( 1-\frac{P_j^\uparrow}{P_j^\downarrow}\theta_j \right)
\\
& =  
P_j^0 + P_j^\uparrow(1+\theta_j) + P_j^\downarrow
\left( 1-\frac{P_j^\uparrow}{P_j^\downarrow}\theta_j \right)
\; 
= \; 
P_j^0+P_j^\uparrow+P_j^\downarrow
\; = \; 
1.
\end{align*}
Thus, $\widetilde p_j^k\geq 0$ for all $k\in K_j$ and
$\sum_{k\in K_j}\widetilde p_j^k=1$, so the distorted probabilities define
a valid probability distribution.

\medskip
\noindent
\textit{Property (ii).}
For every $\omega_j^k\in\Omega_j^0$, Definition \ref{def1} gives
$\widetilde p_j^k=p_j^k$.
Hence, the probabilities of the scenarios in $\Omega_j^0$ remain unchanged.

\medskip
\noindent
\textit{Property (iii).}
For every $\omega_j^k\in\Omega_j^\uparrow$, Definition \ref{def1} gives
$\widetilde p_j^k = p_j^k(1+\theta_j)$.
Since $\theta_j=c_j\gamma_j\phi_j\geq 0$, we have
$1+\theta_j\geq 1$,
and therefore
$\widetilde p_j^k\geq p_j^k$. In particular, if $c_j\gamma_j\phi_j=0$, then $\theta_j=0$, and consequently
$\widetilde p_j^k=p_j^k$.

\medskip
\noindent
\textit{Property (iv).}
For every $\omega_j^k\in\Omega_j^\downarrow$, Definition \ref{def1} gives:
\[
\widetilde p_j^k = p_j^k \left( 1-\frac{P_j^\uparrow}{P_j^\downarrow}\theta_j \right).
\]
Since $P_j^\uparrow>0$, $P_j^\downarrow>0$, and $\theta_j\geq 0$, we have:
$1-\frac{P_j^\uparrow}{P_j^\downarrow}\theta_j \leq 1$.
Therefore, $\widetilde p_j^k\leq p_j^k$. In particular, if $c_j\gamma_j\phi_j=0$, then $\theta_j=0$, and consequently
$\widetilde p_j^k=p_j^k$.
\end{proof}

%%%%%%%%%%%%%%%%%%%%%%%%%%%%%%%%%%%%%%%%%%%%%%%%%%
\subsection{Properties of the Subnetwork Coupling Function} \label{pf-REM2}

Proposition~\ref{prop2} establishes the key properties of the subnetwork coupling function $\bar{g}_S$ of Definition~\ref{def2}.

\begin{prop}[Properties of Subnetwork Coupling Function]
\label{prop2}
Suppose that $\bar P_S^\uparrow>0$, $\bar P_S^\downarrow>0$, and that
$\bar c_S$ satisfies \eqref{c-S-admissible}. Then, for every feasible
$(\bar\gamma_S,\bar\phi_S)\in\bar\Pi_S$, the coupling function $\bar g_S$
satisfies the following properties:
\begin{enumerate}[(i)]

\item \textbf{Probability distribution.}
The distorted probabilities define a valid probability distribution:
\vspace{-0.1in}
\[
\bar p_S^k\geq 0,
\qquad \forall k\in\bar K_S,
\qquad
\sum_{k\in\bar K_S}\bar p_S^k=1.
\]
\vspace{-0.35in}
\item \textbf{Invariance.}
For every $\bar{\boldsymbol{\omega}}_S^k\in\bar\Omega_S^0$, we have: $\bar p_S^k=\hat p_S^k$.

\item \textbf{Probability increase.}
For every
$\bar{\boldsymbol{\omega}}_S^k\in\bar\Omega_S^\uparrow$, we have: $\bar p_S^k\geq\hat p_S^k$.
% \mbox{Equality holds whenever $\bar c_S\bar\gamma_S\bar\phi_S=0$.}

\item \textbf{Probability decrease.}
For every
$\bar{\boldsymbol{\omega}}_S^k\in\bar\Omega_S^\downarrow$, we have:
$\bar p_S^k\leq\hat p_S^k$.
%  \mbox{Equality holds whenever $\bar c_S\bar\gamma_S\bar\phi_S=0$.}

\item \textbf{Monotonicity of distorted joint distribution.}
Let $\bar F_{\bar{\boldsymbol{\xi}}_S
\mid\bar\gamma_S,\bar\phi_S}(\bar{\boldsymbol{x}}) = 
\sum_{\bar{\boldsymbol{\omega}}_S^k\leq\bar{\boldsymbol{x}}} \bar p_S^k$
denote the distorted joint cumulative distribution function.
Then, for every $\bar{\boldsymbol{x}}\geq\bar{\boldsymbol r}_{|S}$,
\vspace{-0.1in}
\[
\bar F_{\bar{\boldsymbol{\xi}}_S \mid\bar\gamma_S,\bar\phi_S}(\bar{\boldsymbol{x}})
\geq \hat F_S(\bar{\boldsymbol{x}}),
\]
and
$\bar F_{\bar{\boldsymbol{\xi}}_S \mid\bar\gamma_S,\bar\phi_S}(\bar{\boldsymbol{x}})$
is nondecreasing in the product $\bar\gamma_S\bar\phi_S$.
\end{enumerate}
\end{prop}

\begin{proof}
For notational convenience, define $\bar{\theta}_S := \bar c_S\bar\gamma_S\bar\phi_S$.
\\ 
Since $\bar c_S\geq 0$, $\bar\gamma_S\geq 0$, and $\bar\phi_S\geq 0$, we have $\bar{\theta}_S\geq 0$.
Moreover, by the definition of $\bar\pi_S^{\max}$ and the admissibility
condition \eqref{c-S-admissible}, we have $\bar{\theta}_S \leq \bar c_S\bar\pi_S^{\max} \leq \frac{\bar P_S^\downarrow}{\bar P_S^\uparrow}$.
Recall also that $\bar P_S^0+\bar P_S^\uparrow+ \bar P_S^\downarrow=1$.

\medskip
\noindent
\textit{Property (i).}
We first establish nonnegativity. For
$\bar{\boldsymbol{\omega}}_S^k\in\bar\Omega_S^0$,
Definition~\ref{def2} gives $\bar p_S^k=\hat p_S^k\geq 0$. \\
For $\bar{\boldsymbol{\omega}}_S^k\in\bar\Omega_S^\uparrow$, we have $\bar p_S^k = \hat p_S^k(1+\bar\theta_S) \geq 0$. Finally, for
$\bar{\boldsymbol{\omega}}_S^k\in\bar\Omega_S^\downarrow$, we have 
$\bar p_S^k =
\hat p_S^k \left( 1- \frac{\bar P_S^\uparrow}{\bar P_S^\downarrow} \bar\theta_S \right)$.
Since $ \bar\theta_S \leq \frac{\bar P_S^\downarrow}{\bar P_S^\uparrow}$, the term in parentheses is nonnegative, and hence
$\bar p_S^k\geq0$.

To establish normalization, summing the distorted probabilities over the
three HD sets yields:
\begin{align*}
\sum_{k\in\bar K_S}\bar p_S^k = \bar P_S^0 + (1+\bar\theta_S)\bar P_S^\uparrow
+ \left( 1- \frac{\bar P_S^\uparrow}{\bar P_S^\downarrow} \bar\theta_S \right) \bar P_S^\downarrow \; = \; 
\bar P_S^0+\bar P_S^\uparrow+\bar P_S^\downarrow + \bar\theta_S\bar P_S^\uparrow
- \bar\theta_S\bar P_S^\uparrow \; = 1 \; .
\end{align*}
Therefore, the distorted probabilities define a valid probability
distribution.

\medskip
\noindent
\textit{Property (ii).}
For every
$\bar{\boldsymbol{\omega}}_S^k\in\bar\Omega_S^0$,
Definition~\ref{def2} directly gives $\bar p_S^k=\hat p_S^k$.

\medskip
\noindent
\textit{Property (iii).}
For every
$\bar{\boldsymbol{\omega}}_S^k\in\bar\Omega_S^\uparrow$, we have $\bar p_S^k = \hat p_S^k(1+\bar\theta_S)$.
Since $\bar\theta_S\geq0$, it follows that $
\bar p_S^k\geq\hat p_S^k$.
\\
Equality holds whenever $\bar\theta_S=0$, that is, whenever $\bar c_S\bar\gamma_S\bar\phi_S=0$.

\medskip
\noindent
\textit{Property (iv).}
For every
$\bar{\boldsymbol{\omega}}_S^k\in\bar\Omega_S^\downarrow$, we have: $\bar p_S^k = \hat p_S^k
\left(1-\frac{\bar P_S^\uparrow}{\bar P_S^\downarrow} \bar\theta_S \right)$.
Since $\bar P_S^\uparrow>0$, $\bar P_S^\downarrow>0$, and $\bar\theta_S\geq0$, the multiplier is at most one. Therefore, $\bar p_S^k\leq\hat p_S^k$. Equality holds whenever $\bar\theta_S=0$, that is, whenever $\bar c_S\bar\gamma_S\bar\phi_S=0$.

\medskip
\noindent
\textit{Property (v).}
Fix
$\bar{\boldsymbol{x}}\geq\bar{\boldsymbol r}_{|S}$.
By Definition~\ref{def2}, the difference between the distorted and baseline joint cumulative distribution functions can be written as:
\begin{align}
&
\bar F_{\bar{\boldsymbol{\xi}}_S
\mid\bar\gamma_S,\bar\phi_S}
(\bar{\boldsymbol{x}})
- \hat F_S(\bar{\boldsymbol{x}}) \; = \; 
\bar\theta_S 
\left[ \sum_{\substack{ \bar{\boldsymbol{\omega}}_S^k\in\bar\Omega_S^\uparrow\\
\bar{\boldsymbol{\omega}}_S^k\leq\bar{\boldsymbol{x}}
}}
\hat p_S^k - \frac{\bar P_S^\uparrow}{\bar P_S^\downarrow}
\sum_{\substack{\bar{\boldsymbol{\omega}}_S^k\in\bar\Omega_S^\downarrow\\
\bar{\boldsymbol{\omega}}_S^k\leq\bar{\boldsymbol{x}}
}}
\hat p_S^k
\right].
\label{eq:prop2-cdf}
\end{align}
From the definition of $\bar\Omega_S^\uparrow$, we know that every scenario
$\bar{\boldsymbol{\omega}}_S^k\in\bar\Omega_S^\uparrow$ satisfies $\bar{\boldsymbol{\omega}}_S^k
\leq \bar{\boldsymbol r}_{|S}$.
Since $\bar{\boldsymbol{x}}\geq\bar{\boldsymbol r}_{|S}$, all scenarios in $\bar\Omega_S^\uparrow$ are included in the first sum in \eqref{eq:prop2-cdf}. Hence,
$\sum_{\substack{
\bar{\boldsymbol{\omega}}_S^k\in\bar\Omega_S^\uparrow\\
\bar{\boldsymbol{\omega}}_S^k\leq\bar{\boldsymbol{x}}
}}
\hat p_S^k = \bar P_S^\uparrow$.
Moreover, we have $\sum_{\substack{\bar{\boldsymbol{\omega}}_S^k\in\bar\Omega_S^\downarrow\\
\bar{\boldsymbol{\omega}}_S^k\leq\bar{\boldsymbol{x}}
}}
\hat p_S^k \leq \bar P_S^\downarrow
$.
Therefore, the bracketed term in \eqref{eq:prop2-cdf} satisfies:
\vspace{-0.15in}
\begin{align*}
&
\bar P_S^\uparrow - \frac{\bar P_S^\uparrow}{\bar P_S^\downarrow}
\sum_{\substack{\bar{\boldsymbol{\omega}}_S^k\in\bar\Omega_S^\downarrow\\
\bar{\boldsymbol{\omega}}_S^k\leq\bar{\boldsymbol{x}}
}}
\hat p_S^k \; \geq \; 
\bar P_S^\uparrow - \frac{\bar P_S^\uparrow}{\bar P_S^\downarrow} \bar P_S^\downarrow \; 
= \; 0 \ .
\end{align*}
Since $\bar\theta_S\geq0$, it follows that
$\bar F_{\bar{\boldsymbol{\xi}}_S \mid\bar\gamma_S,\bar\phi_S} (\bar{\boldsymbol{x}})
\geq \hat F_S(\bar{\boldsymbol{x}})$. 
\\
Finally, for fixed $\bar{\boldsymbol{x}}$, the bracketed term in \eqref{eq:prop2-cdf} is independent of $\bar\gamma_S$ and $\bar\phi_S$ and is nonnegative. Hence the distorted joint cumulative distribution function is affine and nondecreasing in $\bar\theta_S = \bar c_S\bar\gamma_S\bar\phi_S$.
For fixed $\bar c_S\geq0$, it is therefore nondecreasing in the product $\bar\gamma_S\bar\phi_S$.
\end{proof}

%%%%%%%%%%%%%%%%%%%%%%%%%%%%%%%%%%%%%%%%%%%%%%%%%%%%%%%%%%%%%%%%%%%%
%%%%%%%%%%%%%%%%%%%%%%%%%%%%%%%%%%%%%%%%%%%%%%%%%%%%%%%%%%%%%%%%%%%%
\subsection{Proof of Theorem \ref{thm-b-did}} \label{pf-thm-b-did}

\begin{proof}
Consider any arbitrary node $j\in I$. We show that a decision
$(\gamma_j,\phi_j,q_j)$ satisfies~\eqref{ICC-1} if and only if there exists a
binary vector $\widetilde{\boldsymbol z}_j$, such that $(\gamma_j,\phi_j,q_j,\widetilde{\boldsymbol z}_j)$ satisfies \eqref{form-b-icc-equ}. Since the argument is node-specific, the same reasoning applies independently to every $j\in I$.

\medskip
\noindent
\emph{(i) Preliminary observation.}
Constraints~\eqref{b-order} force the vector $(\tilde{z}^{1}_j,\dots,\tilde{z}^{n_j}_j)$ to be nonincreasing in $g$. 
If $\tilde{z}^{g}_j=1$, then $\tilde{z}^{g'}_j=1$ for all $g'<g$. Hence any feasible $\tilde{\boldsymbol z}_j$ has the prefix form $(1,\dots,1,0,\dots,0)$, and, since~\eqref{z-sum} guarantees that at least one entry equals $1$, there is a well-defined largest active index: 
\[
g^{\star} = \max\{g:\tilde{z}^{g}_j=1\} \in\{1,\dots,n_j\} \ .
\]
Thus, $g^\star$ uniquely determines the candidate cutpoint $\widetilde c_j^{g^\star}$ associated with the selected prefix.
\\
Defining
\[
\delta_j^g = \widetilde c_j^g-\widetilde c_j^{g+1}, \; g=1,\ldots,n_j-1,
\]
the right-hand side of~\eqref{b-condition} reduces to $\widetilde c_j^{g^\star}$:
\vspace{-0.1in}
\begin{equation}
\widetilde c_j^1 - \sum_{g=1}^{n_j-1} \widetilde z_j^{g+1}\delta_j^g 
= \widetilde c_j^1 - \sum_{g=1}^{g^\star-1}\delta_j^g                 
= \widetilde c_j^{g^\star}.
\label{eq-telescope}
\end{equation}
Thus, constraint~\eqref{b-condition} is exactly the requirement $q_j\geq \widetilde c_j^{g^\star}$.

\medskip
\noindent
\emph{(ii) Equivalence ($\Leftarrow$): Any solution of \eqref{form-b-icc-equ} satisfies~\eqref{ICC-1}.}
\\
Let $(\gamma_j,\phi_j,q_j,\tilde{\boldsymbol z}_j)$ satisfy \eqref{form-b-icc-equ}, and let $g^{\star}$ be defined as above.
Evaluating~\eqref{b-cdf} at $g=g^{\star}$, where $\tilde{z}^{g^{\star}}_j=1$, yields:
\[
\Ftil_{\xi_j\mid\gamma_j,\phi_j} (\tilde{c}^{g^{\star}}_j) \ge \alpha_j.
\]
Hence $\tilde{c}^{g^{\star}}_j$ is $p$-sufficient under the distorted distribution induced by $(\gamma_j,\phi_j)$. 
By~\eqref{eq-telescope}, constraint~\eqref{b-condition} gives $q_j\ge\tilde{c}^{g^{\star}}_j$. Since the distorted CDF is nondecreasing in its argument, we have
\vspace{-0.1in}
\[
\tilde{\mathbb P}_{\xi_j\mid\gamma_j,\phi_j}(\xi_j\le q_j) \ge \Ftil_{\xi_j\mid\gamma_j,\phi_j} (\tilde{c}^{g^{\star}}_j) \ge\alpha_j \ ,
\]
which is precisely~\eqref{ICC-1}.

\medskip
\noindent
\emph{(iii) Equivalence ($\Rightarrow$): Any solution of~\eqref{ICC-1} can be extended to satisfy~\eqref{form-b-icc-equ}.}
\\
Suppose $(\gamma_j,\phi_j,q_j)$ satisfies~\eqref{ICC-1}, i.e.,
\[
\tilde{\mathbb P}_{\xi_j\mid\gamma_j,\phi_j}
(\xi_j\le q_j)
\ge\alpha_j.
\]
Since $\xi_j$ has finite support, its distorted CDF is a step function.
Therefore, there exists at least one realization not exceeding $q_j$, and if
$\omega_j^{k'}$ denotes the largest such realization, then:
\[
\tilde{\mathbb P}_{\xi_j\mid\gamma_j,\phi_j} (\xi_j\le q_j) = \Ftil_{\xi_j\mid\gamma_j,\phi_j} (\omega_j^{k'}) \ .
\]
Hence, we obtain:
\[
\Ftil_{\xi_j\mid\gamma_j,\phi_j}
(\omega_j^{k'})
\ge\alpha_j,
\]
which means that $\omega_j^{k'}$ is $p$-sufficient under $(\gamma_j,\phi_j)$.
\\
From Definition~\ref{def-cand-cut}, every realization that is $p$-sufficient
for some feasible decision belongs to $\tilde{C}_j$.
In particular, we have $\omega_j^{k'}\in\tilde{C}_j$. Thus, there exists
$g'\in\{1,\dots,n_j\}$,  such that $\omega_j^{k'}=\tilde{c}^{g'}_j$.
\\
Define:
\[
\tilde{z}^{g}_j= \begin{cases}
1, & g\le g'.\\
0, & g>g'.
\end{cases}
\]
By construction, $\tilde{\boldsymbol z}_j$ is binary, has the required
prefix structure, and contains at least one active component. Therefore,
constraints~\eqref{b-order}, \eqref{z-sum}, and~\eqref{b_all} are satisfied,
with $g^\star=g'$.

It remains to verify~\eqref{b-cdf} and~\eqref{b-condition}.
For every $g\le g'$, the ordering of the candidate cutpoints gives
$\tilde{c}^{g}_j\ge\tilde{c}^{g'}_j=\omega_j^{k'}$. Hence, by monotonicity of
the distorted CDF, we have:
\[
\Ftil_{\xi_j\mid\gamma_j,\phi_j}(\tilde{c}^{g}_j) \ge \Ftil_{\xi_j\mid\gamma_j,\phi_j}(\tilde{c}^{g'}_j) \ge\alpha_j.
\]
Since $\tilde z_j^g=1$ for $g\le g'$, constraint~\eqref{b-cdf} holds for
these indices. For $g>g'$, $\tilde z_j^g=0$, so the right-hand side of
\eqref{b-cdf} is zero and the constraint holds automatically.

Finally, by~\eqref{eq-telescope}, constraint~\eqref{b-condition} reduces to
\[
q_j\ge\tilde{c}^{g'}_j=\omega_j^{k'},
\]
which holds by the definition of $\omega_j^{k'}$.
Therefore,
$(\gamma_j,\phi_j,q_j,\tilde{\boldsymbol z}_j)$ satisfies
\eqref{form-b-icc-equ}.

\medskip
The two implications establish the equivalence for node $j$. Since $j$ was
arbitrary, the equivalence holds for all nodes, which completes the proof.
\end{proof}

%%%%%%%%%%%%%%%%%%%%%%%%%%%%%%%%%%%%%%%%%%%%%%%%%%%%%%%%%%%%%%
%%%%%%%%%%%%%%%%%%%%%%%%%%%%%%%%%%%%%%%%%%%%%%%%%%%%%%%%%%%%%%
\subsection{Linearization of the Individual Reformulation and Model B-DDI} \label{pf-coro1}

Constraint~\eqref{b-cdf} in Theorem~\ref{thm-b-did} is nonconvex, because the distorted cumulative distribution function $\Ftil_{\xi_j\mid\gamma_j,\phi_j}$ sums the distorted probabilities $\tilde{p}^{k}_j$ over all scenarios $\omega^{k}_j\le\tilde{c}^{g}_j$, and each probability mass $\tilde{p}^{k}_j$ involves the bilinear term $\gamma_j\phi_j$ through the coupling function (Definition~\ref{def1}). The following lemma removes this nonconvexity by replacing~\eqref{b-cdf} with an equivalent system of mixed-integer linear inequalities.

\begin{lemma} \label{coro1}
The nonconvex constraint~\eqref{b-cdf} is equivalent to the following set of mixed-integer linear inequalities
\begin{subequations} \label{form-lemma3}
\begin{align}
& \Ftil^{\,\tau^{n}_j}_j(\tilde{c}^{g}_j) \ge \alpha_j\tilde{z}^{g}_j
  && g\in\{1,\dots,n_j\},\ j\in I \label{b-cum}\\
& \phi_j=\sum_{n=0}^{\phi_j^{\max}} n\,\epsilon^{n}_j
  && j\in I \label{b-phi-bin}\\
& \sum_{n=0}^{\phi_j^{\max}}\epsilon^{n}_j=1
  && j\in I \label{b-phi-sum}\\
& \epsilon^{n}_j\in\{0,1\}
  && j\in I,\ n=0,\dots,\phi_j^{\max} \label{b-eps-bin}\\
& (\tau^{n}_j,\gamma_j,\epsilon^{n}_j)\in \mathcal{M}^{\tau}_{\gamma\epsilon}
  && j\in I,\ n=0,\dots,\phi_j^{\max} \label{b-mc-tau}
\end{align}
\end{subequations}
where $\mathcal{M}^{\tau}_{\gamma\epsilon}$ is the McCormick set enforcing $\tau^{n}_j:=\gamma_j\epsilon^{n}_j$ and $\Ftil^{\,\tau^{n}_j}_j$ denotes the distorted cumulative distribution function in which each bilinear product $\gamma_j\phi_j$ has been replaced by the linear expression $\sum_{n=0}^{\phi_j^{\max}} n\,\tau^{n}_j$.
\end{lemma}
\begin{proof}
The nonconvexity of~\eqref{b-cdf} arises solely from the product $\gamma_j\phi_j$, which appears in each distorted probability mass $\tilde{p}^{k}_j$ of the cumulative distribution function (see Definition~\ref{def1}). We linearize this product in two steps. First, we write the bounded integer variable $\phi_j$ as a weighted sum of binary variables, which turns $\gamma_j\phi_j$ into a weighted sum of products $\gamma_j\epsilon^{n}_j$. Second, since each such product involves one continuous and one binary variable, we linearize it exactly with the McCormick inequalities (see  Definition~\ref{def-mccormick}).
\\
\emph{Step 1 (binarization of $\phi_j$).} The variable $\phi_j$ is integer and bounded, taking values in $\{0,1,\dots,\phi_j^{\max}\}$ (see~\eqref{dd-types}). It therefore admits the exact binary representation~\eqref{b-phi-bin}--\eqref{b-eps-bin}: constraint \eqref{b-phi-sum} selects exactly one index $n$ with $\epsilon^{n}_j=1$, and \eqref{b-phi-bin} then sets $\phi_j=n$. Substituting~\eqref{b-phi-bin} into the product, each occurrence of $\gamma_j\phi_j$ in the distorted masses becomes: 
\[
\gamma_j\phi_j=\gamma_j\sum_{n=0}^{\phi_j^{\max}} n\,\epsilon^{n}_j
=\sum_{n=0}^{\phi_j^{\max}} n\,\gamma_j\epsilon^{n}_j \ 
\]
\emph{Step 2 (McCormick linearization).} For each $n$, introduce the auxiliary variable $\tau^{n}_j=\gamma_j\epsilon^{n}_j$, the product of the bounded continuous variable $\gamma_j\in[0,1]$ and the binary variable $\epsilon^{n}_j$. This product is enforced
exactly by the McCormick constraints $(\tau^{n}_j,\gamma_j,\epsilon^{n}_j)\in
\mathcal{M}^{\tau}_{\gamma\epsilon}$ (Definition~\ref{def-mccormick}). 
Replacing every $\gamma_j\phi_j$ by $\sum_{n=0}^{\phi_j^{\max}} n\,\tau^{n}_j$ turns each distorted mass
$\tilde{p}^{k}_j$, and hence the cumulative distribution function
$\Ftil_{\xi_j\mid\gamma_j,\phi_j}(\tilde{c}^{g}_j)$, into a linear expression \eqref{b-cum}.

Given that both transformations are exact, the binary
representation~\eqref{b-phi-bin}--\eqref{b-eps-bin} reproduces $\phi_j$ exactly and the
McCormick set $\mathcal{M}^{\tau}_{\gamma\epsilon}$ reproduces each product
$\gamma_j\epsilon^{n}_j$ exactly. As a result, the linear system~\eqref{form-lemma3} is equivalent to~\eqref{b-cdf}.
\end{proof}

%%%%%%%%%%%%%%%%%%%%%%%%%%%%%%%%%%%%%%%%%%%%%%%%%%%%%%%%%%%%%%%%%%%%%%%%%%%%%%%
\subsection{Bound on the Subnetwork Deployment Variable} \label{pf-lem-enum}

The following lemma shows that the subnetwork deployment variable $\bar\phi_S$ in~\eqref{AUX_phi_S} is an integer variable bounded from above by $\bar\phi_S^{\max}:=|S|\,\phi_j^{\max}$, where $\phi_j^{\max}=w_u|M|+(w_r-w_u)\hat{b}$. This bound is used in two places. 
First, since $\pi_S=\bar\gamma_S\bar\phi_S$ by~\eqref{eq-pi-S} and $\bar\gamma_S\in[0,1]$, it implies $0\leq\pi_S\leq\pi_S^{\max}:=\bar\phi_S^{\max}$. 
This interval is used to identify the candidate cutpoints in Section~\ref{bool-prelim} and to set the big-$M$ coefficients in Section~\ref{subsec-reform}. 
Second, since $\bar\phi_S$ takes values in the finite set $\{0,1,\ldots,\bar\phi_S^{\max}\}$, it can be represented with $\bar\phi_S^{\max}+1$ binary variables, which allows the product $\bar\gamma_S\bar\phi_S$ to be linearized exactly in Section~\ref{subsec-reform}.

\begin{lemma}\label{lem-enum}
Suppose that $w_r,w_u\in\mathbb{Z}_+$ with $w_r>w_u$.
For each subnetwork $S\in\mathbb{S}$, the deployment variable $\bar{\phi}_S$ is a nonnegative integer variable bounded as follows: 
\begin{equation}\label{eq-phiS-bound}
0 \leq \bar{\phi}_S \leq \bar\phi_S^{\max} \ .
\end{equation}
\end{lemma}

\begin{proof}
By \eqref{AUX_phi_S}, we have:
\[
\bar{\phi}_S = \sum_{j\in S}\sum_{m\in M}
\left(w_r\beta_{mjr}+w_u\beta_{mju} \right).
\]
Since $w_r,w_u\in\mathbb{Z}_+$ and $\beta_{mjr},\beta_{mju}\in\{0,1\}$, $\bar{\phi}_S$ is a nonnegative integer. Next, fix a node $j\in S$ and consider its contribution
$\phi_j=\sum_{m\in M}\left(w_r\beta_{mjr}+w_u\beta_{mju}\right)$ to $\bar{\phi}_S$ (see~\eqref{AUX2}). By~\eqref{beta_rx} and~\eqref{beta_ux}, $\beta_{mjr}\leq x_m$ and $\beta_{mju}\leq 1-x_m$ for each MPS $m\in M$. Hence MPS $m$ contributes at most $w_r$ to $\phi_j$ if it is prepositioned at a rural depot ($x_m=1$) and at most $w_u$ otherwise ($x_m=0$). Summing over $m\in M$ and using $w_r>w_u$ and~\eqref{eq1}, we obtain:
\[
\phi_j
\leq \sum_{m\in M}\left(w_r x_m+w_u(1-x_m)\right)
= w_u|M|+(w_r-w_u)\sum_{m\in M}x_m
\leq w_u|M|+(w_r-w_u)\hat{b} = \phi_j^{\max} \ .
\]
Finally, summing this inequality over all $j\in S$ yields
\[
\bar{\phi}_S \leq |S|\phi_j^{\max} = \bar\phi_S^{\max} \ ,
\]
which is the result we set out to prove.
\end{proof}

%%%%%%%%%%%%%%%%%%%%%%%%%%%%%%%%%%%%%%%%%%%%%%%%%%%%%
\subsection{Proof of Theorem \ref{the-ddjcc}} \label{pf-the-ddjcc}

\begin{proof}
Both~\eqref{constr-c-jcc} and~\eqref{b-j-indicator} are imposed separately for each subnetwork, and the variables $\pi_S$, $\mu^{jg}_S$, and $s^k_S$ are specific to $S$. It therefore suffices to fix $S\in\mathbb S$. Write $\bar{\boldsymbol q}_S=(q_j)_{j\in S}$ and $\pi_S=\bar\gamma_S\bphi_S$, as required by~\eqref{constr_pi_def}. 
Using~\eqref{eq-affine-cdf}, we rewrite constraint~\eqref{constr-c-jcc} as:
\[
\Fbar_{\pi_S}(\bar{\boldsymbol q}_S)\geq\bar\alpha_S \ .
\]
We must show that $(\bar\gamma_S,\bphi_S,\bar{\boldsymbol q}_S)$ satisfies this inequality if and only if there exist binary variables $\mu^{jg}_S$ and $s^k_S$ such that~\eqref{b-j-indicator} holds.

\medskip
\noindent\textit{Outline.}
The two conditions cannot be compared directly: \eqref{constr-c-jcc} evaluates the distorted cumulative distribution function at the arbitrary point $\bar{\boldsymbol q}_S$, whereas~\eqref{b-j-indicator} refers only to the finitely many recombinations in $\mathcal H_S$. We therefore connect them through the intermediate condition:
\begin{equation}\tag{Q}\label{eq:pf-ddjcc-Q}
\exists \hat{\boldsymbol c}\in\mathcal H_S, \text{ such that }
\hat{\boldsymbol c}\leq\bar{\boldsymbol q}_S
\text{ and }
\Fbar_{\pi_S}(\hat{\boldsymbol c})\geq\bar\alpha_S \ . 
\end{equation}
That is, some candidate recombination lies below $\bar{\boldsymbol q}_S$ and is $p$-sufficient at $\pi_S$. The proof has three steps. 
Step~1 shows that~\eqref{constr-c-jcc} holds if and only if (Q) holds; this step involves only the distorted distribution, not the constraints, and shows that the chance constraint can be checked on the finite set $\mathcal H_S$. Step~2 shows that every solution of~\eqref{b-j-indicator} satisfies (Q); combined with Step~1, the reformulation admits no solution that violates~\eqref{constr-c-jcc}. Step~3 shows that (Q) can always be extended to a solution of~\eqref{b-j-indicator}; combined with Step~1, the reformulation excludes no solution of~\eqref{constr-c-jcc}. Together, these steps give \eqref{b-j-indicator} $\Rightarrow$ (Q) $\Rightarrow$ \eqref{constr-c-jcc} and \eqref{constr-c-jcc} $\Rightarrow$ (Q) $\Rightarrow$ \eqref{b-j-indicator}, which is the claimed equivalence.

\medskip
\noindent\textit{Preliminaries.}
Before the three steps, we recall the following facts. 
First, from Lemma~\ref{lem-enum} and $\bar\gamma_S\in[0,1]$, we have $\pi_S\in[0,\pi_S^{\max}]$. 
Second, by Proposition~\ref{prop2}(i), the distorted probabilities are nonnegative and sum to one, so $\Fbar_{\pi_S}$ is a cumulative distribution function and is nondecreasing in the componentwise order. 
Third, if $\mu_S$ satisfies~\eqref{constr_mu_sum} and~\eqref{constr_bin}, then for each $j\in S$ exactly one index $g_j$ has $\mu^{jg_j}_S=1$. Hence $\mu_S$ selects the recombination $\hat{\boldsymbol c}=(\bar c^{\,jg_j}_S)_{j\in S}\in\mathcal H_S$, and, conversely, every recombination in $\mathcal H_S$ is selected by exactly one such $\mu_S$. For the selected recombination $\sum_{g}\bar c^{\,jg}_S\mu^{jg}_S=\hat c_j$ and, by~\eqref{eq-binarize-S}, we get:
\begin{equation}\label{eq:pf-ddjcc-count}
\sum_{j\in S}\sum_{g=1}^{n_{Sj}}\bar\beta^{jkg}_S\mu^{jg}_S
=\big|\{j\in S:\ \hat c_j\leq\bar c^{\,k}_j\}\big|,
\quad \bar{\boldsymbol c}^{\,k}\in\mathcal H_S \ .
\end{equation}
The right-hand side counts the nodes at which $\hat{\boldsymbol c}$ does not exceed $\bar{\boldsymbol c}^{\,k}$ and is equal to $|S|$ if and only if $\hat{\boldsymbol c}\leq\bar{\boldsymbol c}^{\,k}$.

\medskip
\noindent\textit{Step 1: \eqref{constr-c-jcc} holds if and only if (Q) holds.}
Suppose first that $\hat{\boldsymbol c}$ satisfies (Q). Since $\Fbar_{\pi_S}$ is nondecreasing, $\Fbar_{\pi_S}(\bar{\boldsymbol q}_S)\geq\Fbar_{\pi_S}(\hat{\boldsymbol c})\geq\bar\alpha_S$, which is~\eqref{constr-c-jcc}.

Conversely, suppose $\Fbar_{\pi_S}(\bar{\boldsymbol q}_S)\geq\bar\alpha_S$. We construct $\hat{\boldsymbol c}$ by rounding each $q_j$ down to the nearest realization of $\xi_j$. For each $j\in S$, $\Fbar_{j\mid\pi_S}(q_j)\geq\Fbar_{\pi_S}(\bar{\boldsymbol q}_S)\geq\bar\alpha_S>0$, so some realization of $\xi_j$ does not exceed $q_j$, and we can define: 
\[
\hat c_j=\max\bigl\{\omega^k_j\in\Omega_j:\ \omega^k_j\leq q_j\bigr\},\qquad j\in S.
\]
By construction, $\hat{\boldsymbol c}\leq\bar{\boldsymbol q}_S$. To see that $\hat{\boldsymbol c}\in\mathcal H_S$, note that $\xi_j$ has no probability mass in $(\hat c_j,q_j]$, so $\Fbar_{j\mid\pi_S}(\hat c_j)=\Fbar_{j\mid\pi_S}(q_j)\geq\bar\alpha_S$. Since $\pi_S\in[0,\pi_S^{\max}]$, taking $\pi=\pi_S$ in~\eqref{eq-cand-cut-S} gives $\hat c_j\in\bar C_{Sj}$ for every $j\in S$, and hence $\hat{\boldsymbol c}\in\mathcal H_S$ by~\eqref{eq-recomb-S}. Finally, to see that $\hat{\boldsymbol c}$ is $p$-sufficient, note that every scenario with $\bar{\boldsymbol\omega}^k_S\leq\bar{\boldsymbol q}_S$ also satisfies $\bar{\boldsymbol\omega}^k_S\leq\hat{\boldsymbol c}$, because $\hat c_j$ is the largest realization of $\xi_j$ not exceeding $q_j$. The events $\{\bar{\boldsymbol\xi}_S\leq\hat{\boldsymbol c}\}$ and $\{\bar{\boldsymbol\xi}_S\leq\bar{\boldsymbol q}_S\}$ therefore coincide, and $\Fbar_{\pi_S}(\hat{\boldsymbol c})=\Fbar_{\pi_S}(\bar{\boldsymbol q}_S)\geq\bar\alpha_S$. Thus $\hat{\boldsymbol c}$ satisfies (Q).

\medskip
Step~1 reduces the theorem to showing that~\eqref{b-j-indicator} has a solution if and only if (Q) holds. Steps~2 and~3 prove the two directions of this statement.

\medskip
\noindent\textit{Step 2: Every solution of~\eqref{b-j-indicator} satisfies (Q).}
Let $(\pi_S,\mu_S,s_S)$ satisfy~\eqref{b-j-indicator}, and let $\hat{\boldsymbol c}\in\mathcal H_S$ be the recombination selected by $\mu_S$. We show that $\hat{\boldsymbol c}$ satisfies both requirements of (Q). Since $\sum_{g}\bar c^{\,jg}_S\mu^{jg}_S=\hat c_j$, constraint~\eqref{constr_suff} reads $q_j\geq\hat c_j$ for every $j\in S$, that is, $\hat{\boldsymbol c}\leq\bar{\boldsymbol q}_S$. To show that $\hat{\boldsymbol c}$ is $p$-sufficient at $\pi_S$, let $k_0$ be its index in $\mathcal H_S$, so that $\bar{\boldsymbol c}^{\,k_0}=\hat{\boldsymbol c}$. Since $\hat{\boldsymbol c}\leq\bar{\boldsymbol c}^{\,k_0}$ trivially, \eqref{eq:pf-ddjcc-count} shows that the left-hand side of~\eqref{constr_insuff} for $k=k_0$ equals $|S|$. Constraint~\eqref{constr_insuff} then gives $|S|\leq|S|-1+s^{k_0}_S$, so $s^{k_0}_S=1$. With $s^{k_0}_S=1$, constraint~\eqref{constr_indicator} for $k=k_0$ reads $a^{k_0}_S\pi_S\geq b^{k_0}_S$, which, by~\eqref{eq-affine-data} and~\eqref{eq-suff-affine}, is exactly $\Fbar_{\pi_S}(\hat{\boldsymbol c})\geq\bar\alpha_S$.

\medskip
Step~2 shows that the constraints force the selected recombination to satisfy (Q). Step~3 proves the converse: any recombination satisfying (Q) can be selected by a feasible solution of~\eqref{b-j-indicator}.

\medskip
\noindent\textit{Step 3: If (Q) holds, then~\eqref{b-j-indicator} has a solution.}
Let $\hat{\boldsymbol c}$ satisfy (Q). Let $\mu_S$ select $\hat{\boldsymbol c}$, and set $s^k_S=1$ if $\bar{\boldsymbol c}^{\,k}$ is $p$-sufficient at $\pi_S$ and $s^k_S=0$ otherwise. We verify the constraints in~\eqref{b-j-indicator} in turn. Constraints~\eqref{constr_mu_sum}, \eqref{constr_pi_def}, and~\eqref{constr_bin} hold by construction, and~\eqref{constr_suff} holds because $\hat{\boldsymbol c}\leq\bar{\boldsymbol q}_S$.

Consider next constraint~\eqref{constr_indicator}. If $s^k_S=1$, it reads $a^k_S\pi_S\geq b^k_S$, which holds because $\bar{\boldsymbol c}^{\,k}$ is $p$-sufficient at $\pi_S$. If $s^k_S=0$, it holds because, due to~\eqref{eq-affine-data} and $\pi_S\in[0,\pi_S^{\max}]$, we have:
\[
a^k_S\pi_S\geq-|a^k_S|\pi_S^{\max}\geq b^k_S-|b^k_S|-|a^k_S|\pi_S^{\max}=b^k_S-M^k_S \ .
\]
Finally, consider constraint~\eqref{constr_insuff}. If $s^k_S=1$, it holds because, due to~\eqref{eq:pf-ddjcc-count}, its left-hand side is at most $|S|$. If $s^k_S=0$, then $\bar{\boldsymbol c}^{\,k}$ is $p$-insufficient at $\pi_S$, and therefore $\hat{\boldsymbol c}\not\leq\bar{\boldsymbol c}^{\,k}$; otherwise, monotonicity of $\Fbar_{\pi_S}$ would give $\Fbar_{\pi_S}(\bar{\boldsymbol c}^{\,k})\geq\Fbar_{\pi_S}(\hat{\boldsymbol c})\geq\bar\alpha_S$. By~\eqref{eq:pf-ddjcc-count}, the left-hand side of~\eqref{constr_insuff} is then at most $|S|-1$.

All constraints of~\eqref{b-j-indicator} are satisfied, which completes Step~3 and the proof.
\end{proof}

%%%%%%%%%%%%%%%%%%%%%%%%%%%%%%%%%%%%%%%%%%%%%%%%%%%%%

\subsection{Linearization of $\pi_S$ and Model B-DDJ} \label{pf-lem-pi-linearization}

Constraint~\eqref{constr_pi_def} in Theorem~\ref{the-ddjcc} contains the product of the bounded continuous variable $\bar\gamma_S$ and the bounded integer variable $\bar\phi_S$. The following lemma linearizes this product.

\begin{lemma}\label{lem-pi-linearization}
The nonlinear constraint~\eqref{constr_pi_def} is equivalent to the projection onto $(\pi_S,\bar\gamma_S,\bphi_S)$ of the following mixed-integer linear set:
\begin{subequations}\label{r-b-linear}
\begin{align}
&\bphi_S=\sum_{n=0}^{\bar\phi_S^{\max}} n\,\bar\epsilon^{\,n}_S
&& S\in\mathbb{S}
\label{phi_bi_1}\\[2pt]
&\sum_{n=0}^{\bar\phi_S^{\max}} \bar\epsilon^{\,n}_S=1
&& S\in\mathbb{S}
\label{phi_bi_2}\\[2pt]
&\pi_S=\sum_{n=0}^{\bar\phi_S^{\max}} n\,\lambda^n_S
&& S\in\mathbb{S}
\label{phi_bi_3}\\[2pt]
&(\lambda^n_S,\bar\epsilon^{\,n}_S,\bar\gamma_S)
\in\mathcal{M}^{\lambda}_{\bar\epsilon\bar\gamma}
&& S\in\mathbb{S},\quad n=0,\ldots,\bar\phi_S^{\max}
\label{lambda_mc}\\[2pt]
&\lambda^n_S\in[0,1],\quad
\bar\epsilon^{\,n}_S\in\{0,1\}
&& S\in\mathbb{S},\quad n=0,\ldots,\bar\phi_S^{\max},
\label{eps_bin}
\end{align}
\end{subequations}
where $\mathcal{M}^{\lambda}_{\bar\epsilon\bar\gamma}$ is the McCormick set enforcing $\lambda^n_S=\bar\gamma_S\bar\epsilon^{\,n}_S$.
\end{lemma}

\begin{proof}
Constraint~\eqref{constr_pi_def} contains the product
$\bar\gamma_S\bphi_S$ of the bounded continuous variable
$\bar\gamma_S\in[0,1]$ and the bounded integer variable $\bphi_S$.
We linearize this product in two steps.
\\
\emph{Step 1 (binarization of $\bphi_S$).}
From Lemma~\ref{lem-enum}, we know that 
$\bphi_S\in\{0,1,\ldots,\bar\phi_S^{\max}\}$.
Constraints~\eqref{phi_bi_1}--\eqref{phi_bi_2} therefore provide an exact binary representation of $\bphi_S$:
constraint~\eqref{phi_bi_2} selects exactly one index $n$ for which $\bar\epsilon^{\,n}_S=1$, and constraint~\eqref{phi_bi_1} then sets
$\bphi_S=n$. Hence, we have:
\[
\bar\gamma_S\bphi_S
=
\bar\gamma_S
\sum_{n=0}^{\bar\phi_S^{\max}}n\,\bar\epsilon^{\,n}_S
=
\sum_{n=0}^{\bar\phi_S^{\max}}
n\,\bar\gamma_S\bar\epsilon^{\,n}_S \ .
\]
\\
\emph{Step 2 (McCormick linearization).}
For each $n=0,\ldots,\bar\phi_S^{\max}$, introduce:
\[
\lambda^n_S = \bar\gamma_S\bar\epsilon^{\,n}_S \ .
\]
Since $\bar\gamma_S\in[0,1]$ and
$\bar\epsilon^{\,n}_S\in\{0,1\}$, this product is represented exactly
by the McCormick constraints~\eqref{lambda_mc} (Definition~\ref{def-mccormick}). Substituting these variables into \eqref{constr_pi_def} yields \eqref{phi_bi_3}.
\\
Both transformations are exact. Therefore, the projection of
\eqref{r-b-linear} onto
$(\pi_S,\bar\gamma_S,\bphi_S)$ coincides with the set defined by
\eqref{constr_pi_def}.
\end{proof}

\section{Supplementary Figures} \label{ec-figs}

This section collects figures that support the main text.

%%%%%%%%%%%%%%%%%%%%%%%%%%%%%%%%%%%%%%%%%%%%%%%%%%%%%
\subsection{Illustration of Subnetworks}

\begin{figure}[!ht]
    \centering
    \includegraphics[height=5cm, width=8cm]{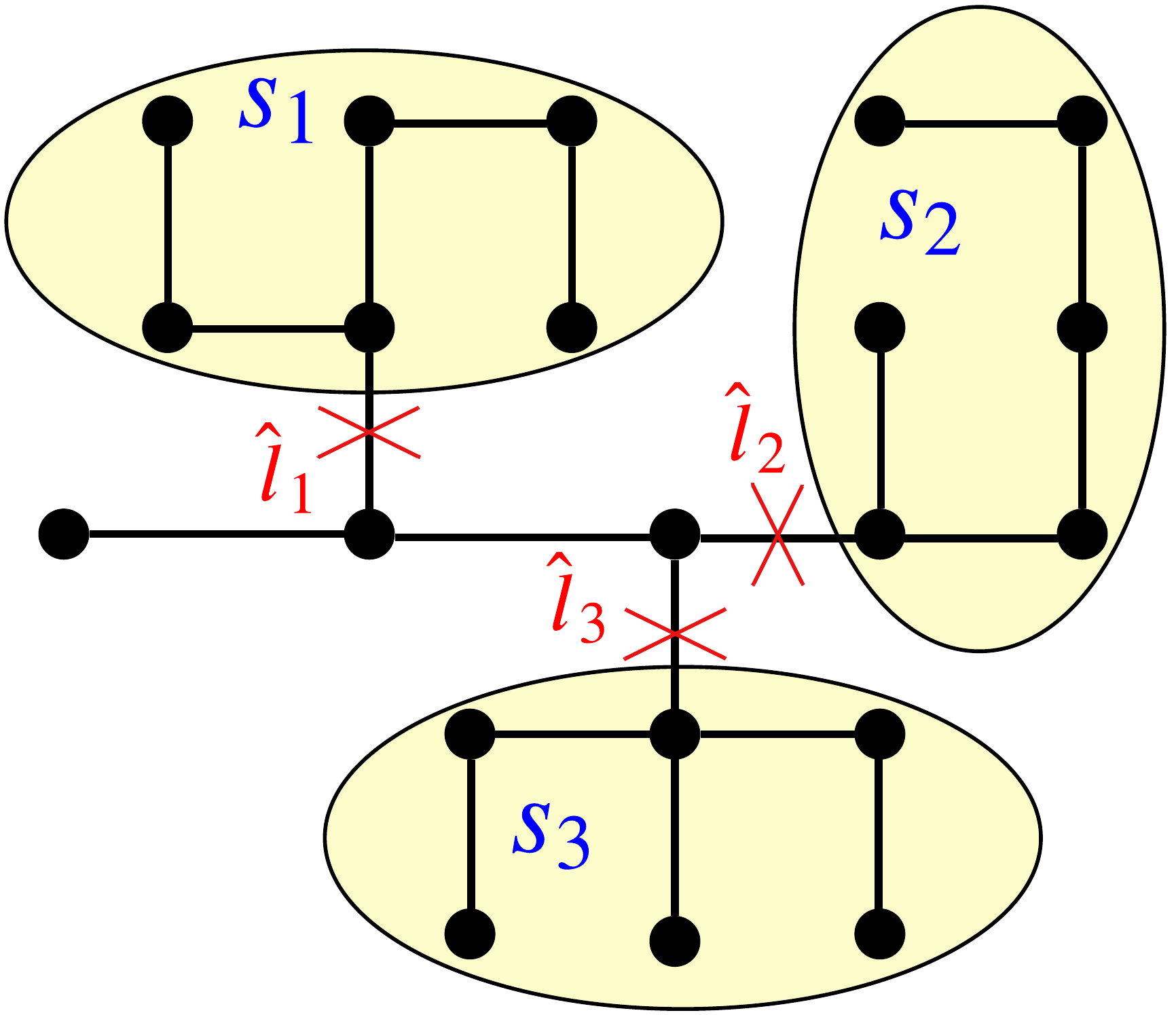}
    \caption{Simplified power distribution system partitioned into three subnetworks}
    \label{fig:simple}
\end{figure}

Figure~\ref{fig:simple} illustrates the subnetwork concept of Section~\ref{sec-subnetworks}: a power distribution system is partitioned into three isolated subnetworks $S_1$, $S_2$, and $S_3$ after several vulnerable power lines fail.

\vspace{-0.12in}

%%%%%%%%%%%%%%%%%%%%%%%%%%%%%%%%%%%%%%%%%%%%%%%%%%%%
\subsection{IEEE 33-Node Test System}

\begin{figure}[!ht]
\centering
\includegraphics[height=6.2cm, width=10.5cm]{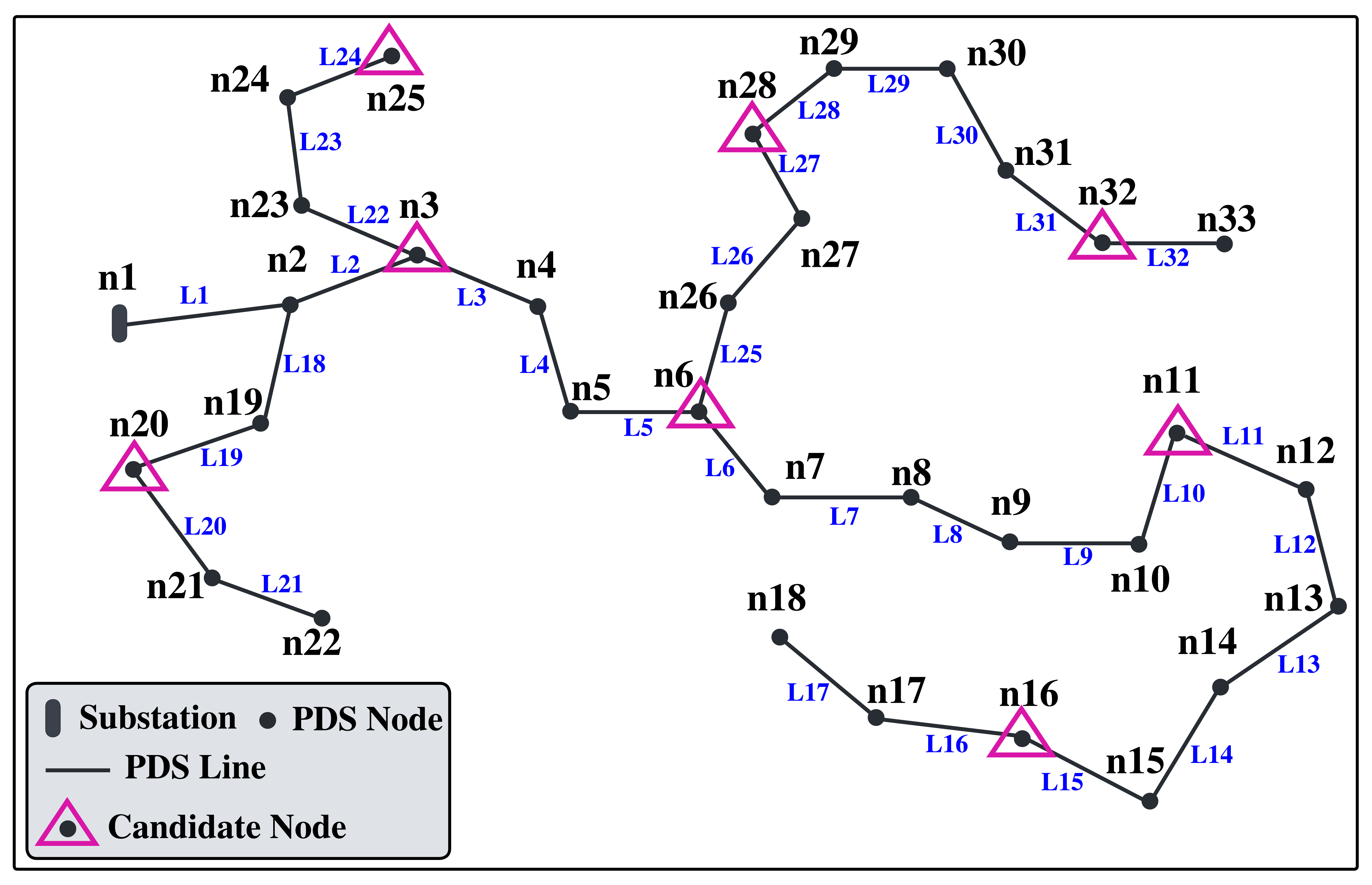}
\caption{IEEE 33-Node Test System}\label{fig:IEEE_33node}
\end{figure}

Figure~\ref{fig:IEEE_33node} shows the IEEE 33-node test system used in Section~\ref{sec-model-comp}.

\vspace{-0.12in}

%%%%%%%%%%%%%%%%%%%%%%%%%%%%%%%%%%%%%%%%%%%%%%%%
%%%%%%%%%%%%%%%%%%%%%%%%%%%%%%%%%%%%%%%%%%%%%%%%
\section{Scenario Generation} \label{ec-scen}

The disaster scenarios used in Section~\ref{sec-model-comp} are generated by Algorithm~\ref{alg:scenario}. Each scenario specifies the operational status of every vulnerable power line after a disaster, from which the resulting energy-not-served (ENS) at each node is computed.

Specifically, the binary random variable $\bar{\eta}_{lk}$, $l \in \hat{L}$, indicates whether vulnerable power line $l$ is operational under scenario $k$: $\bar{\eta}_{lk}=1$ if the line remains connected (i.e., operational) and $\bar{\eta}_{lk}=0$ otherwise. The variable $\bar{\eta}_{lk}$ is sampled from a Bernoulli distribution with failure probability $p_l$. Consequently, the realized capacity of line $l$ under scenario $k$ is given by
$\hat{\eta}_{lk}=F_l^{\rho}\bar{\eta}_{lk}$.
Power lines that are not considered vulnerable (i.e., $l \in L\setminus\hat{L}$) are assumed to remain connected in every scenario, that is, $\bar{\eta}_{lk}=1$. This scenario-generation procedure is described in lines 5--13 of Algorithm~\ref{alg:scenario}.

\floatname{algorithm}{Algorithm}
\begin{algorithm}[H]
	\small{
		\caption{: \textcolor{black}{Generation of Representative Disaster Scenarios} } \label{alg:scenario}
        \color{black}
		\begin{algorithmic}[1]
		\State Set $K$.
		\ForAll{$k \in K$}
		  \ForAll{$j \in {I}$}
              \State Initialize $\omega_{j}^{k}=0 $.
                \ForAll{$l \in \textbf{L}$}
                   \State Initialize $\bar{\eta}_{lk}^{} = 0$.
                   \If{$l \in \hat{\textbf{L}}$}
                       \State $\bar{\eta}_{lk}^{} \sim Bernoulli(1-p_l)$.
                    \ElsIf{$l \in {L} \setminus \hat{{L}}$}
                       \State $\bar{\eta}_{lk}^{} = 1$.
                    \EndIf
                    \State $\hat{\eta}_{lk}^{\rho} = F^{\rho}_l \cdot \bar{\eta}_{lk}^{}$
                \EndFor
                \State Initialize $OutageIndex = 0$
                \If{$\sum_{l \in \bar{L}(j)} \bar{\eta}_{lk} < |{L}(j)|$}
                    \State $OutageIndex = 1$.
                \ElsIf{$\sum_{l \in \bar{L}(j)} \bar{\eta}_{lk} = |{L}(j)| $}
                    \State $OutageIndex = 0$.
                \EndIf
              % \State $\zeta_{i}^{k} = \Phi_{i} \cdot $.
              \State $\omega_{j}^{k} = OutageIndex \cdot D_j \cdot d_j $.
            \EndFor
		\EndFor
	\end{algorithmic}}
\end{algorithm}

Once the line failure states have been generated, node $j$ experiences an outage whenever at least one of its upstream power lines fails, as determined in lines 14--19 of Algorithm~\ref{alg:scenario}. Let $\mathbf{L}(j)$ denote the set of upstream power lines associated with node $j$. The corresponding energy not served (ENS) is computed as the product of the \textit{OutageIndex}, the power outage magnitude $D_j$, and the outage duration $d_j$, yielding the scenario value $\omega_j^k$ in line 20 of Algorithm~\ref{alg:scenario}.

\section{Scenario-Based Reformulation Approach} \label{sec-sce-frame}

This section presents the scenario-based reformulations \textbf{S-DDI} and \textbf{S-DDJ} that serve as benchmark models in Section \ref{sect-com$p$-effi}.
In general, the scenario-based approach introduces one binary variable for each realization of the random variables and enforces the chance constraint by requiring the total probability of the feasible scenarios to be at least equal to the prescribed reliability level.

The appendix is organized as follows. Section~\ref{r-did-jcc} presents the reformulation of the decision-independent joint chance constraint \eqref{JCC-2}, which is common to both \textbf{DD$p$-I} and \textbf{DD$p$-J}. Section~\ref{r-dd-icc} develops the reformulation of the decision-dependent individual chance constraint \eqref{ICC-1} in \textbf{DD$p$-I}. Finally, Section~\ref{r-dd-jcc} presents the reformulation of the decision-dependent joint chance constraint \eqref{constr-c-jcc} in \textbf{DD$p$-J}.

%%%%%%%%%%%%%%%%%%%%%%%%%%%%%%%%%%%%%%%%%%%%%%%%%%%%%%%%%%%%%%%%%%%%%%%%%%
\subsection{Scenario Reformulation of Decision-Independent Joint Chance Constraint} \label{r-did-jcc}
\vspace{-0.05in}
Using the matrix form \eqref{idept-m} of the decision-independent joint chance constraint \eqref{JCC-2} established in Lemma~\ref{matrix}, we derive its deterministic
equivalent. \\
Let $\hat\Omega_{\boldsymbol \eta}$ be the sample space of the random vector
$\boldsymbol \eta$, let $\hat {\boldsymbol \eta}^k \in \hat\Omega_{\boldsymbol \eta}$ denote its $k$-th scenario with index set $\hat K$, let $p_{\boldsymbol  \eta}(\hat {\boldsymbol \eta}^k)$ be the (decision-independent)
probability of $\hat {\boldsymbol \eta}^k$, and let $\mathbf{1}$ be the vector of all ones.
The chance constraint \eqref{idept-m} is then equivalent to the mixed-integer linear set
\begin{subequations} \label{milp-did-cc}
\begin{align}
& \boldsymbol T \boldsymbol f + \hat M\,(1 - \hat z^k)\,\mathbf{1} \ge \hat {\boldsymbol \eta}^k 
    && \forall k \in \hat K \label{milp-did-cc-bigm}\\
& \sum_{k \in \hat K} p_{\boldsymbol \eta}(\hat {\boldsymbol \eta}^k)\,\hat z^k \ge \hat{\alpha}^L 
    && \label{milp-did-cc-knap}\\
& \hat z^k \in \{0,1\} 
    && \forall k \in \hat K \label{milp-did-cc-zero}
\end{align}
\end{subequations}
where $\hat M$ is a big-$M$ constant. The binary variable $\hat z^k$ indicates
whether the event ${\boldsymbol T \boldsymbol f} \ge \hat {\boldsymbol \eta}^k$ holds under scenario $\hat {\boldsymbol \eta}^k$: constraint
\eqref{milp-did-cc-bigm} is always feasible when $\hat z^k = 0$, since $\hat M$ is chosen
large enough that ${\boldsymbol T \boldsymbol f} + \hat M\mathbf{1} \ge \hat {\boldsymbol \eta}^k$ always holds, and forces
$\boldsymbol T \boldsymbol f \ge \hat {\boldsymbol \eta}^k$ when $\hat z^k = 1$. Constraint (\ref{milp-did-cc-knap}) then
requires that the scenarios satisfied by $f$ (those with $\hat z^k = 1$) carry a total probability of at least $\hat{\alpha}^L$, which is precisely the reliability requirement of \eqref{idept-m}.

%%%%%%%%%%%%%%%%%%%%%%%%%%%%%%%%%%%%%%%%%%%%%%%%%%%%%%%%%%%%%%%%%%
\subsection{Scenario Reformulation of Decision-Dependent Individual Chance Constraint}
\label{r-dd-icc}

We now reformulate the decision-dependent individual chance constraint
\eqref{ICC-1} in \textbf{DD$p$-I}. First, we show a deterministic constraint
equivalent to \eqref{ICC-1}.
\begin{subequations} \label{ddcc_equiva}
\begin{align}
& q_j + (1-\tilde{z}_{j}^{k})\omega_j^{k} \geq \omega_j^{k},
    && \forall k \in K_j,\ j \in I \label{scen-big-m}\\
& \sum_{k \in K_j}\tilde{p}(\omega_j^{k})\tilde{z}_{j}^{k} \geq \alpha_j,
    && \forall j \in I \label{knapsack} \\
& \tilde{z}_{j}^{k} \in \{0,1\},
    && \forall k \in K_j,\ j \in I \label{zeta-def}
\end{align}
\end{subequations}
where $\tilde{z}^{k}_{j}$ is a binary variable associated with scenario $\omega^{k}_{j}$. For each node $j$, the binary variable $\tilde{z}^{k}_j$ models the occurrence of the event $\{q_j \geq \omega^k_j\}$. 
When $\tilde{z}^{k}_j = 1$, \eqref{scen-big-m} ensures $q_j \geq \omega_{j}^{k}$ whereas,  when $\tilde{z}^{k}_j = 0$, it reduces to the trivial condition $q_j \geq 0$. Constraint \eqref{knapsack} ensures that the aggregated probability of the event $q_j \geq \omega^{k}_{j}$ is at least equal to $\alpha_j$.

Constraint \eqref{knapsack} is nonconvex due to the product of the decision-dependent probability $\tilde{p}$ and the decision variable $\tilde{z}^k_j$. Next, we derive a set of deterministic mixed-integer linear constraints \eqref{eq-mid} equivalent to \eqref{knapsack}. Throughout, we write
\[
P^{\uparrow}_{j}=\sum_{\omega^{k}_{j}\in\Omega^{\uparrow}_{j}}p^{k}_{j}, \qquad
P^{\downarrow}_{j}=\sum_{\omega^{k}_{j}\in\Omega^{\downarrow}_{j}}p^{k}_{j}>0
\]
for the baseline probability masses of the two distorted HD sets, both of which are known before solving the optimization problem. Constraint \eqref{knapsack} can be equivalently reformulated with the following set of constraints:

\begin{subequations} \label{eq-mid}
\begin{align}
& \mathrlap{P^{\downarrow}_{j}\sum_{k\in K_{j}}p^{k}_{j}\tilde{z}^{k}_{j}
+ c_{j}\Bigl[
P^{\downarrow}_{j}\smashoperator{\sum_{\omega^{k}_{j}\in\Omega^{\uparrow}_{j}}}
p^{k}_{j}\sum_{n=0}^{\phi_j^{\max}} n\,\pi^{kn}_{j}
-
P^{\uparrow}_{j}\smashoperator{\sum_{\omega^{k}_{j}\in\Omega^{\downarrow}_{j}}}
p^{k}_{j}\sum_{n=0}^{\phi_j^{\max}} n\,\pi^{kn}_{j}
\Bigr]
\ge \alpha_{j}P^{\downarrow}_{j}, \qquad \forall j\in I}
\label{knapsak_milp}\\
& \phi_{j}=\sum_{n=0}^{\phi_j^{\max}} n\,\epsilon^{n}_{j},
&& \forall j\in I \label{sce-phi-bin}\\
& \sum_{n=0}^{\phi_j^{\max}}\epsilon^{n}_{j}=1,
&& \forall j\in I \label{sce-phi-sum}\\
& (h^{k}_{j},\gamma_{j},\tilde{z}^{k}_{j})\in
\mathcal{M}^{h}_{\tilde{z}\gamma},
&& \forall j\in I,\ \forall k\in K_{j} \label{sce-mc-h}\\
& (\pi^{kn}_{j},h^{k}_{j},\epsilon^{n}_{j})\in
\mathcal{M}^{\pi}_{\epsilon h},
&& \forall j\in I,\ \forall k\in K_{j},\ n=0,\dots,\phi_j^{\max} \label{sce-mc-pi-set}\\
& h^{k}_{j}\in[0,1];\quad \epsilon^{n}_{j}\in\{0,1\},
&& \forall j\in I,\ \forall k\in K_{j},\ n=0,\dots,\phi_j^{\max} \label{sce-mc-pi}
\end{align}
\end{subequations}
% The derivation of \eqref{eq-mid} is given. 

 \begin{derivation}[Derivation of \eqref{eq-mid}]
We linearize constraint~\eqref{knapsack}, which is nonconvex since the distorted probabilities $\tilde{p}^k_j$ depend on the decision variables $\gamma_j$ and $\phi_j$ and are multiplied by the binary variables $\tilde{z}^k_j$. Write $t_j = c_j\gamma_j\phi_j$. By~\eqref{couplefunc}, the scenarios of $\Omega^0_j$, $\Omega^\uparrow_j$, and $\Omega^\downarrow_j$ carry the masses $p^k_j$, $p^k_j(1+t_j)$, and $p^k_j\bigl(1-\frac{P^\uparrow_j}{P^\downarrow_j}t_j\bigr)$, respectively.
\\
\emph{Step 1 (decomposition of knapsack constraint).} 
Decomposing the left-hand side of~\eqref{knapsack} according to the three HD sets and separating the baseline probability terms from those that depend on $t_j$ gives:
\begin{equation}
\sum_{\omega^k_j\in\Omega_j}\tilde{p}^k_j\tilde{z}^k_j
= \sum_{k\in K_j}p^k_j\tilde{z}^k_j
+ t_j\left[\,\sum_{\omega^k_j\in\Omega^\uparrow_j}p^k_j\tilde{z}^k_j
- \frac{P^\uparrow_j}{P^\downarrow_j}\sum_{\omega^k_j\in\Omega^\downarrow_j}p^k_j\tilde{z}^k_j\right] \ .
\label{knapsack_prod}
\end{equation}
The scenarios in $\Omega_j^0$ contribute only their baseline probabilities to the first term, since their distorted probabilities do not depend on $t_j$.

The only nonconvexity remaining is the trilinear product $\gamma_j\phi_j\tilde{z}^k_j$ carried by $t_j$, which couples the bounded continuous variable $\gamma_j$, the bounded general integer variable $\phi_j$, and the binary variable $\tilde{z}^k_j$.
\\
\emph{Step 2 (linearization).} We linearize the trilinear product in three stages.

First, we replace the bilinear term $\gamma_j\tilde{z}^k_j$ by $h^k_j$ and enforce $h^k_j := \gamma_j\tilde{z}^k_j$ through the McCormick inequalities $\mathcal{M}^h_{\tilde{z}\gamma}$ of Definition~\ref{def-mccormick}, which provide an exact linearization of the product of a bounded continuous variable by a binary one.

Second, we binarize $\phi_j$. By~\eqref{dd-types}, $\phi_j$ takes values in $\{0,1,\ldots,\phi_j^{\max}\}$.
The upper bound is attained when all $|M|$ MPS units supply power to node $j$ and $\hat{b}$ of them are prepositioned at rural depots, and the lower bound is reached when no MPS supplies power to node $j$. We therefore substitute $\phi_j = \sum_{n=0}^{\phi_j^{\max}} n\,\epsilon^n_j$ and add the constraints
\begin{subequations}
\begin{align}
&\sum_{n=0}^{\phi_j^{\max}}\epsilon^n_j = 1, \label{bin-phi-sum}\\
&\epsilon^n_j\in\{0,1\}, \label{bin-phi-dom}
\end{align}
\end{subequations}
which ensure that exactly one index $n$ is selected and hence that the representation is exact.

Third, we replace the resulting product $h^k_j\epsilon^n_j$ by $\pi^{kn}_j$ and enforce $\pi^{kn}_j := h^k_j\epsilon^n_j$ through a second set of McCormick inequalities $\mathcal{M}^\pi_{\epsilon h}$, which yield an exact linearization of $h^k_j\epsilon^n_j$ since $h^k_j\in[0,1]$ is bounded and $\epsilon^n_j$ is binary. 
Combining the three substitutions, we obtain:
\[
\gamma_j\phi_j\tilde{z}^k_j = \sum_{n=0}^{\phi_j^{\max}} n\,\pi^{kn}_j \ .
\]
Substituting this identity into~\eqref{knapsack_prod} and multiplying both sides of~\eqref{knapsack} by the constant $P^\downarrow_j>0$ yields~\eqref{knapsak_milp}. Since every substitution is exact, the mixed-integer linear system~\eqref{knapsak_milp}--\eqref{sce-mc-pi} is equivalent to~\eqref{knapsack}.
\end{derivation}

We are now ready to present the scenario-based reformulation \textbf{S-DDI}, which takes the form of the following MILP problem:
\begin{align}
\textbf{S-DDI:} \ \min &\ \sum_{j \in I}q_j \\
s.to \;
&\ \eqref{milp-did-cc-bigm} - \eqref{milp-did-cc-zero}; \ 
\eqref{scen-big-m};\ \eqref{zeta-def};\ \eqref{knapsak_milp}-\eqref{sce-mc-pi} \notag \\
&\ \mathbf{x} \in \mathcal{X} \notag
\end{align}

%%%%%%%%%%%%%%%%%%%%%%%%%%%%%%%%%%%%%%%%%%%%%%%%%%%%%%%%%%%%%
\subsection{Scenario Reformulation of Decision-Dependent Joint Chance Constraint}
\label{r-dd-jcc}

This section presents the scenario-based reformulation for the decision-dependent joint
chance constraint \eqref{constr-c-jcc} in \textbf{DD$p$-J}. Similar to
Section~\ref{r-dd-icc}, we first derive a deterministic formulation equivalent to constraint \eqref{constr-c-jcc}, after which we linearize the deterministic formulation into an MILP form.

Let $\bar{\mathbf{T}}_{S}$ be an identity matrix of size $|S|$, let $\bar{\mathbf{q}}_{S}$ be a vector with components $q_j$, $j \in S$, and let $\bar{v}_{S}$ be an auxiliary variable associated with each subnetwork $S$.
The decision-dependent joint chance constraint \eqref{constr-c-jcc} is equivalent to the set of deterministic constraints
\begin{subequations} \label{dd-jcc-equiva}
\begin{align}
& \bar{\mathbf{T}}_{S} \bar{\mathbf{q}}_{S} - \bar{v}_{S} \mathbf{1} = \mathbf{0}
   && \forall S \in \mathbb{S} \label{dd-jcc-auxilary} \\
& \bar{v}_{S} \mathbf{1} + (1-\bar{z}^{k}_{S})\bar{\boldsymbol{\omega}}_{S}^{k}
    \geq \bar{\boldsymbol{\omega}}_{S}^{k} && \forall k \in \bar{K}_S,\ S \in \mathbb{S} \label{dd-jcc-big-m}\\
& \sum_{k \in \bar{K}_S}\bar{p}(\bar{\boldsymbol{\omega}}_{S}^{k})\bar{z}_{S}^{k}
    \geq \bar{\alpha}_{S} && \forall S \in \mathbb{S} \label{dd-jcc-knapsack} \\
& \bar{z}_{S}^{k} \in \{0,1\} && \forall k \in \bar{K}_S,\ S \in \mathbb{S} \label{dd-jcc-zeta-def}
\end{align}
\end{subequations}
For each subnetwork $S$, the binary variable $\bar{z}_{S}^{k}$ models the occurrence of the event
$\bar{\mathbf{T}}_{S} \bar{\mathbf{q}}_{S} \geq \bar{\boldsymbol{\omega}}_{S}^{k}$
-- that is, $q_j \geq \omega^k_j$ for every $j \in S$. Constraint
\eqref{dd-jcc-big-m} is always feasible: when $\bar{z}_{S}^{k} = 1$,
\eqref{dd-jcc-auxilary} and \eqref{dd-jcc-big-m} ensure
$\bar{\mathbf{T}}_{S} \bar{\mathbf{q}}_{S} \geq \bar{\boldsymbol{\omega}}_{S}^{k}$;
when $\bar{z}_{S}^{k} = 0$, it reduces to the trivial condition
$\bar{\mathbf{T}}_{S} \bar{\mathbf{q}}_{S} \geq \mathbf{0}$. Constraint
\eqref{dd-jcc-knapsack} stipulates that the total probability of the scenarios
satisfying the event
$\bar{\mathbf{T}}_{S} \bar{\mathbf{q}}_{S} \geq \bar{\boldsymbol{\omega}}_{S}^{k}$
is at least $\bar{\alpha}_{S}$.

Constraint \eqref{dd-jcc-knapsack} is nonconvex due to the product of the
decision-dependent probability $\bar{p}$ and the decision variable
$\bar{z}^k_S$. Next, we reformulate it into a set of mixed-integer linear
constraints. Here $\hat{P}^{\uparrow}_{S}$ and $\hat{P}^{\downarrow}_{S}$ denote
the baseline probability masses of the two distorted HD sets introduced in
Section~\ref{SUBN}, with $\hat{P}^{\downarrow}_{S}>0$; both are known
before solving the optimization problem. We now present the set of mixed-integer linear constraints equivalent to \eqref{dd-jcc-knapsack}:
\begin{subequations} \label{eq-mid2}
\begin{equation}
\hat{P}^{\downarrow}_{S}\sum\nolimits_{k\in\bar{K}_{S}}\hat{p}^{k}_{S}\bar{z}^{k}_{S}
+ \bar{c}_{S}\Bigl[\hat{P}^{\downarrow}_{S}\sum\nolimits_{\bar{\boldsymbol{\omega}}^{k}_{S}\in\bar{\Omega}^{\uparrow}_{S}}\hat{p}^{k}_{S}\sum\nolimits_{n} n\,\bar{\pi}^{kn}_{S}
- \hat{P}^{\uparrow}_{S}\sum\nolimits_{\bar{\boldsymbol{\omega}}^{k}_{S}\in\bar{\Omega}^{\downarrow}_{S}}\hat{p}^{k}_{S}\sum\nolimits_{n} n\,\bar{\pi}^{kn}_{S}\Bigr]
\ge \bar{\alpha}_{S}\hat{P}^{\downarrow}_{S},\quad \forall S\in\mathbb{S}
\label{jcc-s-knapsak_milp}
\end{equation}
\begin{alignat}{2}
& \bar{\phi}_{S}=\sum_{n=0}^{\bar\phi_S^{\max}} n\,\bar{\epsilon}^{n}_{S},
&\qquad& \forall S\in\mathbb{S} \label{jcc-s-phi-bin}\\
& \sum_{n=0}^{\bar\phi_S^{\max}}\bar{\epsilon}^{n}_{S}=1,
&& \forall S\in\mathbb{S} \label{jcc-s-phi-sum}\\
& (\bar{h}^{k}_{S},\bar{\gamma}_{S},\bar{z}^{k}_{S})\in\mathcal{M}^{\bar{h}}_{\bar{z}\bar{\gamma}},
&& \forall S\in\mathbb{S},\ \forall k\in\bar{K}_{S} \label{jcc-s-mc-h}\\
& (\bar{\pi}^{kn}_{S},\bar{h}^{k}_{S},\bar{\epsilon}^{n}_{S})\in\mathcal{M}^{\bar{\pi}}_{\bar{\epsilon}\bar{h}},
&& \forall S\in\mathbb{S},\ \forall k\in\bar{K}_{S},\ n=0,\dots,\bar\phi_S^{\max} \label{jcc-s-mc-pi}\\
& \bar{h}^{k}_{S}\in[0,1];\quad \bar{\epsilon}^{n}_{S}\in\{0,1\},
&& \forall S\in\mathbb{S},\ \forall k\in\bar{K}_{S},\ n=0,\dots,\bar\phi_S^{\max} \label{jcc-s-sce-mc-pi}
\end{alignat}
\end{subequations}
% The derivation of constraints \eqref{eq-mid2} is as follows. 
\begin{derivation}[Derivation of \eqref{eq-mid2}]
The derivation parallels the one in Section~\ref{r-dd-icc}, with the node-level quantities replaced by their subnetwork-level counterparts. Write $\bar{t}_{S}=\bar{c}_{S}\bar{\gamma}_{S}\bar{\phi}_{S}$. By~\eqref{couplefunc-vec}, the scenarios of $\bar{\Omega}^{0}_{S}$, $\bar{\Omega}^{\uparrow}_{S}$, and $\bar{\Omega}^{\downarrow}_{S}$ carry the masses $\hat{p}^{k}_{S}$, $\hat{p}^{k}_{S}(1+\bar{t}_{S})$, and $\hat{p}^{k}_{S}\bigl(1-\tfrac{\hat{P}^{\uparrow}_{S}}{\hat{P}^{\downarrow}_{S}}\bar{t}_{S}\bigr)$, respectively.

\medskip
\noindent
\emph{Step 1 (decomposition of knapsack constraint).} 
Decomposing the left-hand side of~\eqref{dd-jcc-knapsack} according to the three HD sets and separating the baseline probability terms from those that depend on $\bar{t}_{S}$~yields:
\begin{equation}\label{jcc_knapsack_prod}
\sum_{\bar{\boldsymbol{\omega}}^{k}_{S}\in\bar{\Omega}_{S}}
\bar{p}^{k}_{S}\bar{z}^{k}_{S}
=\sum_{k\in\bar{K}_{S}}\hat{p}^{k}_{S}\bar{z}^{k}_{S}
+\bar{t}_{S}\left[
\sum_{\bar{\boldsymbol{\omega}}^{k}_{S}\in\bar{\Omega}^{\uparrow}_{S}}
\hat{p}^{k}_{S}\bar{z}^{k}_{S}
-\frac{\hat{P}^{\uparrow}_{S}}{\hat{P}^{\downarrow}_{S}}
\sum_{\bar{\boldsymbol{\omega}}^{k}_{S}\in\bar{\Omega}^{\downarrow}_{S}}
\hat{p}^{k}_{S}\bar{z}^{k}_{S}
\right] \ .
\end{equation}
The scenarios in $\bar{\Omega}^{0}_{S}$ contribute only their baseline probabilities to the first sum, since their distorted probabilities do not depend on $\bar{t}_{S}$. Consequently, the only remaining nonconvex terms involve the trilinear products $\bar{\gamma}_{S}\bar{\phi}_{S}\bar{z}^{k}_{S}$, which couple the bounded continuous variable $\bar{\gamma}_{S}$, the bounded general integer variable $\bar{\phi}_{S}$, and the binary variable $\bar{z}^{k}_{S}$.

\medskip
\noindent
\emph{Step 2 (linearization).} We linearize the trilinear product in three stages. 
First, we replace the bilinear term $\bar{\gamma}_{S}\bar{z}^{k}_{S}$ by $\bar{h}^{k}_{S}$ and enforce $\bar{h}^{k}_{S}:=\bar{\gamma}_{S}\bar{z}^{k}_{S}$ through the McCormick inequalities $\mathcal{M}^{\bar{h}}_{\bar{z}\bar{\gamma}}$ of Definition~\ref{def-mccormick}. 
Second, we binarize $\bar{\phi}_{S}$: by Lemma~\ref{lem-enum} it takes values in $\{0,1,\dots,\bar\phi_S^{\max}\}$. We therefore substitute $\bar{\phi}_{S}=\sum_{n=0}^{\bar\phi_S^{\max}}n\,\bar{\epsilon}^{n}_{S}$ and add the constraints
\begin{subequations}
\begin{align}
& \sum_{n=0}^{\bar\phi_S^{\max}}\bar{\epsilon}^{n}_{S}=1,\\
& \bar{\epsilon}^{n}_{S}\in\{0,1\},
\end{align}
\end{subequations}
which ensure that exactly one index is selected and hence that the representation is exact. Third, we replace the resulting product $\bar{h}^{k}_{S}\bar{\epsilon}^{n}_{S}$ by $\bar{\pi}^{kn}_{S}$ and enforce $\bar{\pi}^{kn}_{S}:=\bar{h}^{k}_{S}\bar{\epsilon}^{n}_{S}$ through a second set of McCormick inequalities $\mathcal{M}^{\bar{\pi}}_{\bar{\epsilon}\bar{h}}$.
\\
Combining the three substitutions gives:
\[
\bar{\gamma}_{S}\bar{\phi}_{S}\bar{z}^{k}_{S}
=\sum_{n=0}^{\bar\phi_S^{\max}} n\,\bar{\pi}^{kn}_{S}.
\]

\medskip
\noindent
Substituting this identity into~\eqref{jcc_knapsack_prod} and multiplying both sides of~\eqref{dd-jcc-knapsack} by the constant $\hat{P}^{\downarrow}_{S}>0$ yields~\eqref{jcc-s-knapsak_milp}. Since every substitution is exact, \eqref{eq-mid2} is equivalent to~\eqref{dd-jcc-knapsack}.
\end{derivation}

We now present the MILP formulation \textbf{S-DDJ}, which is equivalent to the decision-dependent joint chance-constrained model \textbf{DD$p$-J}:
\begin{subequations}
\begin{align}
\textbf{S-DDJ:} \;  \min & \sum_{j \in I}q_j \notag \\
s.to \;
& \eqref{constr-c-gamma}; \ \eqref{constr-c-phi}; \
\eqref{milp-did-cc-bigm} - \eqref{milp-did-cc-zero}; 
\
\eqref{dd-jcc-auxilary}-\eqref{dd-jcc-big-m}; \eqref{dd-jcc-zeta-def}; \eqref{jcc-s-knapsak_milp} - \eqref{jcc-s-sce-mc-pi} \notag \\    
& \mathbf{x} \in \mathcal{X}_B \cap \mathcal{X}_P \notag
\end{align}
\end{subequations}

%%%%%%%%%%%%%%%%%%%%%%%%%%%%%%%%%%%%%%%%%%%%%%%%%%%
\printbibliography[heading=subbibliography, title={References for the E-Companion}]
\end{refsection}

\end{document}